\documentclass[11pt,a4paper]{amsart}
\usepackage{amsmath,amssymb,amsthm,enumitem}
\usepackage[a4paper]{geometry}
\usepackage{palatino}
\usepackage{graphicx}
\usepackage{xcolor}
\usepackage[colorlinks=true]{hyperref}
\hypersetup{urlcolor=blue, citecolor=red, linkcolor=blue}
\usepackage{cite}
\usepackage[T1]{fontenc}
\usepackage[utf8]{inputenc}
\usepackage{booktabs}
\usepackage{pgfplots}
\pgfplotsset{compat=1.16}

\numberwithin{equation}{section}

\newcommand{\R}{\mathbb{R}}
\newcommand{\D}{\mathcal D}
\newcommand{\step}[1]{\smallskip\noindent\textit{Step #1.}\ }

\newtheorem{theorem}{Theorem}[section]
\newtheorem{lemma}[theorem]{Lemma}
\newtheorem{definition}[theorem]{Definition}
\newtheorem{proposition}[theorem]{Proposition}
\newtheorem{corollary}[theorem]{Corollary}
\theoremstyle{definition}
\newtheorem{remark}[theorem]{Remark}

\newcommand{\hr}{\varrho}
\newcommand{\Sob}{\mathcal S}
\DeclareMathOperator{\capa}{cap}
\definecolor{phaseone}{HTML}{007770}
\definecolor{phasetwo}{HTML}{F4B657}
\begin{document}

\title[Least energy nodal solutions: partitions and symmetry breaking]{Least energy nodal solutions of the Brezis--Nirenberg problem: optimal partitions and symmetry breaking}

\author[A. Pistoia]{Angela Pistoia}
\address{\noindent  Dipartimento di Scienze di Base e Applicate per l'Ingegneria, Università degli Studi di Roma Sapienza}
\email{angela.pistoia@uniroma1.it}

\author[G. M. Rago]{Giuseppe Mario Rago}
\address{\noindent  Dipartimento di Matematica, Universit\`a degli Studi di Bari Aldo Moro, Italy }
\email{g.rago6@phd.uniba.it}

\author[G. Vaira]{Giusi Vaira}
\address{\noindent  Dipartimento di Matematica, Universit\`a degli Studi di Bari Aldo Moro, Italy }
\email{giusi.vaira@uniba.it}

\thanks{G.~M. Rago and G.~Vaira acknowledge support from the INdAM-GNAMPA
project ``Singolarità, nonlinearità e interazioni non locali: nuovi
approcci analitici per equazioni differenziali e sistemi''
(CUP E53C25002010001).}


\begin{abstract}
We study least energy nodal solutions of the Brezis--Nirenberg problem
\[
-\Delta u=|u|^{\frac4{n-2}}u+\varepsilon u
\]
with homogeneous Dirichlet boundary conditions in a smooth bounded domain $\Omega\subset\R^n$, $n\ge6$, as $\varepsilon\to0^+$.

We prove that, up to a subsequence, the positive and negative parts concentrate at two distinct points of $\Omega$ at comparable rates. Their nodal domains converge to an optimal partition of $\Omega$ maximizing the sum of the $p_n$-th powers of the harmonic radii, where $p_n=2(n-2)/(n-4)$. The maximum determines the second term in the energy expansion. 

In the unit ball, we completely characterize the optimal partitions. Surprisingly, the two half-balls are optimal if and only if $n\ge26$. For $6\le n\le25$, the two domains of an optimal partition have different harmonic radii and different volumes.

Finally, we establish a local uniqueness result for solutions with two peaks of opposite sign. As a consequence, for sufficiently small $\varepsilon$, the least energy nodal solution in the ball is unique up to rotations and change of sign, and is odd with respect to a hyperplane if and only if $n\ge26$.
\end{abstract}

\maketitle

\section{Introduction}
\subsection{Least energy solutions of the Brezis--Nirenberg problem}
Let $\Omega\subset\R^n$ be a smooth bounded domain. We consider the Brezis--Nirenberg problem \cite{BN}
\begin{equation}\label{eq:BN}
-\Delta u=|u|^{\frac4{n-2}}u+\varepsilon u\ \text{ in }\Omega,\qquad u=0\ \text{ on }\partial\Omega,
\end{equation}
where $0<\varepsilon<\lambda_1(\Omega)$ and $\lambda_1(\Omega)$ is the first eigenvalue of $-\Delta$ in $H^1_0(\Omega)$. Its solutions are the critical points of the energy functional
\begin{equation}\label{eq:Jintro}
J_\varepsilon(u)=\frac12\int_\Omega|\nabla u|^2-\frac\varepsilon2\int_\Omega u^2-\frac{n-2}{2n}\int_\Omega|u|^{\frac{2n}{n-2}},\qquad u\in H^1_0(\Omega).
\end{equation}
We study the behaviour of least energy nodal solutions as $\varepsilon\to0$. The Brezis–Nirenberg problem has been extensively studied since its introduction and has given rise to a vast literature. For this reason, we shall limit ourselves to citing those works most directly related to the questions addressed in this paper.
We begin by recalling the corresponding results for positive solutions in dimension $n\ge5$.

\smallskip
\noindent\emph{The least energy positive solutions.}   A \emph{least energy positive solution} is a positive solution $u_\varepsilon$ of \eqref{eq:BN} such that
\[
J_\varepsilon(u_\varepsilon)=\min\big\{J_\varepsilon(v):\ v\in H^1_0(\Omega),\ v\ne0,\ J_\varepsilon'(v)v=0\big\}.
\]
It exists \cite{BN}, and it has the least energy among all the nontrivial solutions. Its asymptotic profile is well known. Let $x_\varepsilon$ be a maximum point of $u_\varepsilon$. As $\varepsilon\to0$ the maximum blows up, that is, $u_\varepsilon(x_\varepsilon)\to+\infty$, while $u_\varepsilon\to0$ away from the limit points of $x_\varepsilon$ \cite{Han,Rey}. If we define $\delta_\varepsilon\to0$ by $u_\varepsilon(x_\varepsilon)=\alpha_n\delta_\varepsilon^{-\frac{n-2}2}$, with $\alpha_n=(n(n-2))^{\frac{n-2}4}$, then
\begin{equation}\label{eq:blowup}
\delta_\varepsilon^{\frac{n-2}2}\,u_\varepsilon(x_\varepsilon+\delta_\varepsilon y)\longrightarrow U(y)=\frac{\alpha_n}{(1+|y|^2)^{\frac{n-2}2}}\qquad\text{locally uniformly in }\R^n,
\end{equation}
where $U$ is, up to translations and dilations, the only positive solution of $-\Delta U=U^{\frac{n+2}{n-2}}$ in $\R^n$. So $u_\varepsilon$ looks like a very high and very concentrated copy of $U$ centred at $x_\varepsilon$. If $x_\varepsilon\to\xi$, we say that $u_\varepsilon$ has a \emph{positive peak} at $\xi$, and we call $\delta_\varepsilon$ its \emph{rate of concentration}.

The position of the peak is given in terms of the Green function. For an open set $\omega\subset\R^n$ let $G_\omega$ be the Green function of $-\Delta$ in $\omega$ with Dirichlet boundary conditions, normalized so that
\begin{equation}\label{eq:normal}
G_\omega(x,y)=|x-y|^{2-n}-H_\omega(x,y),
\end{equation}
where $H_\omega$ is the regular part; if $\omega$ is not regular, $G_\omega$ is defined by exhaustion. Let $\tau_\omega(x)=H_\omega(x,x)$ be the Robin function and let
\begin{equation}\label{eq:hr}
\hr_{\omega}=\sup_{x\in\omega}\tau_\omega(x)^{-\frac1{n-2}}
\end{equation}
be the \emph{harmonic radius} of $\omega$. It is a way of measuring how large $\omega$ is, and for a ball it is the usual radius. When $\omega=\Omega$ we omit the index and we write $G$, $H$ and $\tau$. The limit points of $x_\varepsilon$ are critical points of $\tau$ \cite{Han,Rey}, and they are minimum points of $\tau$, because $u_\varepsilon$ has least energy \cite{Tak,FKK}. In other words, the blow-up point maximizes $\tau^{-\frac1{n-2}}$: the peak chooses a point from which $\Omega$ looks largest, that is, a point where the supremum in the definition of $\hr_\Omega$ is attained.

The same conclusion can be read in the expansion of the energy. Let $\Sob$ be the best constant in the Sobolev inequality $\Sob\big(\int|u|^{\frac{2n}{n-2}}\big)^{\frac{n-2}n}\le\int|\nabla u|^2$, so that $\frac1n\Sob^{\frac n2}$ is the energy of $U$ in $\R^n$. Along a subsequence for which $x_\varepsilon\to\xi\in\Omega$, we write the rate of concentration as
\begin{equation}\label{eq:rateone}
\delta_\varepsilon\sim\kappa_n\,\varepsilon^{\frac1{n-4}}\,d^{\frac2{n-2}},\qquad d>0,
\end{equation}
where the dimensional constant $\kappa_n>0$ is defined in \eqref{eq:constants}. With this normalization the energy is $\frac1n\Sob^{\frac n2}$ plus a term of order $\varepsilon^{\frac{n-2}{n-4}}$, which is, up to a positive constant, $\tau(\xi)d^2-d^{\frac4{n-2}}$ (see \cite{Rey} and Proposition~\ref{prop:onepeak}). The term with $\tau$ is the cost of the boundary condition, and the power $d^{\frac4{n-2}}$ is the gain due to the linear term $\varepsilon u$ in the equation. The minimum with respect to $d$ is
\begin{equation}\label{eq:pn}
\min_{d>0}\big(\tau(\xi)d^2-d^{\frac4{n-2}}\big)=-\mathfrak m\Big(\tau(\xi)^{-\frac1{n-2}}\Big)^{p_n},\qquad p_n=\frac{2(n-2)}{n-4},
\end{equation}
where
\[
\mathfrak m=-\min_{d>0}\big(d^2-d^{\frac4{n-2}}\big)=\frac{n-4}{n-2}\Big(\frac2{n-2}\Big)^{\frac2{n-4}}>0 .
\]
Since $\mathfrak m>0$, the best point $\xi$ is the one where $\tau^{-\frac1{n-2}}$ is largest, and the minimum with respect to $d$ and $\xi$ is $-\mathfrak m\,\hr_\Omega^{p_n}$. Indeed, the least energy positive solutions satisfy
\begin{equation}\label{eq:energyone}
J_\varepsilon(u_\varepsilon)=\frac1n\,\Sob^{\frac n2}-C_n\,\mathfrak m\,\hr_\Omega^{p_n}\,\varepsilon^{\frac{n-2}{n-4}}+o\big(\varepsilon^{\frac{n-2}{n-4}}\big),
\end{equation}
where $C_n>0$ depends only on $n$ \cite{Tak,FKK}. So the geometry of $\Omega$ appears only through its harmonic radius: the larger the harmonic radius, the lower the energy.

\smallskip
\noindent\emph{The least energy sign-changing solutions.} From now on, we assume that $n\ge6$. If a solution $u$ changes sign, both its positive part $u^+=\max\{u,0\}$ and its negative part $u^-=\max\{-u,0\}$ are different from zero, and $J_\varepsilon'(u)u^+=J_\varepsilon'(u)u^-=0$. A \emph{least energy sign-changing solution}, or \emph{least energy nodal solution}, is a sign-changing solution $u_\varepsilon$ of \eqref{eq:BN} such that
\[
J_\varepsilon(u_\varepsilon)=\min\big\{J_\varepsilon(v):\ v\in H^1_0(\Omega),\ v^+\ne0,\ v^-\ne0,\ J_\varepsilon'(v)v^+=J_\varepsilon'(v)v^-=0\big\}.
\]
Such a solution exists for every $\varepsilon\in(0,\lambda_1(\Omega))$ (see \cite{CSS86,CZ}) and has the least energy among all sign-changing solutions. As $\varepsilon\to0$ its energy tends to twice the limit of the energy of the least energy positive solutions. The sign-changing solutions with this property were studied by Ben Ayed, El Mehdi and Pacella in \cite{BEP1}; see also \cite{BEP2} for a slightly subcritical problem. If $\varepsilon$ is small, they have exactly two nodal domains. Their asymptotic profile is known if the rates of concentration of $u_\varepsilon^+$ and $u_\varepsilon^-$ are \emph{comparable}, that is, if their ratio is bounded and bounded away from zero. Under this assumption it is proved in \cite{BEP1} that, up to a subsequence, the maximum and the minimum of $u_\varepsilon$ blow up at two distinct points $\xi_1,\xi_2\in\Omega$, with rates of order $\varepsilon^{\frac1{n-4}}$. At $\xi_1$ the solution has a positive peak, as in \eqref{eq:blowup}, and at $\xi_2$ it has a \emph{negative peak}, that is, the same happens with $-U$ in place of $U$. The two points and the rates are not arbitrary. If we write the rates as
\begin{equation}\label{eq:ratesintro}
\delta_{i,\varepsilon}\sim\kappa_n\,\varepsilon^{\frac1{n-4}}\,d_i^{\frac2{n-2}},\qquad d_i>0,\quad i=1,2,
\end{equation}
then $(d_1,d_2,\xi_1,\xi_2)$ is a critical point of the function
\begin{equation}\label{eq:Ffull}
F(d_1,d_2,\xi_1,\xi_2)=\tau(\xi_1)d_1^2+\tau(\xi_2)d_2^2+2G(\xi_1,\xi_2)\,d_1d_2-d_1^{\frac4{n-2}}-d_2^{\frac4{n-2}},
\end{equation}
defined for $d_1,d_2>0$ and $\xi_1\ne\xi_2$ in $\Omega$; we put $F=+\infty$ if $\xi_1=\xi_2$. The function $F$ is the sum of the functions $\tau(\xi_i)d_i^2-d_i^{\frac4{n-2}}$ of the two peaks and of a term which describes their interaction, and which is positive because they have opposite signs. Away from the two points $u_\varepsilon$, suitably normalized, converges to $d_1G(\cdot,\xi_1)-d_2G(\cdot,\xi_2)$. Moreover, in the ball the solutions are axially symmetric.

The assumption on the rates cannot be removed in general: in the ball, for $n\ge7$, there are radial solutions, with higher energy, whose positive and negative parts concentrate at the centre with rates which are not comparable \cite{Iac} (see Remark~\ref{rem:rates}).

In this paper we prove that for the least energy nodal solutions the rates are always comparable (Proposition~\ref{prop:separation}). Hence the previous description holds for them without any assumption. Moreover, $(d_1,d_2,\xi_1,\xi_2)$ is a \emph{minimum} point of $F$, and not only a critical point (Theorem~\ref{thm:nodal}). This has a geometric meaning, and it allows us to answer the following question.
\begin{center}
\setlength{\fboxsep}{8pt}
\fbox{\shortstack[c]{
\emph{How do the least energy nodal solutions divide the domain $\Omega$}\\[3pt]
\emph{between their positive and negative parts, as $\varepsilon\to0$?}
}}
\end{center}
We show that, in the limit, the two nodal domains form an \emph{optimal partition} of $\Omega$, that is, they maximize the sum of suitable powers of their harmonic radii.

\subsection{Least energy nodal solutions and optimal partitions}\label{sec:why}

Motivated by the energy expansion \eqref{eq:energyone} for least energy positive solutions, we consider the following optimal partition problem, with $p_n$ as in \eqref{eq:pn}. We set
\begin{equation}\label{eq:Snp}
\mathfrak R_\Omega=\sup\big\{\hr_{\omega_1}^{p_n}+\hr_{\omega_2}^{p_n}:\ \omega_1,\omega_2\subset\Omega\ \text{disjoint nonempty domains}\big\}.
\end{equation}
We say that $(\omega_1,\omega_2)$ is an \emph{optimal partition} of $\Omega$, or an \emph{optimal pair}, if it attains the supremum.

\begin{theorem}[Least energy nodal solutions and optimal partitions]\label{thm:nodalintro}
Let $\Omega\subset\R^n$ be a smooth bounded domain, and let $u_\varepsilon$ be least energy nodal solutions of \eqref{eq:BN}. As $\varepsilon\to0$, up to a subsequence, $u_\varepsilon^+$ and $u_\varepsilon^-$ concentrate at two distinct points of $\Omega$, with rates of concentration comparable to $\varepsilon^{\frac1{n-4}}$. For small $\varepsilon$ the solution has exactly two nodal domains $\omega_\varepsilon^\pm=\{x\in\Omega:\,\pm u_\varepsilon(x)>0\}$. Along the same subsequence they converge to an optimal partition $(\omega_1,\omega_2)$ of $\Omega$, and their harmonic radii converge to $\hr_{\omega_1}$ and $\hr_{\omega_2}$. Moreover
\begin{equation}\label{eq:energyintro}
J_\varepsilon(u_\varepsilon)=\frac2n\,\Sob^{\frac n2}-C_n\,\mathfrak m\,\mathfrak R_\Omega\,\varepsilon^{\frac{n-2}{n-4}}+o\big(\varepsilon^{\frac{n-2}{n-4}}\big),
\end{equation}
where $C_n$ and $\mathfrak m$ are the constants in \eqref{eq:energyone}.
\end{theorem}

Here convergence means that every compact subset of $\omega_1$ is contained in $\omega_\varepsilon^+$ for all sufficiently small $\varepsilon$ along the subsequence, and similarly for $\omega_2$ and $\omega_\varepsilon^-$. Theorem~\ref{thm:nodal} also identifies the limiting positions and rates of the peaks and gives the profile of $u_\varepsilon$ away from them.

A first difficulty is that the nodal domains $\omega_\varepsilon^\pm$ depend on $\varepsilon$. The expansion \eqref{eq:energyone} holds on a fixed smooth domain and gives no uniform estimate for the remainder on these varying domains.

The key observation of this paper is that the interaction between two peaks of opposite sign admits a precise geometric interpretation. In the expansion of the energy of two such peaks with rates given by \eqref{eq:ratesintro}, their interaction is described by the term $2G(\xi_1,\xi_2)d_1d_2$ in $F$ \cite{MP}. For fixed distinct points $\xi_1,\xi_2\in\Omega$ and $d_1,d_2>0$, we prove the identity
\begin{equation}\label{eq:identity-intro}
\begin{aligned}
&\tau(\xi_1)d_1^2+\tau(\xi_2)d_2^2+2G(\xi_1,\xi_2)d_1d_2\\
&\quad=\min\big\{\tau_{\omega_1}(\xi_1)d_1^2+\tau_{\omega_2}(\xi_2)d_2^2:\ \omega_1,\omega_2\subset\Omega\ \text{disjoint domains},\ \xi_1\in\omega_1,\ \xi_2\in\omega_2\big\}.
\end{aligned}
\end{equation}
The minimum is attained by the positive and negative nodal domains of
\[
 d_1G(\cdot,\xi_1)-d_2G(\cdot,\xi_2).
\]
Thus the interaction term is exactly the additional cost of confining the two peaks to disjoint domains, when these domains are chosen optimally. Subtracting $d_1^{\frac4{n-2}}+d_2^{\frac4{n-2}}$ from both sides of \eqref{eq:identity-intro}, we can first minimize in $d_i$ and then take the infimum over $\xi_i\in\omega_i$ for each $i$ separately. By \eqref{eq:pn} each domain contributes $-\mathfrak m\,\hr_{\omega_i}^{p_n}$. Taking the infimum over all pairs of disjoint domains gives
\[
 \min_{\substack{d_1,d_2>0\\ \xi_1,\xi_2\in\Omega,\ \xi_1\ne\xi_2}}
 F(d_1,d_2,\xi_1,\xi_2)=-\mathfrak m\,\mathfrak R_\Omega
\]
by Proposition~\ref{prop:S} and Lemma~\ref{lem:H}.

To prove Theorem~\ref{thm:nodalintro}, we first compare the energy of $u_\varepsilon$ with the sum of the least energies on any two fixed, smooth, disjoint subdomains of $\Omega$. Taking the infimum over all such pairs after passing to the limit gives the upper bound in \eqref{eq:energyintro}. For the matching lower bound we expand the energies of $u_\varepsilon^+$ and $u_\varepsilon^-$ separately in the fixed domain $\Omega$. The key point is that the condition $u_\varepsilon^+u_\varepsilon^-=0$ recovers, in the limit, precisely the interaction term in \eqref{eq:identity-intro} (Lemma~\ref{lem:limit}). Equality in the limit then forces the two points and the two rates to minimize $F$.

Extremal problems for conformal radii, the planar counterparts of harmonic radii, are classical. They go back to Lavrent'ev \cite{Lav}, who maximized the product of the conformal radii of two disjoint domains at two given points, and to Kufarev and Fales \cite{Ku,KuF}. They were extended to the harmonic radius in $\R^n$ by Dubinin, Prilepkina and their collaborators, see \cite{DP,Dub,GKP,KP,Pr}. In most of these results one maximizes a product of powers of the radii at given points. In \eqref{eq:Snp} we maximize a sum of powers and determine the points together with the domains.

Optimal partitions appear also in the study of competitive systems. When the competition parameter tends to infinity the components segregate, that is, their product vanishes in the limit. Conti, Terracini and Verzini proved in \cite{CTV1}, for superlinear and subcritical problems, that in this way one finds a partition of the domain into two sets which minimizes the sum of the least energies, and that the difference of the two limit components is a sign-changing solution of a single equation; see \cite{CTV} for more than two components. For the critical exponent, similar results are proved in \cite{CPT,CSS} for the Yamabe equation. For problem \eqref{eq:BN}, with $n\ge6$ and $\varepsilon$ fixed, Chen and Zou proved in \cite{CZ} that the difference of the two limit components is a least energy nodal solution.

\subsection{Optimal partitions and symmetry breaking in the ball}
We now apply Theorem~\ref{thm:nodalintro} to the unit ball $B$. By symmetry, the natural candidate for an optimal partition is the pair of half-balls.
\begin{center}
\setlength{\fboxsep}{8pt}
\fbox{\emph{Is this partition always optimal?}}
\end{center}
Surprisingly, the answer depends on the dimension. The two half-balls are optimal if and only if $n\ge26$.

\begin{theorem}[Optimal partitions of the ball]\label{thm:partballintro}
Let $\Omega=B$. The optimal partition is unique, up to rotations, interchange of the two domains and sets of zero capacity. If $n\ge26$, it is given by the two half-balls. If $6\le n\le25$, its two domains have different harmonic radii.
\end{theorem}

To prove Theorem~\ref{thm:partballintro} we classify all the critical points of $F$ in the ball (Theorem~\ref{thm:classification}). At a critical point the two peaks lie on a diameter. Fixing this diameter reduces the problem to the study of a function of four variables. Its unique symmetric critical point corresponds to the two half-balls. If $n\ge26$, this is the only critical point. If $6\le n\le25$, it is a saddle, and there are exactly two other critical points, which are global minimizers and are exchanged by a reflection. All these critical points are nondegenerate in the four variables. The threshold is determined by the sign of a quantity that decreases with $n$. Two explicit rational bounds suffice to determine its sign for $n=25$ and $n=26$.

Theorems~\ref{thm:nodalintro} and~\ref{thm:partballintro} determine the limiting nodal domains up to rotations and interchange of the two signs. What can we say about the symmetry of the solution for small, fixed $\varepsilon$? Even when the limiting domains are two half-balls, the nodal set of $u_\varepsilon$ could, a priori, be a small perturbation of a hyperplane.

The crucial step is a local uniqueness result for solutions with two peaks of opposite sign. In a general smooth bounded domain, we prove local uniqueness near each nondegenerate critical point of $F$ (Theorem~\ref{thm:LU}). We combine the Lyapunov--Schmidt reduction with local Pohozaev identities to obtain a system for the positions and rates of the two peaks. Its leading terms are explicit multiples of the partial derivatives of $F$, and the Lipschitz constant of the normalized remainder tends to zero. This allows us to prove uniqueness without differentiating the nonlinearity $|u|^{\frac4{n-2}}u$ twice across the nodal set, where it fails to be of class $C^2$.

In the ball, rotations account for the entire kernel of the Hessian of $F$ at each critical point. We therefore obtain local uniqueness up to rotations (Theorem~\ref{thm:LUball}). This allows us to identify the least energy nodal solutions with the solutions of prescribed symmetry constructed in Section~\ref{sec:solball}, up to rotations and change of sign.

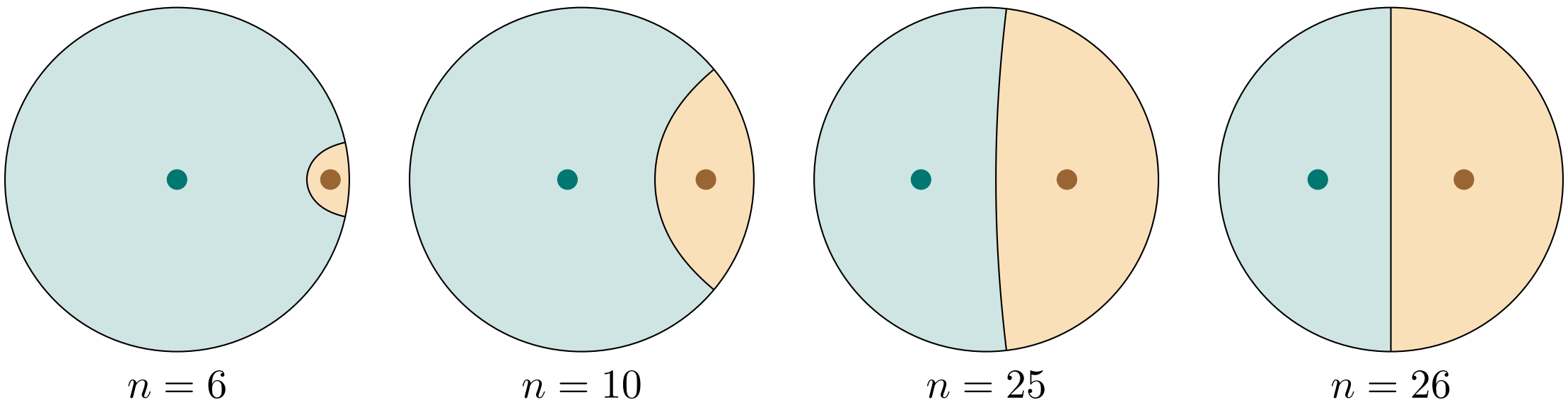
\begin{figure}[ht]
\centering
\begin{tikzpicture}[scale=1.61]
\begin{scope}[xshift=0.000cm]
\fill[phaseone!19] (0,0) circle (1);
\def\arcpath{(0.97642,-0.21587) -- (0.96587,-0.21342) -- (0.95561,-0.21081) -- (0.94564,-0.20804) -- (0.93594,-0.20513) -- (0.92652,-0.20207) -- (0.91738,-0.19887) -- (0.90852,-0.19554) -- (0.89993,-0.19207) -- (0.89162,-0.18846) -- (0.88358,-0.18473) -- (0.87581,-0.18086) -- (0.86831,-0.17687) -- (0.86107,-0.17275) -- (0.85410,-0.16850) -- (0.84739,-0.16414) -- (0.84094,-0.15967) -- (0.83475,-0.15509) -- (0.82881,-0.15040) -- (0.82312,-0.14561) -- (0.81767,-0.14072) -- (0.81247,-0.13574) -- (0.80751,-0.13068) -- (0.80278,-0.12554) -- (0.79829,-0.12031) -- (0.79404,-0.11502) -- (0.79000,-0.10965) -- (0.78620,-0.10423) -- (0.78261,-0.09874) -- (0.77925,-0.09320) -- (0.77610,-0.08761) -- (0.77317,-0.08197) -- (0.77045,-0.07629) -- (0.76795,-0.07057) -- (0.76564,-0.06481) -- (0.76355,-0.05902) -- (0.76166,-0.05320) -- (0.75997,-0.04735) -- (0.75849,-0.04148) -- (0.75721,-0.03559) -- (0.75612,-0.02968) -- (0.75524,-0.02376) -- (0.75455,-0.01783) -- (0.75406,-0.01189) -- (0.75376,-0.00595) -- (0.75366,0.00000) -- (0.75376,0.00595) -- (0.75406,0.01189) -- (0.75455,0.01783) -- (0.75524,0.02376) -- (0.75612,0.02968) -- (0.75721,0.03559) -- (0.75849,0.04148) -- (0.75997,0.04735) -- (0.76166,0.05320) -- (0.76355,0.05902) -- (0.76564,0.06481) -- (0.76795,0.07057) -- (0.77045,0.07629) -- (0.77317,0.08197) -- (0.77610,0.08761) -- (0.77925,0.09320) -- (0.78261,0.09874) -- (0.78620,0.10423) -- (0.79000,0.10965) -- (0.79404,0.11502) -- (0.79829,0.12031) -- (0.80278,0.12554) -- (0.80751,0.13068) -- (0.81247,0.13574) -- (0.81767,0.14072) -- (0.82312,0.14561) -- (0.82881,0.15040) -- (0.83475,0.15509) -- (0.84094,0.15967) -- (0.84739,0.16414) -- (0.85410,0.16850) -- (0.86107,0.17275) -- (0.86831,0.17687) -- (0.87581,0.18086) -- (0.88358,0.18473) -- (0.89162,0.18846) -- (0.89993,0.19207) -- (0.90852,0.19554) -- (0.91738,0.19887) -- (0.92652,0.20207) -- (0.93594,0.20513) -- (0.94564,0.20804) -- (0.95561,0.21081) -- (0.96587,0.21342) -- (0.97642,0.21587)}
\fill[phasetwo!42] \arcpath arc (12.466755:-12.466755:1) -- cycle;
\draw[black,thin] \arcpath;
\draw[black] (0,0) circle (1);
\fill[phaseone] (-0.0006741,0) circle (1.7pt);
\fill[brown!80!black] (0.8905595,0) circle (1.7pt);
\node[below] at (0,-1.03) {$n=6$};
\end{scope}
\begin{scope}[xshift=2.350cm]
\fill[phaseone!19] (0,0) circle (1);
\def\arcpath{(0.76797,-0.64049) -- (0.74872,-0.62415) -- (0.73017,-0.60784) -- (0.71233,-0.59158) -- (0.69517,-0.57538) -- (0.67868,-0.55925) -- (0.66286,-0.54320) -- (0.64769,-0.52723) -- (0.63317,-0.51135) -- (0.61930,-0.49555) -- (0.60606,-0.47984) -- (0.59343,-0.46422) -- (0.58142,-0.44870) -- (0.57000,-0.43328) -- (0.55917,-0.41795) -- (0.54890,-0.40274) -- (0.53918,-0.38764) -- (0.52999,-0.37265) -- (0.52132,-0.35778) -- (0.51315,-0.34303) -- (0.50545,-0.32841) -- (0.49822,-0.31392) -- (0.49143,-0.29956) -- (0.48507,-0.28533) -- (0.47912,-0.27123) -- (0.47357,-0.25726) -- (0.46839,-0.24343) -- (0.46357,-0.22973) -- (0.45910,-0.21615) -- (0.45496,-0.20271) -- (0.45114,-0.18938) -- (0.44763,-0.17617) -- (0.44442,-0.16308) -- (0.44148,-0.15009) -- (0.43882,-0.13720) -- (0.43643,-0.12441) -- (0.43429,-0.11171) -- (0.43239,-0.09909) -- (0.43074,-0.08654) -- (0.42931,-0.07405) -- (0.42812,-0.06163) -- (0.42715,-0.04924) -- (0.42640,-0.03690) -- (0.42587,-0.02458) -- (0.42555,-0.01229) -- (0.42544,0.00000) -- (0.42555,0.01229) -- (0.42587,0.02458) -- (0.42640,0.03690) -- (0.42715,0.04924) -- (0.42812,0.06163) -- (0.42931,0.07405) -- (0.43074,0.08654) -- (0.43239,0.09909) -- (0.43429,0.11171) -- (0.43643,0.12441) -- (0.43882,0.13720) -- (0.44148,0.15009) -- (0.44442,0.16308) -- (0.44763,0.17617) -- (0.45114,0.18938) -- (0.45496,0.20271) -- (0.45910,0.21615) -- (0.46357,0.22973) -- (0.46839,0.24343) -- (0.47357,0.25726) -- (0.47912,0.27123) -- (0.48507,0.28533) -- (0.49143,0.29956) -- (0.49822,0.31392) -- (0.50545,0.32841) -- (0.51315,0.34303) -- (0.52132,0.35778) -- (0.52999,0.37265) -- (0.53918,0.38764) -- (0.54890,0.40274) -- (0.55917,0.41795) -- (0.57000,0.43328) -- (0.58142,0.44870) -- (0.59343,0.46422) -- (0.60606,0.47984) -- (0.61930,0.49555) -- (0.63317,0.51135) -- (0.64769,0.52723) -- (0.66286,0.54320) -- (0.67868,0.55925) -- (0.69517,0.57538) -- (0.71233,0.59158) -- (0.73017,0.60784) -- (0.74872,0.62415) -- (0.76797,0.64049)}
\fill[phasetwo!42] \arcpath arc (39.828459:-39.828459:1) -- cycle;
\draw[black,thin] \arcpath;
\draw[black] (0,0) circle (1);
\fill[phaseone] (-0.0827822,0) circle (1.7pt);
\fill[brown!80!black] (0.7213295,0) circle (1.7pt);
\node[below] at (0,-1.03) {$n=10$};
\end{scope}
\begin{scope}[xshift=4.700cm]
\fill[phaseone!19] (0,0) circle (1);
\def\arcpath{(0.11698,-0.99313) -- (0.11220,-0.95192) -- (0.10766,-0.91161) -- (0.10336,-0.87221) -- (0.09932,-0.83372) -- (0.09551,-0.79614) -- (0.09196,-0.75947) -- (0.08865,-0.72371) -- (0.08557,-0.68886) -- (0.08271,-0.65491) -- (0.08007,-0.62188) -- (0.07763,-0.58976) -- (0.07539,-0.55854) -- (0.07333,-0.52824) -- (0.07144,-0.49884) -- (0.06971,-0.47035) -- (0.06813,-0.44277) -- (0.06670,-0.41609) -- (0.06540,-0.39032) -- (0.06423,-0.36545) -- (0.06317,-0.34148) -- (0.06221,-0.31841) -- (0.06136,-0.29623) -- (0.06060,-0.27494) -- (0.05993,-0.25453) -- (0.05933,-0.23500) -- (0.05880,-0.21634) -- (0.05834,-0.19854) -- (0.05794,-0.18160) -- (0.05759,-0.16550) -- (0.05729,-0.15023) -- (0.05703,-0.13577) -- (0.05681,-0.12210) -- (0.05663,-0.10921) -- (0.05647,-0.09706) -- (0.05634,-0.08563) -- (0.05623,-0.07488) -- (0.05614,-0.06478) -- (0.05607,-0.05526) -- (0.05601,-0.04629) -- (0.05597,-0.03780) -- (0.05594,-0.02972) -- (0.05591,-0.02198) -- (0.05589,-0.01451) -- (0.05588,-0.00721) -- (0.05588,0.00000) -- (0.05588,0.00721) -- (0.05589,0.01451) -- (0.05591,0.02198) -- (0.05594,0.02972) -- (0.05597,0.03780) -- (0.05601,0.04629) -- (0.05607,0.05526) -- (0.05614,0.06478) -- (0.05623,0.07488) -- (0.05634,0.08563) -- (0.05647,0.09706) -- (0.05663,0.10921) -- (0.05681,0.12210) -- (0.05703,0.13577) -- (0.05729,0.15023) -- (0.05759,0.16550) -- (0.05794,0.18160) -- (0.05834,0.19854) -- (0.05880,0.21634) -- (0.05933,0.23500) -- (0.05993,0.25453) -- (0.06060,0.27494) -- (0.06136,0.29623) -- (0.06221,0.31841) -- (0.06317,0.34148) -- (0.06423,0.36545) -- (0.06540,0.39032) -- (0.06670,0.41609) -- (0.06813,0.44277) -- (0.06971,0.47035) -- (0.07144,0.49884) -- (0.07333,0.52824) -- (0.07539,0.55854) -- (0.07763,0.58976) -- (0.08007,0.62188) -- (0.08271,0.65491) -- (0.08557,0.68886) -- (0.08865,0.72371) -- (0.09196,0.75947) -- (0.09551,0.79614) -- (0.09932,0.83372) -- (0.10336,0.87221) -- (0.10766,0.91161) -- (0.11220,0.95192) -- (0.11698,0.99313)}
\fill[phasetwo!42] \arcpath arc (83.281971:-83.281971:1) -- cycle;
\draw[black,thin] \arcpath;
\draw[black] (0,0) circle (1);
\fill[phaseone] (-0.3790884,0) circle (1.7pt);
\fill[brown!80!black] (0.4684346,0) circle (1.7pt);
\node[below] at (0,-1.03) {$n=25$};
\end{scope}
\begin{scope}[xshift=7.050cm]
\fill[phaseone!19] (0,0) circle (1);
\def\arcpath{(0.00000,-1.00000) -- (0.00000,0.00000) -- (0.00000,1.00000)}
\fill[phasetwo!42] \arcpath arc (90.000000:-90.000000:1) -- cycle;
\draw[black,thin] \arcpath;
\draw[black] (0,0) circle (1);
\fill[phaseone] (-0.4242906,0) circle (1.7pt);
\fill[brown!80!black] (0.4242906,0) circle (1.7pt);
\node[below] at (0,-1.03) {$n=26$};
\end{scope}

\end{tikzpicture}
\caption{The limits of the nodal domains of the least energy nodal solutions in the ball, which are the optimal partitions of Theorem~\ref{thm:partballintro} (section with a plane which contains the axis of symmetry). The dots are the limits of the two peaks. The interfaces for $n=6,10,25$ are computed numerically; for $n\ge26$ the interface is a hyperplane.}
\label{fig:sections}
\end{figure}

\begin{theorem}[Least energy nodal solutions in the ball]\label{cor:ballintro}
Let $\Omega=B$, $n\ge6$, and let $\varepsilon$ be small. The least energy nodal solution of \eqref{eq:BN} is unique up to rotations and change of sign, and it is invariant under the rotations which fix an axis. Moreover:
\begin{enumerate}[label=(\alph*)]
\item if $n\ge26$, it is odd with respect to a hyperplane through the origin, and its nodal domains are exactly the two half-balls;
\item if $6\le n\le25$, it is not odd with respect to any hyperplane. As $\varepsilon\to0$, up to rotations and change of sign, its nodal domains converge to two domains with different harmonic radii: the larger one contains the centre of the ball, and its peak is closer to the centre (Figure~\ref{fig:sections}).
\end{enumerate}
\end{theorem}

An odd solution of \eqref{eq:BN} with one positive and one negative peak and with the two half-balls as nodal domains exists for every $n\ge6$ and all sufficiently small $\varepsilon$ (Theorem~\ref{thm:PDE}). For $6\le n\le25$ its energy is strictly higher than that of the least energy nodal solution.

\begin{samepage}
\begin{remark}[Open problem]\label{rem:open}
Theorem~\ref{thm:partballintro} raises a natural question for domains with reflection symmetry. If $\Omega$ is an annulus, an ellipsoid, or a ball with an off-centre spherical hole, does some hyperplane of symmetry of $\Omega$ divide it into an optimal pair? In the ball the answer depends only on the dimension. For an annulus, for instance, one may ask whether there is still a threshold dimension and how it depends on the ratio of the two radii. By Theorem~\ref{thm:nodal}, if no such hyperplane gives an optimal partition, then for all sufficiently small $\varepsilon$ no least energy nodal solution can be odd with respect to a hyperplane of symmetry of $\Omega$.
\end{remark}
\end{samepage}

\subsection{Organization of the paper}
The paper follows the correspondence
\[
\text{sign-changing solutions}\quad\longleftrightarrow\quad\text{two points and two rates}\quad\longleftrightarrow\quad\text{two disjoint domains}.
\]
In Section~\ref{sec:identity} we prove \eqref{eq:identity-intro} and relate the infimum of $F$ to $\mathfrak R_\Omega$. In Section~\ref{sec:nodal} we show that least energy nodal solutions concentrate at a minimum point of $F$ and prove Theorem~\ref{thm:nodalintro}.

Section~\ref{sec:setup} presents the classification of the critical points of $F$ in the ball and outlines its proof, which is given in Appendix~\ref{sec:proofclass}. In Section~\ref{sec:partpn} we use this classification to determine the optimal partitions of the ball (Theorem~\ref{thm:partballintro}). Section~\ref{sec:two} establishes local uniqueness in general domains, with the estimates collected in Appendix~\ref{sec:estimates}. Finally, in Section~\ref{sec:solball} we prove Theorem~\ref{cor:ballintro}.

\section{From domains to points}\label{sec:identity}
The number $\mathfrak R_\Omega$ is defined by a maximum problem for two disjoint domains, and it is difficult to study it directly. In this section we replace the domains with points. First we fix two points and two positive numbers, and we look for the best domains which contain the two points: they are the nodal domains of an explicit function and, up to sets of zero capacity, no other choice is possible. Then only the points and the numbers remain, and we obtain a minimum problem for the function \eqref{eq:Ffull}.

In this section $\Omega\subset\R^n$ is a smooth bounded domain. Throughout this section, the subdomains of \(\Omega\) are arbitrary nonempty connected open sets. No regularity assumption is made on their boundaries. Their Dirichlet Green functions are defined by exhaustion with smooth subdomains, and the homogeneous Dirichlet boundary condition is understood in the Sobolev sense.

\subsection{Optimal domains for two prescribed points}

Let $c=(n-2)|\mathbb S^{n-1}|$, so that $-\Delta G_\omega(\cdot,\xi)=c\,\delta_\xi$ in $\omega$. We extend $G_\omega(\cdot,\xi)$ by zero outside $\omega$. We recall that $G_\omega$ is symmetric, $G_\omega(x,y)=G_\omega(y,x)$, so that $G_\omega$ and $H_\omega$ are harmonic with respect to each of the two variables, the former away from the diagonal. The inequality in the next proposition belongs to the family of composition principles for reduced moduli, see \cite{DP,GKP,Pr}; in \cite[Theorem 2.3]{GKP} a remainder of the same type appears. We give a short proof of the form that we need, with the exact remainder.

\begin{proposition}\label{prop:identity}
Let $\omega_1,\omega_2\subset \Omega$ be disjoint domains, $\omega=\omega_1\cup\omega_2$, $\xi_i\in\omega_i$ and $d_i>0$. Put
\[
\Gamma=d_1G(\cdot,\xi_1)-d_2G(\cdot,\xi_2),\qquad
\Gamma_\omega=d_1G_{\omega_1}(\cdot,\xi_1)-d_2G_{\omega_2}(\cdot,\xi_2).
\]
Then $\Gamma-\Gamma_\omega\in H^1_0(\Omega)$ and
\begin{equation}\label{eq:identity}
\tau_{\omega_1}(\xi_1)d_1^2+\tau_{\omega_2}(\xi_2)d_2^2
=\tau(\xi_1)d_1^2+\tau(\xi_2)d_2^2+2G(\xi_1,\xi_2)d_1d_2+\frac1c\int_\Omega|\nabla(\Gamma-\Gamma_\omega)|^2 .
\end{equation}
\end{proposition}

\begin{proof}
The idea is that $\Gamma_\omega$ is, formally, the orthogonal projection of $\Gamma$ on $H_0^1(\omega)$, and that \eqref{eq:identity} is the Pythagorean theorem. Since $\Gamma$ and $\Gamma_\omega$ do not have finite energy, we first replace the poles with smooth densities. At the end no limit is needed, because by the mean value property the difference $\Gamma-\Gamma_\omega$ does not change.

Exhausting $\omega_1$ and $\omega_2$ separately by smooth subdomains, we see that $G_\omega(x,y)=G_{\omega_i}(x,y)$ if $x,y\in\omega_i$, whereas $G_\omega(x,y)=0$ if $x$ and $y$ belong to different components of $\omega$.

\step{1} \emph{Regularization.} Let $\eta_i$ be a smooth radial probability density supported in a small closed ball $K_i\subset\omega_i$ centred at $\xi_i$, and put $f=d_1\eta_1-d_2\eta_2$. The functions
\[
\Gamma^f=\int_\Omega G(\cdot,y)f(y)\,dy\in H^1_0(\Omega),\qquad \Gamma_\omega^f=\int_\omega G_\omega(\cdot,y)f(y)\,dy\in H_0^1(\omega)
\]
are the weak solutions of $-\Delta \Gamma^f=cf$ in $\Omega$ and $-\Delta \Gamma_\omega^f=cf$ in $\omega$. If $\omega$ is not regular, the second claim follows by exhaustion of $\omega$ with regular open sets: the corresponding solutions are bounded in $H_0^1(\omega)$, and the Green functions converge monotonically to $G_\omega$. Thus
\begin{equation}\label{eq:weak}
\int_\Omega\nabla \Gamma^f\cdot\nabla\varphi=c\int_\Omega f\varphi\quad\forall\varphi\in H^1_0(\Omega),\qquad
\int_\omega\nabla \Gamma_\omega^f\cdot\nabla\varphi=c\int_\omega f\varphi\quad\forall\varphi\in H_0^1(\omega).
\end{equation}
We extend $\Gamma_\omega^f$ by zero, so that $\Gamma_\omega^f\in H_0^1(\Omega)$. Taking $\varphi\in H_0^1(\omega)$ in both identities, we see that $\Gamma^f-\Gamma_\omega^f$ is orthogonal to $H_0^1(\omega)$ in $H_0^1(\Omega)$, that is, $\Gamma_\omega^f$ is the orthogonal projection of $\Gamma^f$ on $H_0^1(\omega)$. Hence
\[
\frac1c\int_\Omega|\nabla(\Gamma^f-\Gamma_\omega^f)|^2=\frac1c\int_\Omega|\nabla \Gamma^f|^2-\frac1c\int_\Omega|\nabla \Gamma_\omega^f|^2 .
\]
Taking $\varphi=\Gamma^f$ and $\varphi=\Gamma_\omega^f$ in \eqref{eq:weak}, the right-hand side is equal to $\int_\Omega f\Gamma^f-\int_\omega f\Gamma_\omega^f$, and we get
\begin{equation}\label{eq:projection}
\frac1c\int_\Omega|\nabla(\Gamma^f-\Gamma_\omega^f)|^2=\int_\omega\int_\omega(G-G_\omega)(x,y)f(x)f(y)\,dx\,dy .
\end{equation}

\step{2} \emph{Computation of the double integral.} If $x,y\in\omega_i$, the singular parts cancel and $(G-G_\omega)(x,y)=H_{\omega_i}(x,y)-H(x,y)$, which is harmonic in each variable. Since $\eta_i$ is radial with integral one, by the mean value property applied first in $y$ and then in $x$,
\[
\iint(G-G_\omega)(x,y)\eta_i(x)\eta_i(y)\,dx\,dy=H_{\omega_i}(\xi_i,\xi_i)-H(\xi_i,\xi_i)=\tau_{\omega_i}(\xi_i)-\tau(\xi_i).
\]
If $x\in\omega_1$ and $y\in\omega_2$, then $(G-G_\omega)(x,y)=G(x,y)$, which is harmonic in $x\in K_1$ and in $y\in K_2$, so that
\[
\iint(G-G_\omega)(x,y)\eta_1(x)\eta_2(y)\,dx\,dy=G(\xi_1,\xi_2).
\]
Inserting $f=d_1\eta_1-d_2\eta_2$ in \eqref{eq:projection} we find
\begin{equation}\label{eq:double}
\frac1c\int_\Omega|\nabla(\Gamma^f-\Gamma_\omega^f)|^2=d_1^2\big(\tau_{\omega_1}(\xi_1)-\tau(\xi_1)\big)+d_2^2\big(\tau_{\omega_2}(\xi_2)-\tau(\xi_2)\big)-2d_1d_2G(\xi_1,\xi_2).
\end{equation}

\step{3} \emph{Identification of $\Gamma^f-\Gamma_\omega^f$.} Let $x\in \Omega$. The function $y\mapsto(G-G_\omega)(x,y)$ is harmonic in a neighbourhood of $K_i$, up to a removable singularity at $y=x$: if $x\in\omega_i$ it is equal to $H_{\omega_i}(x,\cdot)-H(x,\cdot)$, and if $x\notin\omega_i$ it is equal to $G(x,\cdot)$, which is harmonic in $\omega_i$. By the mean value property
\[
(\Gamma^f-\Gamma_\omega^f)(x)=d_1(G-G_\omega)(x,\xi_1)-d_2(G-G_\omega)(x,\xi_2)=(\Gamma-\Gamma_\omega)(x).
\]
Hence $\Gamma-\Gamma_\omega=\Gamma^f-\Gamma_\omega^f\in H_0^1(\Omega)$, and \eqref{eq:double} is \eqref{eq:identity}.
\end{proof}

\begin{proposition}\label{prop:nodal}
Let $\xi_1\ne\xi_2$ in $\Omega$, $d_1,d_2>0$, let $\Gamma$ be as in Proposition~\ref{prop:identity} and put
\[
\omega_1=\{\Gamma>0\},\qquad \omega_2=\{\Gamma<0\},
\]
with $\xi_1\in\omega_1$ and $\xi_2\in\omega_2$. Then $\omega_1$, $\omega_2$ are domains, the remainder in \eqref{eq:identity} vanishes and
\begin{equation}\label{eq:robin-nodal}
\tau_{\omega_1}(\xi_1)=\tau(\xi_1)+\frac{d_2}{d_1}G(\xi_1,\xi_2),\qquad
\tau_{\omega_2}(\xi_2)=\tau(\xi_2)+\frac{d_1}{d_2}G(\xi_1,\xi_2).
\end{equation}
In particular \eqref{eq:identity-intro} holds.
\end{proposition}

\begin{proof}
The function $\Gamma$ is continuous in $\overline \Omega\setminus\{\xi_1,\xi_2\}$, it vanishes on $\partial \Omega$, it tends to $+\infty$ at $\xi_1$ and to $-\infty$ at $\xi_2$. Hence $\omega_1$ and $\omega_2$ are open and disjoint, and $\Gamma=0$ on $\partial\omega_1$ and on $\partial\omega_2$. If $\omega'$ were a connected component of $\omega_1$ not containing $\xi_1$, then $\Gamma$ would be harmonic in $\omega'$ and continuous in $\overline{\omega'}$, with $\Gamma=0$ on $\partial\omega'$; by the maximum principle $\Gamma=0$ in $\omega'$, a contradiction. Hence $\omega_1$ is connected, and similarly $\omega_2$.

By the boundary continuity of $\Gamma$ we also have $\Gamma=d_1G_{\omega_1}(\cdot,\xi_1)$ in $\omega_1$. Indeed, let $\delta>0$ be a regular value of $\Gamma$; by Sard's lemma this is true for almost every $\delta$. Let $\omega_{1,\delta}$ be the component of $\{\Gamma>\delta\}$ containing $\xi_1$. Its closure is contained in $\Omega$, because $\Gamma=0$ on $\partial\Omega$, and its boundary is smooth. The function $\Gamma-\delta$ vanishes on its boundary and has the same singularity as $d_1G_{\omega_{1,\delta}}(\cdot,\xi_1)$, so the two functions coincide. As $\delta$ decreases to zero through regular values, the domains $\omega_{1,\delta}$ increase to $\omega_1$. Indeed, any point of $\omega_1$ can be joined to $\xi_1$ by a path in $\omega_1$ along which $\Gamma$ is bounded away from zero, since $\Gamma$ is positive and tends to $+\infty$ at $\xi_1$. The claim now follows by exhaustion. In the same way $-\Gamma=d_2G_{\omega_2}(\cdot,\xi_2)$ in $\omega_2$. Outside $\omega_1\cup\omega_2$ we have $\Gamma=0$ by definition and $\Gamma_\omega=0$ because the Green functions are extended by zero. Hence $\Gamma=\Gamma_\omega$ in $\Omega\setminus\{\xi_1,\xi_2\}$, and the remainder in \eqref{eq:identity} vanishes.

In $\omega_1$ the equality $d_1G_{\omega_1}(x,\xi_1)=d_1G(x,\xi_1)-d_2G(x,\xi_2)$ gives, after cancellation of the singular parts,
\[
d_1H_{\omega_1}(x,\xi_1)=d_1H(x,\xi_1)+d_2G(x,\xi_2).
\]
For $x=\xi_1$ this is the first formula in \eqref{eq:robin-nodal}. The second one is obtained in the same way in $\omega_2$. Finally, by \eqref{eq:identity} the left-hand side of \eqref{eq:identity-intro} is not larger than $\tau_{\omega_1}(\xi_1)d_1^2+\tau_{\omega_2}(\xi_2)d_2^2$ for all admissible domains, with equality for the nodal domains. This is \eqref{eq:identity-intro}.
\end{proof}

\subsection{Uniqueness of the optimal domains}
By Proposition~\ref{prop:nodal} the nodal domains are the best ones. Now we show that they are the only ones: in the limit, the remainder in \eqref{eq:identity} determines the domains. We shall use this result in Section~\ref{sec:partpn}, to prove that the optimal partition of the ball is unique. We denote by $\capa$ the capacity in $\Omega$, and we say that a property holds quasi-everywhere if it holds outside a set of zero capacity. We recall two facts: if $\omega\subset \Omega$ is open, a function of $H_0^1(\Omega)$ belongs to $H_0^1(\omega)$ if and only if its quasi-continuous representative vanishes quasi-everywhere in $\Omega\setminus\omega$; recall that points have zero capacity.

\begin{proposition}\label{prop:rigidity}
Let $\omega_1,\omega_2\subset \Omega$ be disjoint domains, and let $\xi_{i,k}\in\omega_i$ and $d_{i,k}>0$ be sequences such that $\xi_{i,k}\to\xi_i\in \Omega$ and $d_{i,k}\to d_i>0$, with $\xi_1\ne\xi_2$. Let $\Gamma_k$, $\Gamma_{\omega,k}$ be the functions of Proposition~\ref{prop:identity} corresponding to $\xi_{i,k}$, $d_{i,k}$, and assume that $\Gamma_k-\Gamma_{\omega,k}\to0$ in $H_0^1(\Omega)$. Let $\omega_1^*,\omega_2^*$ be the domains of Proposition~\ref{prop:nodal} corresponding to $\xi_i$, $d_i$. Then
\[
\omega_i\subset\omega_i^*,\qquad \capa(\omega_i^*\setminus\omega_i)=0,\qquad i=1,2 .
\]
\end{proposition}

\begin{proof}
Let $\Gamma=d_1G(\cdot,\xi_1)-d_2G(\cdot,\xi_2)$, so that $\omega_1^*=\{\Gamma>0\}$ and $\omega_2^*=\{\Gamma<0\}$, with the poles included. For $r>0$ small, set $\Omega_r=\Omega\setminus\big(\overline{B_r(\xi_1)}\cup\overline{B_r(\xi_2)}\big)$. Since $G$ is smooth away from the diagonal, $\Gamma_k\to\Gamma$ in $C^1(\overline{\Omega_r})$ for each fixed $r$. The assumption on the remainder then gives $\Gamma_{\omega,k}\to\Gamma$ in $H^1(\Omega_r)$.

\step{1} \emph{The inclusions.} Since $\Gamma_{\omega,k}\ge0$ in $\omega_1$, passing to the limit we get $\Gamma\ge0$ a.e.\ in $\omega_1$, hence in all of $\omega_1\setminus\{\xi_1,\xi_2\}$ by continuity. As $\Gamma\to-\infty$ at $\xi_2$, the point $\xi_2$ does not belong to the open set $\omega_1$. Hence $\Gamma$ is superharmonic and nonnegative in the domain $\omega_1$; more precisely, it is harmonic there, except at $\xi_1$ if $\xi_1\in\omega_1$ (a priori $\xi_1$ could be a boundary point of $\omega_1$). It does not vanish identically there, because it is harmonic and not constant in the connected set $\Omega\setminus\{\xi_1,\xi_2\}$, and its zero set has empty interior. By the strong maximum principle $\Gamma>0$ in $\omega_1$, that is, $\omega_1\subset\omega_1^*$. The same argument applied to $-\Gamma$ gives $\omega_2\subset\omega_2^*$.

\step{2} \emph{The capacity.} Let $\varphi\in C^\infty(\overline \Omega)$ vanish in a neighbourhood of $\{\xi_1,\xi_2\}$. For $k$ large and $i=1,2$, choose a closed ball centred at $\xi_{i,k}$, contained in $\omega_i$, on which $\varphi$ vanishes. Let $\eta_{i,k}$ be a smooth radial probability density centred at $\xi_{i,k}$ and supported in this ball. By the mean value property in the second variable,
\[
\varphi(x)G_{\omega_i}(x,\xi_{i,k})
=\varphi(x)\int_{\omega_i}G_{\omega_i}(x,y)\eta_{i,k}(y)\,dy
\qquad\text{for a.e. }x\in\omega_i.
\]
As in Step~1 of the proof of Proposition~\ref{prop:identity}, the integral on the right defines a function in $H_0^1(\omega_i)$. Thus $\varphi\Gamma_{\omega,k}\in H_0^1(\omega_1\cup\omega_2)$. Choosing $r$ so small that $\varphi$ vanishes near both closed balls of radius $r$ centred at the limit poles, we obtain $\varphi\Gamma_{\omega,k}\to\varphi\Gamma$ in $H_0^1(\Omega)$ from the convergence in $H^1(\Omega_r)$.

Since $H_0^1(\omega_1\cup\omega_2)$ is closed, it contains $\varphi \Gamma$. Hence the continuous function $\varphi \Gamma$ vanishes quasi-everywhere in $\Omega\setminus(\omega_1\cup\omega_2)$. We choose a sequence of functions $\varphi$ equal to one outside smaller and smaller neighbourhoods of $\{\xi_1,\xi_2\}$. Since a countable union of sets of zero capacity has zero capacity, and the same is true for points, we get $\Gamma=0$ quasi-everywhere in $\Omega\setminus(\omega_1\cup\omega_2\cup\{\xi_1,\xi_2\})$. But $\Gamma\ne0$ in $(\omega_1^*\cup\omega_2^*)\setminus\{\xi_1,\xi_2\}$. Therefore
\[
\capa\big((\omega_1^*\cup\omega_2^*)\setminus(\omega_1\cup\omega_2)\big)=0 .
\]
Since $\omega_i\subset\omega_i^*$ and $\omega_1^*\cap\omega_2^*=\emptyset$, the set on the left contains $\omega_i^*\setminus\omega_i$, and the claim follows.
\end{proof}

\begin{remark}\label{rem:capacity}
The qualification up to sets of zero capacity is necessary. Let $K$ be relatively closed in $\omega_i^*$ with $\capa(K)=0$. By the characterization of $H_0^1$ in terms of capacity recalled above,
\[
H_0^1(\omega_i^*\setminus K)=H_0^1(\omega_i^*).
\]
Thus the weak Dirichlet solutions for any smooth source compactly supported in $\omega_i^*\setminus K$ coincide on the two open sets after extension by zero. Taking radial probability densities supported in small balls about a pole in $\omega_i^*\setminus K$ and using the mean value property as above, we obtain
\[
G_{\omega_i^*\setminus K}(x,y)=G_{\omega_i^*}(x,y)
\qquad\text{for all distinct }x,y\in\omega_i^*\setminus K.
\]
Since the right-hand side is positive, $\omega_i^*\setminus K$ is connected. The Robin functions therefore agree on $\omega_i^*\setminus K$, which is dense in $\omega_i^*$ because $K$ has zero capacity. By continuity of $\tau_{\omega_i^*}$ we conclude that $\hr_{\omega_i^*\setminus K}=\hr_{\omega_i^*}$, even if an optimizing point has been removed.
\end{remark}

\subsection{Reduction to a finite-dimensional minimization problem}\label{sec:reducedenergy}
Now the best domains are known for each choice of the points, and it remains to choose the points. For this we minimize the function $F$ in \eqref{eq:Ffull}, which is defined on the set $\widetilde\D$ of all $(d_1,d_2,\xi_1,\xi_2)$ with $d_1,d_2>0$ and $\xi_1\ne\xi_2$ in $\Omega$. We write
\begin{equation}\label{eq:pq}
q=\frac4{n-2}\in(0,1],\qquad\text{so that}\qquad \frac q{2-q}=\frac{p_n}{n-2} .
\end{equation}

\begin{proposition}\label{prop:S}
One has $\inf_{\widetilde\D}F=-\mathfrak m\,\mathfrak R_\Omega$. If $(d_1,d_2,\xi_1,\xi_2)$ is a minimum point of $F$ in $\widetilde\D$, then the domains $\omega_1$, $\omega_2$ of Proposition~\ref{prop:nodal} are an optimal pair in $\Omega$, and
\begin{equation}\label{eq:radii-d}
\hr_{\omega_i}^{-(n-2)}=\tau_{\omega_i}(\xi_i)=\frac q2\,d_i^{-(2-q)},\qquad i=1,2 .
\end{equation}
\end{proposition}

\begin{proof}
Put $d=\tau^{-\frac1{2-q}}d'$. Then $\tau d^2=\tau^{-\frac q{2-q}}d'^2$ and $d^q=\tau^{-\frac q{2-q}}d'^q$, so that for every $\tau>0$
\begin{equation}\label{eq:scalar}
\min_{d>0}\big(\tau d^2-d^q\big)=\tau^{-\frac q{2-q}}\min_{d'>0}\big(d'^2-d'^q\big)=-\mathfrak m\,\tau^{-\frac q{2-q}}=-\mathfrak m\big(\tau^{-\frac1{n-2}}\big)^{p_n},
\end{equation}
where we used \eqref{eq:pq} and the definition of $\mathfrak m$. This is \eqref{eq:pn}. The minimum is attained only at $d=\big(\frac q{2\tau}\big)^{\frac1{2-q}}$.

By \eqref{eq:identity-intro}, $\inf_{\widetilde\D}F$ is the infimum of
\[
\sum_{i=1}^2\big(\tau_{\omega_i}(\xi_i)d_i^2-d_i^q\big)
\]
over all the pairs of disjoint domains $\omega_i\subset\Omega$, all $\xi_i\in\omega_i$ and all $d_i>0$. The order in which the infima are taken is irrelevant. By \eqref{eq:scalar} the infimum in $d_1,d_2$ is
\[
-\mathfrak m\Big[\big(\tau_{\omega_1}(\xi_1)^{-\frac1{n-2}}\big)^{p_n}+\big(\tau_{\omega_2}(\xi_2)^{-\frac1{n-2}}\big)^{p_n}\Big].
\]
Since $\mathfrak m>0$, the infimum in $\xi_1,\xi_2$ is $-\mathfrak m[\hr_{\omega_1}^{p_n}+\hr_{\omega_2}^{p_n}]$ and the infimum over the domains is $-\mathfrak m\,\mathfrak R_\Omega$. This proves the first claim.

Let $(d_1,d_2,\xi_1,\xi_2)$ be a minimizer and let $\omega_1,\omega_2$ be as in Proposition~\ref{prop:nodal}. Then
\[
-\mathfrak m\,\mathfrak R_\Omega=\sum_{i=1}^2\big(\tau_{\omega_i}(\xi_i)d_i^2-d_i^q\big)\ge -\mathfrak m\sum_{i=1}^2\tau_{\omega_i}(\xi_i)^{-\frac{p_n}{n-2}}\ge -\mathfrak m\sum_{i=1}^2\hr_{\omega_i}^{p_n}\ge -\mathfrak m\,\mathfrak R_\Omega,
\]
and all the inequalities are equalities. The last one says that the pair is optimal. The second one gives $\hr_{\omega_i}=\tau_{\omega_i}(\xi_i)^{-\frac1{n-2}}$. The first one says that $d_i$ is the minimum point in \eqref{eq:scalar} for $\tau=\tau_{\omega_i}(\xi_i)$, that is, $2\tau_{\omega_i}(\xi_i)d_i^{2-q}=q$. This proves \eqref{eq:radii-d}.
\end{proof}

\section{From solutions to concentration points}\label{sec:nodal}
We first show that the positive and negative parts of a least energy nodal solution concentrate at two distinct interior points. A comparison on two fixed disjoint domains for small $\varepsilon$ gives a quantitative energy bound for each sign. We then identify the limiting points and rates by comparing the energy with that of all pairs of disjoint domains. The interaction term in $F$ comes from the constraint $u_\varepsilon^+u_\varepsilon^-=0$.

In this section $\Omega\subset\R^n$ is a smooth bounded domain. We use the notation of the introduction, and $q$ and $c$ are as in Section~\ref{sec:identity}. All the integrals without indication of the domain are on $\Omega$.

\subsection{Concentration and asymptotic behaviour}
We write $2^*=\frac{2n}{n-2}$ and $\|u\|^2=\int_\Omega |\nabla u|^2$, and we denote by $|\cdot|_s$ the norm in $L^s$. For $\delta>0$ and $\xi\in\R^n$ let
\[
U_{\delta,\xi}(x)=\alpha_n\Big(\frac\delta{\delta^2+|x-\xi|^2}\Big)^{\frac{n-2}2}
\]
be the function obtained from $U=U_{1,0}$ in \eqref{eq:blowup} by a dilation and a translation, and let $PU_{\delta,\xi}$ be its projection on $H_0^1(\Omega)$, that is, the solution of $-\Delta PU_{\delta,\xi}=U_{\delta,\xi}^{2^*-1}$ in $\Omega$, $PU_{\delta,\xi}=0$ on $\partial\Omega$. We put
\begin{equation}\label{eq:constants}
\begin{gathered}
c_1=\alpha_n^{2^*}\int_{\R^n}\frac{dy}{(1+|y|^2)^{\frac{n+2}2}},\qquad c_2=\alpha_n^2\int_{\R^n}\frac{dy}{(1+|y|^2)^{n-2}},\\
\kappa_n=\Big(\frac{c_2}{c_1}\Big)^{\frac1{n-4}},\qquad C_n=\frac{c_1}2\,\kappa_n^{n-2},\qquad c_0=\alpha_n\,\kappa_n^{\frac{n-2}2} .
\end{gathered}
\end{equation}
The numbers $\kappa_n$ and $C_n$ are the constants which appear in the rates \eqref{eq:rateone}, \eqref{eq:ratesintro} and in the energies \eqref{eq:energyone}, \eqref{eq:energyintro}.

Let $0<\varepsilon<\lambda_1(\Omega)$. We write
\begin{equation}\label{eq:meps}
\mathcal M_\varepsilon=\big\{u\in H_0^1(\Omega):\ u^\pm\ne0,\ J_\varepsilon'(u)u^+=J_\varepsilon'(u)u^-=0\big\},\qquad m_\varepsilon=\inf_{\mathcal M_\varepsilon}J_\varepsilon ,
\end{equation}
so that the least energy nodal solutions are the solutions $u\in\mathcal M_\varepsilon$ with $J_\varepsilon(u)=m_\varepsilon$. They exist for every $\varepsilon\in(0,\lambda_1(\Omega))$ \cite{CSS86}; see also \cite[Theorem~1.5 and the proof of Lemma~5.2]{CZ}.

By Proposition~\ref{prop:S}, $\inf F=-\mathfrak m\,\mathfrak R_\Omega$, and if $(d_1,d_2,\xi_1,\xi_2)$ is a minimum point of $F$, the nodal domains of $d_1G(\cdot,\xi_1)-d_2G(\cdot,\xi_2)$ are an optimal pair in $\Omega$. The next lemma says that two domains are always better than one.

\begin{lemma}\label{lem:H}
One has
\begin{equation}\label{eq:H}
\mathfrak R_\Omega>\hr_\Omega^{p_n},
\end{equation}
and $F$ attains its minimum.
\end{lemma}

\begin{proof}
Choose $x_0\in\Omega$ with $\tau(x_0)^{-\frac1{n-2}}=\hr_\Omega$ and $z\in\partial\Omega$. Let $\nu(z)$ be the outward unit normal. For $t>0$ small, set
\[
y_t=z-2t\nu(z),\qquad D_2=B_t(y_t),\qquad D_1=\Omega\setminus\overline{D_2}.
\]
Then $\overline{D_2}\subset\Omega$ and $x_0\in D_1$. The function
$h=G(\cdot,x_0)-G_{D_1}(\cdot,x_0)$ extends harmonically across $x_0$ and vanishes on $\partial\Omega$. On $\partial D_2$ we have $0\le h=G(\cdot,x_0)\le Ct$, since $G(\cdot,x_0)$ is smooth near $z$ and vanishes at $z$. Comparison with $Ct^{n-1}|x-y_t|^{2-n}$ gives
\[
0\le\tau_{D_1}(x_0)-\tau(x_0)=h(x_0)\le Ct^{n-1}.
\]
Since $\hr_{D_2}=t$ and $p_n<n-1$, because $n\ge6$, we obtain, for all sufficiently small $t$,
\begin{equation}\label{eq:fixedpair}
\hr_{D_1}^{p_n}+\hr_{D_2}^{p_n}
\ge \hr_\Omega^{p_n}-Ct^{n-1}+t^{p_n}>\hr_\Omega^{p_n}.
\end{equation}
This proves \eqref{eq:H}. In particular we may fix the two smooth domains in \eqref{eq:fixedpair} independently of $\varepsilon$.

By Proposition~\ref{prop:S}, $\inf F=-\mathfrak m\,\mathfrak R_\Omega<-\mathfrak m\,\hr_\Omega^{p_n}$. Consider a minimizing sequence for $F$. The numbers $d_1$ and $d_2$ are bounded, because $\tau$ is bounded from below by a positive constant, $G>0$ and $q<2$. They are also bounded away from zero: if, for instance, $d_2\to0$, then $\liminf F\ge\inf_{\xi,d}(\tau(\xi)d^2-d^q)=-\mathfrak m\,\hr_\Omega^{p_n}>\inf F$. Then $\tau(\xi_i)$ and $G(\xi_1,\xi_2)$ are bounded, so that the points stay away from $\partial\Omega$ and from each other, and a subsequence converges to a minimum point.
\end{proof}

\begin{theorem}\label{thm:nodal}
For $\varepsilon\to0$ let $u_\varepsilon$ be least energy nodal solutions of \eqref{eq:BN}. Then
\begin{equation}\label{eq:menergy}
m_\varepsilon=\frac2n\,\Sob^{\frac n2}-C_n\,\mathfrak m\,\mathfrak R_\Omega\,\varepsilon^{\frac{n-2}{n-4}}+o\big(\varepsilon^{\frac{n-2}{n-4}}\big),
\end{equation}
where $C_n$ is the constant in \eqref{eq:constants}. Moreover, every sequence $\varepsilon\to0$ has a subsequence for which there is a minimum point $(d_1,d_2,\xi_1,\xi_2)$ of $F$ such that the following statements hold.
\begin{enumerate}[label=(\alph*)]
\item Let $x_{1,\varepsilon}$ and $x_{2,\varepsilon}$ be any maximum and minimum points of $u_\varepsilon$, respectively. Then $x_{i,\varepsilon}\to\xi_i$, where $\xi_1,\xi_2\in\Omega$ and $\xi_1\ne\xi_2$. The rates of concentration $\delta_i$ of Proposition~\ref{prop:separation} satisfy
\[
\delta_i\sim\kappa_n\,\varepsilon^{\frac1{n-4}}\,d_i^{\frac2{n-2}},\qquad
\delta_i^{\frac{n-2}2}|u_\varepsilon(x_{i,\varepsilon})|\to\alpha_n .
\]
Away from the two points,
\[
\varepsilon^{-\frac{n-2}{2(n-4)}}u_\varepsilon\to c_0\big[d_1G(\cdot,\xi_1)-d_2G(\cdot,\xi_2)\big]\quad\text{in }C^1_{\rm loc}(\overline\Omega\setminus\{\xi_1,\xi_2\}).
\]
\item Let $(\omega_1,\omega_2)$ be the optimal pair given by this minimum point. The solution $u_\varepsilon$ has exactly two nodal domains $\omega_\varepsilon^\pm$. They eventually contain every compact subset of $\omega_1$ and $\omega_2$ respectively, and
\[
\hr_{\omega_\varepsilon^+}\to\hr_{\omega_1},\qquad\hr_{\omega_\varepsilon^-}\to\hr_{\omega_2},\qquad \hr_{\omega_\varepsilon^+}^{p_n}+\hr_{\omega_\varepsilon^-}^{p_n}\to \mathfrak R_\Omega .
\]
\end{enumerate}
\end{theorem}

By Theorem~\ref{thm:nodal}, the nodal domains of the least energy nodal solutions are an asymptotically optimal partition of $\Omega$. In the ball, where the optimal partitions are known, this gives Theorem~\ref{thm:LUleast} below.

\begin{remark}[The rates of concentration]\label{rem:rates}
Let $u_\varepsilon$ be sign-changing solutions of \eqref{eq:BN} with $\|u_\varepsilon\|^2\to2\Sob^{\frac n2}$. Ben Ayed, El Mehdi and Pacella proved in \cite{BEP1} that, for small $\varepsilon$, they have exactly two nodal domains (Theorem~1.1 there). Under the additional assumption that the ratio $-\max u_\varepsilon/\min u_\varepsilon$ is bounded and bounded away from zero, that is, that the two rates are comparable, they also proved that the two peaks concentrate at distinct interior points, that the rates satisfy \eqref{eq:ratesintro}, that $(d_1,d_2,\xi_1,\xi_2)$ is a critical point of $F$ (Theorem~1.2 there), and that the limit profile is the one in Theorem~\ref{thm:nodal}(a) (Theorem~1.4 there).

The assumption on the rates cannot be removed in general: in the ball, for $n\ge7$, there are radial sign-changing solutions with the same limit energy, whose positive and negative parts concentrate at the centre with rates which are not comparable \cite{Iac}. For the least energy nodal solutions we do not assume it, but we prove it: the strict inequality in \eqref{eq:fixedpair} yields an energy gain of order $\varepsilon^{\frac{n-2}{n-4}}$ for each sign separately, and this determines the order of both rates (Proposition~\ref{prop:separation}). Theorem~\ref{thm:nodal} says moreover that the critical point is a minimum point of $F$. For this reason the nodal domains converge to an optimal partition, and the second term of the energy is known.
\end{remark}

\subsection{Energy expansion for a single peak}
We begin with one peak. The results of this subsection will be applied to $u_\varepsilon^+$ and to $u_\varepsilon^-$. Recall that $-\Delta G(\cdot,\xi)=c\,\delta_\xi$. One has
\begin{equation}\label{eq:c1c}
c_1=c\,\alpha_n^2 .
\end{equation}
This follows from $-\Delta U=U^{2^*-1}$ and $U\sim\alpha_n|y|^{2-n}$ at infinity. Let $E_{\delta,x}$ be the orthogonal complement in $H_0^1(\Omega)$ of $PU_{\delta,x}$, $\partial_\delta PU_{\delta,x}$ and $\partial_{x^j}PU_{\delta,x}$, and let
\[
\mathcal Q_{\delta,x}(\varphi)=\|\varphi\|^2-(2^*-1)\int_\Omega(PU_{\delta,x})^{2^*-2}\varphi^2 .
\]
We say that $u\in H_0^1(\Omega)$ is on the Nehari manifold if $u\ne0$ and $J_\varepsilon'(u)u=0$.

The following expansion is known. It is essentially contained in \cite{FKK}, where the almost minimizers of the Sobolev quotient with a linear term are studied, and it is based on the estimates in \cite{BaC,Rey}. We state it in the form which we need. We stress that $u_\varepsilon$ is not assumed to be a solution, and that its peak may tend to the boundary.

\begin{proposition}\label{prop:onepeak}
Let $\varepsilon\to0$ and let $u_\varepsilon\ge0$ be functions on the Nehari manifold with $J_\varepsilon(u_\varepsilon)\to\frac1n\Sob^{\frac n2}$. Then, up to a subsequence, $u_\varepsilon=a_\varepsilon(PU_{\delta,x}+\varphi)$, with $a_\varepsilon\to1$, $\frac\delta{{\rm dist}(x,\partial\Omega)}\to0$, $\varphi\in E_{\delta,x}$, $\|\varphi\|\to0$, and
\begin{equation}\label{eq:one}
J_\varepsilon(u_\varepsilon)=\frac1n\Sob^{\frac n2}+\frac{c_1}2\tau(x)\delta^{n-2}\big(1+o(1)\big)-\frac{c_2}2\varepsilon\delta^2\big(1+o(1)\big)+\frac12\mathcal Q_{\delta,x}(\varphi)+o\big(\|\varphi\|^2\big).
\end{equation}
Moreover there is $\kappa_0>0$, depending only on $n$, such that $\mathcal Q_{\delta,x}(\varphi)\ge\kappa_0\|\varphi\|^2$ for $\varphi\in E_{\delta,x}$, if $\frac\delta{{\rm dist}(x,\partial\Omega)}$ is small.
\end{proposition}

\begin{proof}
On the Nehari manifold
\begin{equation}\label{eq:quotient}
n\,J_\varepsilon(u)=\Big(\|u\|^2-\varepsilon\int u^2\Big)^{\frac n2}\Big(\int|u|^{2^*}\Big)^{-\frac{n-2}2},
\end{equation}
and the right-hand side does not change if $u$ is multiplied by a constant. Hence $u_\varepsilon$ is a minimizing sequence for the Sobolev quotient in $\Omega$, and the decomposition is the one in \cite{BaC,Rey}; see \cite[Proposition~3.1]{FKK}. The coercivity of $\mathcal Q_{\delta,x}$ is proved in \cite[Appendix~D]{Rey}.

In this proof we write $PU=PU_{\delta,x}$, $T=\tau(x)\delta^{n-2}$ and $\ell={\rm dist}(x,\partial\Omega)$. Since $\Omega$ is smooth, $T$ is comparable with $\big(\frac\delta\ell\big)^{n-2}$. We claim that, as $\delta/\ell\to0$,
\begin{equation}\label{eq:threePU}
\|PU\|^2=\Sob^{\frac n2}-c_1T(1+o(1)),\quad \int (PU)^{2^*}=\Sob^{\frac n2}-2^*c_1T(1+o(1)),\quad \int (PU)^2=c_2\delta^2(1+o(1)).
\end{equation}
We give the details to allow for $x$ approaching the boundary (see also the proof of \cite[Theorem~2.1]{FKK}). Set $h=U_{\delta,x}-PU$ and $D_\delta=(\Omega-x)/\delta$. Since $h$ is harmonic in $\Omega$ and equals $U_{\delta,x}$ on $\partial\Omega$, comparison with $\alpha_n\delta^{\frac{n-2}2}H(\cdot,x)$ gives
\[
\Big(1+\frac{\delta^2}{\ell^2}\Big)^{-\frac{n-2}2}\alpha_n\delta^{\frac{n-2}2}H(\cdot,x)
\le h\le\alpha_n\delta^{\frac{n-2}2}H(\cdot,x).
\]
In particular $h(x)\sim\alpha_n\delta^{\frac{n-2}2}\tau(x)$. Also $H(\cdot,x)\le\ell^{2-n}\le C\tau(x)$ by the maximum principle and the estimate on $\tau$. Hence
\[
\frac{h(x+\delta z)}{\alpha_n\delta^{\frac{n-2}2}\tau(x)}
\longrightarrow 1
\qquad\text{locally uniformly in }\R^n.
\]
Indeed, these harmonic functions are uniformly bounded on $D_\delta$, which contains $B_{\ell/\delta}(0)$, so their gradients tend to zero on compact sets by the interior gradient estimate.

Let $V_\delta(z)=\delta^{\frac{n-2}2}PU(x+\delta z)$ in $D_\delta$, extended by zero elsewhere. Then $0\le V_\delta\le U$ and $V_\delta\to U$ pointwise. On $D_\delta$ the quotient $(U-V_\delta)/T$ is uniformly bounded and tends to $\alpha_n$ at each fixed $z$. Thus, by dominated convergence,
\[
\frac1T\int_{D_\delta}U^{2^*-1}(U-V_\delta)\,dz
\longrightarrow \alpha_n\int_{\R^n}U^{2^*-1}\,dz=c_1.
\]
Replacing $U^{2^*-1}(U-V_\delta)$ by $U^{2^*}-V_\delta^{2^*}$ gives the limit $2^*c_1$ by the mean value theorem, with the same integrable majorant $C U^{2^*-1}$ after division by $T$. Since
\[
\int_{\R^n\setminus D_\delta}U^{2^*}\,dz=O\big((\delta/\ell)^n\big)=o(T),
\qquad
\|PU\|^2=\int_{D_\delta}U^{2^*-1}V_\delta\,dz,
\]
this proves the first two expansions in \eqref{eq:threePU}. Finally, since $U\in L^2(\R^n)$, dominated convergence gives
\[
\delta^{-2}\int_\Omega (PU)^2=\int_{\R^n}V_\delta^2\,dz\longrightarrow\int_{\R^n}U^2\,dz=c_2.
\]
Since $\varphi\in E_{\delta,x}$, we have $\int U_{\delta,x}^{2^*-1}\varphi=\langle PU,\varphi\rangle=0$. From $0\le U_{\delta,x}-PU\le C\min\big\{U_{\delta,x},\delta^{\frac{n-2}2}\ell^{2-n}\big\}$ and the H\"older inequality it follows that
\[
\Big|\int PU^{2^*-1}\varphi\Big|=\Big|\int(PU^{2^*-1}-U_{\delta,x}^{2^*-1})\varphi\Big|\le o\Big(\Big(\frac\delta\ell\Big)^{\frac{n-2}2}\Big)\|\varphi\|=o\big(T+\|\varphi\|^2\big).
\]
In the same way $\varepsilon\int PU|\varphi|\le C\varepsilon|U_{\delta,x}|_{\frac{2n}{n+2}}\|\varphi\|=o(\varepsilon\delta^2+\|\varphi\|^2)$, because $\varepsilon|U_{\delta,x}|^2_{\frac{2n}{n+2}}=o(\delta^2)$. Hence, if $v=PU+\varphi$,
\[
\begin{aligned}
\|v\|^2-\varepsilon\int v^2&=\Sob^{\frac n2}-c_1T-c_2\varepsilon\delta^2+\|\varphi\|^2+r,\\
\int|v|^{2^*}&=\Sob^{\frac n2}-2^*c_1T+\frac{2^*(2^*-1)}2\int PU^{2^*-2}\varphi^2+r,
\end{aligned}
\]
where $r$ denotes terms which are $o(T+\varepsilon\delta^2+\|\varphi\|^2)$. We insert this in \eqref{eq:quotient} and we expand. Since $\frac{n-2}2\,2^*=n$,
\[
nJ_\varepsilon(u_\varepsilon)=\Sob^{\frac n2}+\frac n2\big(-c_1T-c_2\varepsilon\delta^2+\|\varphi\|^2\big)+n\,c_1T-\frac n2(2^*-1)\int PU^{2^*-2}\varphi^2+r,
\]
which is \eqref{eq:one}.
\end{proof}

\subsection{Separation of the two peaks}\label{sec:separation}
Put $s_\varepsilon=\varepsilon^{\frac{n-2}{2(n-4)}}$, so that $s_\varepsilon^2=\varepsilon^{\frac{n-2}{n-4}}$ is the order of the second term in the energy. For a fixed smooth domain $D\subseteq\Omega$ let
\[
 b_\varepsilon(D)=\inf\big\{J_\varepsilon(v):\,v\in H_0^1(D)\setminus\{0\},\
 J_\varepsilon'(v)v=0\big\},
\]
where we extend $v$ by zero. We first record the one-peak energy on $D$.

\begin{lemma}\label{lem:lower}
For every fixed smooth domain $D\subseteq\Omega$,
\begin{equation}\label{eq:fixedenergy}
b_\varepsilon(D)=\frac1n\Sob^{\frac n2}+C_ns_\varepsilon^2\big(-\mathfrak m\,\hr_D^{p_n}+o(1)\big).
\end{equation}
\end{lemma}
\begin{proof}
This follows from \cite{FKK}. To identify the constant in our notation, let
$\delta=\kappa_n\,\varepsilon^{\frac1{n-4}}\,d^{\frac2{n-2}}$, as in \eqref{eq:rateone}. Then
\begin{equation}\label{eq:scaling}
\frac{c_1}2\tau_D(x)\delta^{n-2}-\frac{c_2}2\varepsilon\delta^2
=C_ns_\varepsilon^2\big(\tau_D(x)d^2-d^q\big).
\end{equation}
Choose $x$ minimizing $\tau_D$ and $d$ minimizing the right-hand side. By \eqref{eq:scalar}, \eqref{eq:threePU} and \eqref{eq:quotient}, the projection of $U_{\delta,x}$ on $H_0^1(D)$, multiplied by its Nehari factor, gives the upper bound in \eqref{eq:fixedenergy}. Conversely, by the Sobolev and Poincar\'e inequalities, $b_\varepsilon(D)\ge\frac1n\Sob^{\frac n2}\big(1-\frac\varepsilon{\lambda_1(D)}\big)^{\frac n2}$. Thus a nonnegative minimizing sequence with energy $b_\varepsilon(D)+o(s_\varepsilon^2)$ satisfies the assumptions of Proposition~\ref{prop:onepeak} in $D$. The remainder involving $\varphi$ in \eqref{eq:one} is nonnegative by coercivity. Minimizing the other two terms in $d$, including their factors $1+o(1)$, gives the lower bound by \eqref{eq:scalar} and $\tau_D(x)^{-\frac1{n-2}}\le\hr_D$.
\end{proof}

\begin{proposition}[Concentration at two distinct interior points]\label{prop:separation}
Let $u_\varepsilon$ be a least energy nodal solution of \eqref{eq:BN}. Let $x_{1,\varepsilon}$ be any maximum point and $x_{2,\varepsilon}$ any minimum point of $u_\varepsilon$. There is a constant $C>1$, depending only on $\Omega$ and $n$, such that for all sufficiently small $\varepsilon$,
\begin{equation}\label{eq:separation}
|x_{1,\varepsilon}-x_{2,\varepsilon}|\ge C^{-1},\qquad
\operatorname{dist}(x_{i,\varepsilon},\partial\Omega)\ge C^{-1},\qquad i=1,2.
\end{equation}
The rates of concentration are comparable: there are $\delta_i=\delta_{i,\varepsilon}>0$ such that
\begin{equation}\label{eq:peakheights}
 C^{-1}\varepsilon^{\frac1{n-4}}\le\delta_i\le C\varepsilon^{\frac1{n-4}},\qquad
 \delta_i^{\frac{n-2}2}|u_\varepsilon(x_{i,\varepsilon})|\longrightarrow\alpha_n,\qquad i=1,2,
\end{equation}
and
\begin{equation}\label{eq:extremaprofile}
 u_\varepsilon=PU_{\delta_1,x_{1,\varepsilon}}-PU_{\delta_2,x_{2,\varepsilon}}+o(1)
 \quad\text{in }H_0^1(\Omega).
\end{equation}
\end{proposition}

\begin{proof}
\step{1} \emph{An energy bound for each sign.}
For any two fixed disjoint smooth domains $D_1,D_2\subset\Omega$, the difference of two nonnegative Nehari functions on $D_1$ and $D_2$, extended by zero, belongs to $\mathcal M_\varepsilon$. Hence
\begin{equation}\label{eq:testpair}
m_\varepsilon\le b_\varepsilon(D_1)+b_\varepsilon(D_2).
\end{equation}
Choose the pair in \eqref{eq:fixedpair}. Applying \eqref{eq:fixedenergy} on $D_1,D_2$ and $\Omega$, and recalling that $\mathfrak m>0$, we find $\eta>0$ such that
\[
m_\varepsilon\le b_\varepsilon(\Omega)+\frac1n\Sob^{\frac n2}-\eta s_\varepsilon^2 .
\]
Both $u_\varepsilon^+$ and $u_\varepsilon^-$ belong to the Nehari manifold and their energies add up to $m_\varepsilon$. Thus, for either $v=u_\varepsilon^+$ or $v=u_\varepsilon^-$,
\begin{equation}\label{eq:signgain}
 b_\varepsilon(\Omega)\le J_\varepsilon(v)\le\frac1n\Sob^{\frac n2}-\eta s_\varepsilon^2 .
\end{equation}
Only the fixed comparison domains enter this estimate.

\step{2} \emph{The rates and the error.}
By \eqref{eq:signgain} and \eqref{eq:fixedenergy}, $J_\varepsilon(v)\to\frac1n\Sob^{\frac n2}$. Proposition~\ref{prop:onepeak} gives, up to a subsequence,
\[
 v=a(PU_{\delta,y}+\varphi),\qquad a\to1,\qquad \varphi\in E_{\delta,y}.
\]
Combining \eqref{eq:one} with \eqref{eq:signgain} and using coercivity, we obtain
\begin{equation}\label{eq:deficit}
 \eta s_\varepsilon^2+C^{-1}\big(\tau(y)\delta^{n-2}+\|\varphi\|^2\big)
 \le C\varepsilon\delta^2 .
\end{equation}
Since $s_\varepsilon^2=\varepsilon^{1+\frac2{n-4}}$, the first term gives $\delta\ge C^{-1}\varepsilon^{\frac1{n-4}}$. Since $\inf_\Omega\tau>0$, the second gives $\delta^{n-4}\le C\varepsilon$. Substituting these bounds into \eqref{eq:deficit}, we obtain
\begin{equation}\label{eq:wholebounds}
 C^{-1}\varepsilon^{\frac1{n-4}}\le\delta\le C\varepsilon^{\frac1{n-4}},
 \qquad \tau(y)\le C,\qquad \|\varphi\|\le Cs_\varepsilon .
\end{equation}
In particular, $y$ stays away from $\partial\Omega$.

\step{3} \emph{The centres cannot coalesce.}
Extend $v$ by zero and write $v=a U_{\delta,y}+w$. By orthogonality of the projection and \eqref{eq:threePU},
\[
 \int_{\R^n}|\nabla(U_{\delta,y}-PU_{\delta,y})|^2
 =\Sob^{\frac n2}-\|PU_{\delta,y}\|^2=O(\delta^{n-2}).
\]
Hence \eqref{eq:wholebounds} and the Sobolev inequality give
$|\nabla w|_2+|w|_{2^*}\le C\delta^{\frac{n-2}2}$, with norms taken on $\R^n$.
Using indices $1,2$ for the two signs, we deduce from $u_\varepsilon^+u_\varepsilon^-=0$ that
\[
 \min_{i=1,2}\frac{\alpha_n a_i}{(\delta_i^2+|x-y_i|^2)^{\frac{n-2}2}}
 \le \sum_{i=1}^2\frac{|w_i(x)|}{\delta_i^{\frac{n-2}2}}
 \qquad\text{a.e. in }\R^n .
\]
The right-hand side is bounded in $L^{2^*}(\R^n)$. If both centres converged to $z$, Fatou's lemma would give $|x-z|^{2-n}\in L^{2^*}(\R^n)$, a contradiction. Thus, up to a subsequence, $y_i\to\xi_i\in\Omega$ with $\xi_1\ne\xi_2$.

\step{4} \emph{The maximum and minimum points.}
Fix either sign, omit the index $i$ and let $x_\varepsilon$ be a maximum point of $v$. Put
\[
 f_\varepsilon(z)=\delta^{\frac{n-2}2}v(y+\delta z),\qquad
 z_\varepsilon=\frac{x_\varepsilon-y}{\delta},\qquad
 L_\varepsilon=f_\varepsilon(z_\varepsilon)=\max f_\varepsilon .
\]
By the estimate on $w$ in Step~3 and $a\to1$, $f_\varepsilon\to U$ strongly in $L^{2^*}(\R^n)$, so $\liminf L_\varepsilon\ge\alpha_n$. For each $\varepsilon$ the solution is continuous up to the boundary by \cite{BK} and elliptic regularity. The zero extension satisfies
\[
 -\Delta f_\varepsilon\le f_\varepsilon^{2^*-1}+\varepsilon\delta^2 f_\varepsilon
 \le K_\varepsilon:=L_\varepsilon^{2^*-1}+\varepsilon\delta^2L_\varepsilon
 \quad\text{in }\mathcal D'(\R^n).
\]
Indeed, test the equation for $u_\varepsilon$ or $-u_\varepsilon$ with $\psi\min\{v/h,1\}$, where $0\le\psi\in C_c^\infty(\R^n)$. Drop the nonnegative term containing $|\nabla v|^2$, let $h\downarrow0$ and rescale. The mean value inequality for the subharmonic function
$f_\varepsilon(z)+K_\varepsilon|z-z_\varepsilon|^2/(2n)$ gives, for every $r>0$,
\begin{equation}\label{eq:peakmean}
 L_\varepsilon\le\frac1{|B_r|}\int_{B_r(z_\varepsilon)} f_\varepsilon(z)\,dz
 +\frac{K_\varepsilon r^2}{2(n+2)} .
\end{equation}
If $L_\varepsilon\to\infty$ along a subsequence, take $r=L_\varepsilon^{-\frac2{n-2}}$. For small $\varepsilon$ the last term is at most $L_\varepsilon/2$. By H\"older's inequality,
\[
 \int_{B_r(z_\varepsilon)}f_\varepsilon^{2^*}\,dz
 \ge |B_r|\Big(\frac{L_\varepsilon}2\Big)^{2^*}=2^{-2^*}|B_1|,
\]
since $\frac{2n}{n-2}=2^*$. This contradicts the strong convergence in $L^{2^*}(\R^n)$ as $r\to0$.

Thus $K_\varepsilon$ is bounded. If $|z_\varepsilon|\to\infty$, the average in \eqref{eq:peakmean} tends to zero for each fixed $r$. Letting $r\downarrow0$ contradicts $\liminf L_\varepsilon\ge\alpha_n$. For any subsequence with $z_\varepsilon\to z_0$, the same two limits give
\[
 \alpha_n\le\liminf L_\varepsilon\le\limsup L_\varepsilon
 \le U(z_0)\le\alpha_n .
\]
The unique maximum of $U$ is at the origin. Hence $x_\varepsilon=y+o(\delta)$ and $L_\varepsilon\to\alpha_n$. This proves \eqref{eq:separation} and \eqref{eq:peakheights}, with uniform bounds since the argument applies to every sequence of minimizers and every choice of extrema. Finally, translation is continuous in $\mathcal D^{1,2}(\R^n)$, so replacing $y$ by $x_\varepsilon$ in $U_{\delta,y}$ costs $o(1)$ in the norm of the gradient. Subtracting the two decompositions and applying the orthogonal projection $P$ gives \eqref{eq:extremaprofile}.
\end{proof}

\subsection{The interaction between the two peaks}
Now we consider the two peaks together. When we pass to the limit, the condition $u_\varepsilon^+u_\varepsilon^-=0$ becomes a condition on two functions with one pole each. The following lemma shows that it produces the interaction term of $F$. It is the partition identity in the form which is needed here.

\begin{lemma}\label{lem:limit}
Let $\xi_1\ne\xi_2$ in $\Omega$ and $\Phi_1,\Phi_2\in H_0^1(\Omega)$ be such that the functions $W_i=G(\cdot,\xi_i)+\Phi_i$ satisfy
\[
W_1\ge0,\qquad W_2\ge0,\qquad W_1W_2=0\qquad\text{a.e. in }\Omega .
\]
Then $\int_\Omega\nabla\Phi_1\cdot\nabla\Phi_2=c\,G(\xi_1,\xi_2)$. In particular, for all $d_1,d_2>0$,
\begin{equation}\label{eq:limit}
\frac1c\big(d_1^2\|\Phi_1\|^2+d_2^2\|\Phi_2\|^2\big)\ge2G(\xi_1,\xi_2)\,d_1d_2,
\end{equation}
with equality if and only if $d_1\Phi_1=d_2\Phi_2$.
\end{lemma}

\begin{proof}
We write $G_i=G(\cdot,\xi_i)$.

\step{1} \emph{The mean value of $W_2$ at $\xi_1$ is zero.} Let $B_r=B_r(\xi_1)$ with $r$ small and $A_r=\{W_1=0\}\cap B_r$. In $A_r$ we have $|\Phi_1|=G_1\ge Cr^{2-n}$, so that
\[
|A_r|\,r^{-2n}\le C\int_{B_r}|\Phi_1|^{2^*}=o(1),\qquad\text{that is,}\qquad |A_r|=o(r^{2n}).
\]
As $W_1W_2=0$, $W_2=0$ a.e.\ in $B_r\setminus A_r$. Since $W_2\in L^{2^*}(B_r)$, by the H\"older inequality
\[
\frac1{|B_r|}\int_{B_r}W_2\le\frac1{|B_r|}\,|A_r|^{\frac{n+2}{2n}}\,\Big(\int_{B_r}W_2^{2^*}\Big)^{\frac1{2^*}}=o\big(r^{-n+n+2}\big)\to0 .
\]
Hence the mean value of $\Phi_2$ on $B_r(\xi_1)$ tends to $-G(\xi_1,\xi_2)$ as $r\to0$. In the same way the mean value of $\Phi_1$ on $B_r(\xi_2)$ tends to $-G(\xi_1,\xi_2)$.

\step{2} \emph{The integral of $\nabla G_1\cdot\nabla\Phi_2$.} The functions $W_1$ and $W_2$ are in $H^1_{\rm loc}(\overline\Omega\setminus\{\xi_1,\xi_2\})$ and $W_1W_2=0$, so that $\nabla W_1\cdot\nabla W_2=0$ a.e., that is,
\begin{equation}\label{eq:zero}
\nabla G_1\cdot\nabla G_2+\nabla G_1\cdot\nabla\Phi_2+\nabla\Phi_1\cdot\nabla G_2+\nabla\Phi_1\cdot\nabla\Phi_2=0\qquad\text{a.e. in }\Omega .
\end{equation}
Near $\xi_1$ the first, the third and the fourth term are integrable, because $|\nabla G_1|\le C|x-\xi_1|^{1-n}$ and $\nabla G_2$ is bounded there. Hence $\nabla G_1\cdot\nabla\Phi_2$ is integrable near $\xi_1$, and it is clearly integrable elsewhere. Let $\nu_r$ be the uniform probability measure on $B_r(\xi_1)$ and $g_r=\int G(\cdot,y)\,d\nu_r(y)\in H_0^1(\Omega)$. Then
\[
\int_\Omega\nabla g_r\cdot\nabla\Phi_2=c\int\Phi_2\,d\nu_r\longrightarrow-c\,G(\xi_1,\xi_2).
\]
On the other hand $\nabla g_r=\vartheta_r\nabla(|x-\xi_1|^{2-n})-\nabla\int H(\cdot,y)\,d\nu_r(y)$, with $\vartheta_r(x)=\min\big\{1,\big(\frac{|x-\xi_1|}r\big)^n\big\}$. Hence $|\nabla g_r\cdot\nabla\Phi_2|\le|\nabla G_1\cdot\nabla\Phi_2|+C|\nabla\Phi_2|$ and $\nabla g_r\to\nabla G_1$ a.e. By dominated convergence
\[
\int_\Omega\nabla G_1\cdot\nabla\Phi_2=-c\,G(\xi_1,\xi_2),\qquad\text{and similarly}\qquad\int_\Omega\nabla\Phi_1\cdot\nabla G_2=-c\,G(\xi_1,\xi_2).
\]
It remains the integral of $\nabla G_1\cdot\nabla G_2$, which is integrable in $\Omega$. The function $G_2$ is not in $H_0^1(\Omega)$, but $-\Delta G_2=c\,\delta_{\xi_2}$ and $g_r$ is smooth near $\xi_2$, so that $\int_\Omega\nabla g_r\cdot\nabla G_2=c\,g_r(\xi_2)\to c\,G(\xi_1,\xi_2)$. By dominated convergence, as above, $\int_\Omega\nabla G_1\cdot\nabla G_2=c\,G(\xi_1,\xi_2)$.

\step{3} \emph{Conclusion.} We integrate \eqref{eq:zero}. By Step 2
\[
c\,G(\xi_1,\xi_2)-c\,G(\xi_1,\xi_2)-c\,G(\xi_1,\xi_2)+\int_\Omega\nabla\Phi_1\cdot\nabla\Phi_2=0,
\]
which is the claim. Then \eqref{eq:limit} is $\|d_1\Phi_1-d_2\Phi_2\|^2\ge0$.
\end{proof}

If $\omega_1,\omega_2$ are disjoint domains, $\xi_i\in\omega_i$ and $W_i=G_{\omega_i}(\cdot,\xi_i)$, extended by zero, then $\|\Phi_i\|^2=c\,(\tau_{\omega_i}(\xi_i)-\tau(\xi_i))$, and \eqref{eq:limit} is the inequality which follows from Proposition~\ref{prop:identity}. In Lemma~\ref{lem:limit} there are no domains: we only assume that $W_1W_2=0$ almost everywhere, and this condition is preserved when we pass to the limit in $u_\varepsilon^+u_\varepsilon^-=0$.

\subsection{From the limit profile to the nodal domains}
The last preliminary result goes back from the points to the domains: if we know the limit profile of a solution, we know its nodal domains. It is used also in Section~\ref{sec:solball}. Recall that $s_\varepsilon=\varepsilon^{\frac{n-2}{2(n-4)}}$ and that $c_0$ is the constant in \eqref{eq:constants}.

\begin{lemma}\label{lem:profile}
Let $w_\varepsilon$ be sign-changing solutions of \eqref{eq:BN} with $J_\varepsilon(w_\varepsilon)\to\frac2n\Sob^{\frac n2}$. Assume that there are $d_1,d_2>0$ and $\xi_1\ne\xi_2$ in $\Omega$ such that, for every neighbourhood $A$ of $\{\xi_1,\xi_2\}$, $s_\varepsilon^{-1}w_\varepsilon$ converges in $L^{2^*}(\Omega\setminus A)$ to
\[
w_0=c_0\big[d_1G(\cdot,\xi_1)-d_2G(\cdot,\xi_2)\big].
\]
\begin{enumerate}[label=(\roman*)]
\item If $\varepsilon$ is small, $w_\varepsilon$ has exactly two nodal domains $\omega_\varepsilon^+=\{w_\varepsilon>0\}$ and $\omega_\varepsilon^-=\{w_\varepsilon<0\}$.
\item $s_\varepsilon^{-1}w_\varepsilon\to w_0$ in $C^1_{\rm loc}(\overline\Omega\setminus\{\xi_1,\xi_2\})$.
\item Assume that $(d_1,d_2,\xi_1,\xi_2)$ is a minimum point of $F$, and let $(\omega_1,\omega_2)$ be the corresponding optimal pair. For all compact sets $K_1\subset\omega_1$ and $K_2\subset\omega_2$ one has $K_1\subset\omega_\varepsilon^+$ and $K_2\subset\omega_\varepsilon^-$ if $\varepsilon$ is small, and
\[
\hr_{\omega_\varepsilon^+}\to\hr_{\omega_1},\qquad \hr_{\omega_\varepsilon^-}\to\hr_{\omega_2},\qquad \hr_{\omega_\varepsilon^+}^{p_n}+\hr_{\omega_\varepsilon^-}^{p_n}\to \mathfrak R_\Omega .
\]
\end{enumerate}
\end{lemma}

\begin{proof}
\step{1} \emph{The number of nodal domains.} Let $\omega$ be a nodal domain of $w_\varepsilon$. The function $w$ which is equal to $w_\varepsilon$ in $\omega$ and to zero elsewhere belongs to $H_0^1(\Omega)$. Testing \eqref{eq:BN} with $w$ we get
\[
\Big(1-\frac\varepsilon{\lambda_1(\Omega)}\Big)\int_\omega|\nabla w_\varepsilon|^2\le\int_\omega|\nabla w_\varepsilon|^2-\varepsilon\int_\omega w_\varepsilon^2=\int_\omega|w_\varepsilon|^{2^*}\le\Big(\frac1{\Sob}\int_\omega|\nabla w_\varepsilon|^2\Big)^{\frac{2^*}2}.
\]
Since $\frac{2^*}2-1=\frac2{n-2}$, we obtain
\[
\int_\omega|\nabla w_\varepsilon|^2\ge\Big(1-\frac\varepsilon{\lambda_1(\Omega)}\Big)^{\frac{n-2}2}\Sob^{\frac n2},\qquad\text{and then}\qquad \int_\omega|w_\varepsilon|^{2^*}\ge\Big(1-\frac\varepsilon{\lambda_1(\Omega)}\Big)^{\frac n2}\Sob^{\frac n2}.
\] On the other hand $\frac1n\int_\Omega|w_\varepsilon|^{2^*}=J_\varepsilon(w_\varepsilon)\to\frac2n\Sob^{\frac n2}$. So there are at most two nodal domains. Since $w_\varepsilon$ changes sign, they are exactly two.

\step{2} \emph{The profile.} Let $\widehat w_\varepsilon=s_\varepsilon^{-1}w_\varepsilon$ and let $A$ be a neighbourhood of $\{\xi_1,\xi_2\}$. By assumption $\widehat w_\varepsilon\to w_0$ in $L^{2^*}(\Omega\setminus A)$. Moreover
\[
-\Delta\widehat w_\varepsilon=\big(|w_\varepsilon|^{\frac4{n-2}}+\varepsilon\big)\widehat w_\varepsilon\quad\text{in }\Omega,\qquad \widehat w_\varepsilon=0\quad\text{on }\partial\Omega,
\]
and the norm of $|w_\varepsilon|^{\frac4{n-2}}+\varepsilon$ in $L^{\frac n2}(\Omega\setminus A)$ tends to zero. By the Brezis--Kato argument, localized in $\overline\Omega\setminus A$, $\widehat w_\varepsilon$ is bounded in $L^s(\Omega\setminus A')$ for every $s<\infty$ and every neighbourhood $A'$ of $\overline A$, and then, by elliptic regularity up to the boundary, in $L^\infty(\Omega\setminus A')$. So $w_\varepsilon\to0$ uniformly in $\Omega\setminus A'$, the right-hand side of the equation tends to zero uniformly there, and $\widehat w_\varepsilon$ is bounded in $W^{2,s}(\Omega\setminus A'')$ for every $s<\infty$ and every neighbourhood $A''$ of $\overline{A'}$. By compactness $\widehat w_\varepsilon\to w_0$ in $C^1(\overline\Omega\setminus A'')$. Since $A$ is arbitrary, (ii) is proved.

\step{3} \emph{Convergence of the nodal domains.} By Proposition~\ref{prop:S}, $\omega_1$ and $\omega_2$ are the sets where $w_0>0$ and $w_0<0$, with the poles included. Let $K_1\subset\omega_1$ be compact. We enlarge it, so that it contains a closed ball $\overline B_r(\xi_1)\subset\omega_1$. On $K_1\setminus B_r(\xi_1)$ the function $w_0$ has a positive minimum, and by Step 2 $w_\varepsilon>0$ there if $\varepsilon$ is small. Similarly $w_\varepsilon<0$ on $\partial B_r(\xi_2)$, if $\overline B_r(\xi_2)\subset\omega_2$. If $w_\varepsilon$ were negative at some point of $B_r(\xi_1)$, this ball would contain a nodal domain, which would be different from the negative nodal domain which intersects $\partial B_r(\xi_2)$, and there would be at least three nodal domains, in contradiction with Step 1. Hence $w_\varepsilon\ge0$ in $B_r(\xi_1)$, and $w_\varepsilon>0$ there by the strong maximum principle. So $K_1\subset\omega_\varepsilon^+$, and the same argument gives $K_2\subset\omega_\varepsilon^-$.

Let $\eta>0$. Since $\omega_1$ can be exhausted by domains with compact closure in it, and the corresponding Green functions converge to $G_{\omega_1}$, there is a domain $\omega'$ with $\overline{\omega'}\subset\omega_1$ and $\hr_{\omega'}>\hr_{\omega_1}-\eta$. For $\varepsilon$ small $\omega'\subset\omega_\varepsilon^+$, hence $\hr_{\omega_\varepsilon^+}\ge\hr_{\omega'}>\hr_{\omega_1}-\eta$. Thus $\liminf\hr_{\omega_\varepsilon^+}\ge\hr_{\omega_1}$, and similarly $\liminf\hr_{\omega_\varepsilon^-}\ge\hr_{\omega_2}$. On the other hand $\omega_\varepsilon^+$ and $\omega_\varepsilon^-$ are disjoint domains, so that by the optimality of $(\omega_1,\omega_2)$
\[
\hr_{\omega_\varepsilon^+}^{p_n}+\hr_{\omega_\varepsilon^-}^{p_n}\le \mathfrak R_\Omega=\hr_{\omega_1}^{p_n}+\hr_{\omega_2}^{p_n} .
\] Hence both the harmonic radii converge, and (iii) follows. We observe that the inclusion of the compact sets gives only a bound from below for the radii. The bound from above comes from the optimality of $(\omega_1,\omega_2)$, and for this reason in (iii) we need a minimum point of $F$.
\end{proof}

\subsection{Proof of Theorem~\ref{thm:nodal}}\label{sec:proof}
\step{1} \emph{The sharp upper bound.}
For every pair of disjoint smooth domains $D_1,D_2\subset\Omega$, \eqref{eq:testpair} and \eqref{eq:fixedenergy} give
\[
 \limsup_{\varepsilon\to0}\frac{m_\varepsilon-\frac2n\Sob^{\frac n2}}{C_ns_\varepsilon^2}
 \le -\mathfrak m\big(\hr_{D_1}^{p_n}+\hr_{D_2}^{p_n}\big).
\]
Every domain can be exhausted by smooth subdomains. Along such an exhaustion the Green functions increase to the Green function of the domain, so the harmonic radii converge to its harmonic radius by \eqref{eq:hr}. Taking the supremum of the sum of the powers of the radii and using $\mathfrak m>0$, we obtain
\begin{equation}\label{eq:upper}
 \limsup_{\varepsilon\to0}\frac{m_\varepsilon-\frac2n\Sob^{\frac n2}}{C_ns_\varepsilon^2}\le -\mathfrak m\,\mathfrak R_\Omega .
\end{equation}

\step{2} \emph{The orthogonal decomposition.}
We keep the decomposition obtained in Step~2 of the proof of Proposition~\ref{prop:separation}, writing $x_i$ for $y_i$. Thus
\[
 u_\varepsilon^+=a_1(PU_1+\varphi_1),\qquad
 u_\varepsilon^-=a_2(PU_2+\varphi_2),\qquad U_i=U_{\delta_i,x_i}.
\]
By \eqref{eq:wholebounds} and Step~4 of the same proof,
\begin{equation}\label{eq:bounds}
 a_i\to1,\qquad \varphi_i\in E_{\delta_i,x_i},\qquad
 \|\varphi_i\|\le Cs_\varepsilon,\qquad x_i=x_{i,\varepsilon}+o(\delta_i).
\end{equation}
Writing $\delta_i=\kappa_n\,\varepsilon^{\frac1{n-4}}\,d_{i,\varepsilon}^{\frac2{n-2}}$, we may assume that $d_{i,\varepsilon}\to d_i>0$ and $x_i\to\xi_i\in\Omega$ with $\xi_1\ne\xi_2$.

\step{3} \emph{Passage to the limit.} Let $\varphi_i=c_0s_\varepsilon d_{i,\varepsilon}\Phi_{i,\varepsilon}$. By \eqref{eq:bounds} we may assume that $\Phi_{i,\varepsilon}\rightharpoonup\Phi_i$ in $H_0^1(\Omega)$ and $\Phi_{i,\varepsilon}\to\Phi_i$ a.e. Since
\[
\frac{PU_i}{c_0s_\varepsilon d_{i,\varepsilon}}\to G(\cdot,\xi_i)\qquad\text{in }C^1_{\rm loc}(\overline\Omega\setminus\{\xi_i\}),
\]
the functions $W_i=G(\cdot,\xi_i)+\Phi_i$ satisfy the assumptions of Lemma~\ref{lem:limit}.

Now we pass to the limit in $\mathcal Q$. Let $\Phi_{i,\varepsilon}=\Phi_i+R_{i,\varepsilon}$ with $R_{i,\varepsilon}\rightharpoonup0$. The functions $PU_i^{2^*-2}$ are bounded in $L^{\frac n2}(\Omega)$ and tend to zero in $L^{\frac n2}$ away from $\xi_i$, hence $\int PU_i^{2^*-2}\Phi_i^2\to0$ and, by the H\"older inequality, $\int PU_i^{2^*-2}\Phi_iR_{i,\varepsilon}\to0$. Therefore
\[
\mathcal Q_{\delta_i,x_i}(\Phi_{i,\varepsilon})=\|\Phi_i\|^2+\mathcal Q_{\delta_i,x_i}(R_{i,\varepsilon})+o(1).
\]
To apply the coercivity estimate of Proposition~\ref{prop:onepeak} to the remainder, we first show that its orthogonal projection onto $E_{\delta_i,x_i}^\perp$ tends to zero. Fix $i$ and write $\delta=\delta_i$, $x=x_i$. Consider the functions
\[
Z_0=PU_{\delta,x},\qquad Z_1=\delta\partial_\delta PU_{\delta,x},\qquad
Z_{j+1}=\delta\partial_{x^j}PU_{\delta,x}\quad(1\le j\le n).
\]
After extension by zero and rescaling as $\delta^{\frac{n-2}2}Z_k(x+\delta z)$, they converge strongly in $\mathcal D^{1,2}(\R^n)$ to
\[
U,\qquad -\frac{n-2}{2}U-z\cdot\nabla U,\qquad -\partial_j U\quad(1\le j\le n),
\]
respectively. Indeed, $P$ commutes with differentiation in the parameters, so the rescaled functions are the orthogonal projections of these profiles onto $H_0^1((\Omega-x)/\delta)$. The rescaled domains eventually contain every compact subset of $\R^n$, and the convergence follows by density of $C_c^\infty(\R^n)$.

The limiting profiles are linearly independent. Thus the Gram matrix $(\langle Z_k,Z_l\rangle)_{k,l=0}^{n+1}$ converges to a positive definite matrix and its inverse is uniformly bounded. Moreover, $Z_k\rightharpoonup0$ in $H_0^1(\Omega)$ by concentration at $\xi_i$. Since $\Phi_{i,\varepsilon}\in E_{\delta,x}$, we have
\[
\langle R_{i,\varepsilon},Z_k\rangle=-\langle\Phi_i,Z_k\rangle=o(1)
\qquad(0\le k\le n+1).
\]
The bound on the inverse Gram matrix now gives $R_{i,\varepsilon}=R_{i,\varepsilon}^{\parallel}+o(1)$ in $H_0^1(\Omega)$, where $R_{i,\varepsilon}^{\parallel}$ is the orthogonal projection onto $E_{\delta,x}$. Since $R_{i,\varepsilon}$ is bounded and the bilinear forms associated with $\mathcal Q_{\delta,x}$ are uniformly bounded by H\"older's and Sobolev's inequalities, we obtain
\[
\mathcal Q_{\delta,x}(R_{i,\varepsilon})
=\mathcal Q_{\delta,x}(R_{i,\varepsilon}^{\parallel})+o(1)
\ge\kappa_0\|R_{i,\varepsilon}^{\parallel}\|^2+o(1)
=\kappa_0\|R_{i,\varepsilon}\|^2+o(1).
\]

By \eqref{eq:c1c}, $\frac{c_0^2}{2C_n}=\frac{\alpha_n^2}{c_1}=\frac1c$. Summing \eqref{eq:one} for $u_\varepsilon^+$ and $u_\varepsilon^-$, and using \eqref{eq:scaling},
\begin{equation}\label{eq:sum}
\frac{m_\varepsilon-\frac2n\Sob^{\frac n2}}{C_ns_\varepsilon^2}\ge\sum_{i=1}^2\Big(\tau(\xi_i)d_i^2-d_i^q+\frac{d_i^2}c\|\Phi_i\|^2+\frac{\kappa_0d_i^2}c\|R_{i,\varepsilon}\|^2\Big)+o(1).
\end{equation}
By Lemma~\ref{lem:limit} the right-hand side is not smaller than
\[
F(d_1,d_2,\xi_1,\xi_2)+\frac{\kappa_0}c\sum_{i=1}^2d_i^2\|R_{i,\varepsilon}\|^2+o(1)\ge -\mathfrak m\,\mathfrak R_\Omega+\frac{\kappa_0}c\sum_{i=1}^2d_i^2\|R_{i,\varepsilon}\|^2+o(1),
\]
while by \eqref{eq:upper} the limsup of the left-hand side is at most $-\mathfrak m\,\mathfrak R_\Omega$. Hence all the inequalities are equalities in the limit. This proves \eqref{eq:menergy} along the subsequence, hence for $\varepsilon\to0$. Moreover $(d_1,d_2,\xi_1,\xi_2)$ is a minimum point of $F$, $R_{i,\varepsilon}\to0$ in $H_0^1(\Omega)$, and $d_1\Phi_1=d_2\Phi_2$ by the case of equality in Lemma~\ref{lem:limit}.

\step{4} \emph{The profile.} By the local $C^1$ convergence of the normalized projections in Step 3 and the strong convergence of $\Phi_{i,\varepsilon}$, outside every neighbourhood of $\{\xi_1,\xi_2\}$, $s_\varepsilon^{-1}u_\varepsilon=s_\varepsilon^{-1}(u_\varepsilon^+-u_\varepsilon^-)$ converges in $H^1$ to
\[
c_0\big[d_1G(\cdot,\xi_1)+d_1\Phi_1-d_2G(\cdot,\xi_2)-d_2\Phi_2\big]=c_0\big[d_1G(\cdot,\xi_1)-d_2G(\cdot,\xi_2)\big].
\]
Hence Lemma~\ref{lem:profile}(ii) completes the proof of (a), and (i) and (iii) give (b). \qed

\begin{remark}
For $u\in\mathcal M_\varepsilon$ the energy is the sum of the energies of $u^+$ and $u^-$. Hence each peak is studied separately, with the expansion for \emph{one} peak, and the interaction enters only through the constraint $u^+u^-=0$. In the limit this constraint becomes the one on the domains, and Lemma~\ref{lem:limit} is the identity \eqref{eq:identity-intro} read in the opposite direction.
\end{remark}

\section{Classification of the critical points in the ball}\label{sec:setup}
We have seen that the least energy nodal solutions, the optimal partitions and the minimum points of $F$ are three aspects of the same problem. In this section, in Section~\ref{sec:partpn} and in Appendix~\ref{sec:proofclass}, $\Omega=B$. In the ball $G$ and $\tau$ are explicit, and we can solve the problem for $F$. The question of the introduction, whether the two half-balls are optimal, becomes: \emph{is the minimum point of $F$ symmetric?} In this section we write $F$ in the ball, we give the answer (Theorem~\ref{thm:classification}), we collect the properties of the critical points which we use in the next sections, and we explain the idea of the proof. The complete proof is in Appendix~\ref{sec:proofclass}.

\subsection{The function $F$ in the ball}
In the ball
\[
G(x,y)=\frac1{|x-y|^{n-2}}-\frac1{\big(1-2\,x\cdot y+|x|^2|y|^2\big)^{\frac{n-2}2}},\qquad
\tau(x)=\frac1{(1-|x|^2)^{n-2}} .
\]
The next lemma allows us to take the two points on a diameter.
\begin{lemma}\label{lem:diameter}
At fixed $|\xi_1|$ and $|\xi_2|$, $G(\xi_1,\xi_2)$ is a strictly increasing function of $\xi_1\cdot\xi_2$, with positive derivative. In particular
\[
G(\xi_1,\xi_2)\ge G(-|\xi_1|e_1,|\xi_2|e_1),
\]
with equality if and only if $\xi_1\cdot\xi_2=-|\xi_1||\xi_2|$.
\end{lemma}

\begin{proof}
Keeping $|\xi_1|$ and $|\xi_2|$ fixed, we differentiate the explicit formula for $G$ with respect to $u=\xi_1\cdot\xi_2$. We obtain
\[
\frac{\partial G}{\partial u}
=(n-2)\left[
\frac{1}{(|\xi_1|^2+|\xi_2|^2-2u)^{n/2}}
-\frac{1}{(1+|\xi_1|^2|\xi_2|^2-2u)^{n/2}}
\right]>0,
\]
since
\[
1+|\xi_1|^2|\xi_2|^2-2u
=|\xi_1-\xi_2|^2+(1-|\xi_1|^2)(1-|\xi_2|^2)>|\xi_1-\xi_2|^2 .
\]
The conclusion follows from $u\ge-|\xi_1||\xi_2|$.
\end{proof}

Let $(d_1,d_2,\xi_1,\xi_2)\in\widetilde\D$. By Lemma~\ref{lem:diameter}, $F(d_1,d_2,\xi_1,\xi_2)\ge F(d_1,d_2,-|\xi_1|e_1,|\xi_2|e_1)$, with equality only if the two points lie on opposite rays. Moreover, if the two points do not lie on a diameter, we can rotate $\xi_1$ and change $\xi_1\cdot\xi_2$; the derivative of $F$ along this rotation is not zero, so that the configuration is not critical. Hence every critical point of $F$ lies, up to a rotation, on the diameter in the direction of $e_1$, and we can take $\xi_1=se_1$, $\xi_2=te_1$ with $-1<s<t<1$. Conversely, a critical point of the restriction of $F$ to these configurations is a critical point of $F$, because $F$ is invariant under the rotations which fix the $e_1$-axis, and then the derivatives of $F$ with respect to $\xi_1$ and $\xi_2$ are parallel to $e_1$. In this way we get a function of four variables, which we denote again by $F$.

Recall that
\begin{equation}\label{eq:qball}
q=\frac4{n-2}.
\end{equation}
On the diameter, the Robin and Green functions are given by
\begin{equation}\label{heg}
h(s)=\tau(se_1)=\frac{1}{(1-s^2)^{n-2}},\qquad
g(s,t)=G(se_1,te_1)=\frac{1}{(t-s)^{n-2}}-\frac{1}{(1-st)^{n-2}}.
\end{equation}
Thus, on the set
\[
\D=\{(d_1,d_2,s,t)\in\R^4:\ d_1,d_2>0,\ -1<s<t<1\},
\]
the function in \eqref{eq:Ffull} takes the form
\begin{equation}\label{eq:F}
F(d_1,d_2,s,t)=h(s)d_1^2+h(t)d_2^2+2g(s,t)\,d_1d_2-d_1^q-d_2^q .
\end{equation}
The reflection
\[
R(d_1,d_2,s,t)=(d_2,d_1,-t,-s)
\]
exchanges the two peaks and reflects the diameter. We call a point of $\D$ \emph{symmetric} if it is fixed by $R$, that is, if it has the form $(d,d,-r,r)$.

Since $h(0)=1$, applying \eqref{eq:pn} with $\tau=1$ gives the lowest energy of a single peak at the centre of the ball,
\begin{equation}\label{eq:E1}
\min_{d>0}\big(d^2-d^q\big)=-\mathfrak m .
\end{equation}

\subsection{The critical points of $F$}
The natural candidate for the minimum is the symmetric configuration: two antipodal points with equal rates of concentration. In terms of partitions, it corresponds to the two half-balls. The next theorem says when this is true, and it describes all the critical points of $F$.

\begin{theorem}[Critical points of $F$]\label{thm:classification}
The function $F$ has exactly one symmetric critical point in $\D$, which we denote by
\[
z_n=(d_n,d_n,-r_n,r_n);
\]
the radius $r_n$ is the unique solution in $(0,1)$ of an explicit algebraic equation and $d_n$ is an explicit function of $r_n$, see Proposition~\ref{prop:Fball}(a). It is nondegenerate, and $r_n\to\sqrt2-1$ as $n\to\infty$. Moreover:
\begin{enumerate}[label=(\alph*)]
\item if $n\ge26$, $z_n$ is the unique critical point of $F$ in $\D$ and its unique global minimizer;
\item if $6\le n\le25$, $z_n$ has Morse index one, and $F$ has exactly two other critical points in $\D$, which are non-symmetric, nondegenerate, and exchanged by $R$. They are the global minimizers of $F$.
\end{enumerate}
\end{theorem}

The next proposition collects the other properties of the critical points which we use in the next sections. For $r\in(0,1)$ let
\begin{gather}
B_n(r)=h(r)+g(-r,r)=\frac{1}{(1-r^2)^{n-2}}+\frac{1}{(2r)^{n-2}}-\frac{1}{(1+r^2)^{n-2}},\label{eq:Bn}\\
P_n(r)=r\Big[\Big(\frac{2r}{1-r^2}\Big)^{n-1}+\Big(\frac{2r}{1+r^2}\Big)^{n-1}\Big].\label{eq:Pn}
\end{gather}

\begin{proposition}\label{prop:Fball}
The following statements hold.
\begin{enumerate}[label=(\alph*)]
\item The radius $r_n$ is the unique solution of $P_n(r)=1$ in $(0,1)$, and it is the strict global minimum point of $B_n$. Moreover
\begin{equation}\label{eq:Fzn}
d_n=\Big(\frac q{2B_n(r_n)}\Big)^{\frac1{2-q}},\qquad F(z_n)=-2\,\mathfrak m\,B_n(r_n)^{-\frac q{2-q}} .
\end{equation}
\item $z_n$ is a nondegenerate minimum point of the restriction of $F$ to the symmetric points.
\item $F$ attains its minimum in $\D$, and $\min_\D F<-\mathfrak m$.
\item Every critical point $(d_1,d_2,s,t)$ of $F$ in $\D$ satisfies $s<0<t$ and
\begin{equation}\label{eq:balancecrit}
s\,d_1^q+t\,d_2^q=0 .
\end{equation}
In particular, if $s=-t$, then $d_1=d_2$.
\end{enumerate}
\end{proposition}

\subsection{Outline of the proof}\label{sec:idea}
Theorem~\ref{thm:classification} and Proposition~\ref{prop:Fball} are proved in Appendix~\ref{sec:proofclass}. Here we describe the main steps.

\emph{The minimum point.} By Lemma~\ref{lem:H} two domains are better than the whole ball, that is, $\mathfrak R_B>1$. Hence the infimum of $F$ is smaller than the level $-\mathfrak m$ of a single peak, and it is attained (Appendix~\ref{sec:prelim}). It remains to find all the critical points.

\emph{The symmetric critical point.} At the symmetric points
\[
F(d,d,-r,r)=2B_n(r)\,d^2-2d^q ,
\]
and this function of two variables has only one critical point, which is a minimum. This gives $z_n$. Since $F$ is invariant under $R$, the Hessian of $F$ at $z_n$ splits into two blocks, one for the variations which preserve the symmetry and one for those which break it. The first block is positive definite. The determinant of the second one is a negative multiple of $D_n(r_n)$, where
\begin{equation}\label{eq:Dn}
D_n(r)=10r^2-2+q\left[1+r^2-(1-r^2)\left(\frac{1-r^2}{1+r^2}\right)^{n-1}\right],\qquad r\in(0,1).
\end{equation}
Hence $z_n$ is a local minimum if $D_n(r_n)<0$, and it is a saddle, with Morse index one, if $D_n(r_n)>0$ (Appendix~\ref{sec:symhess}).

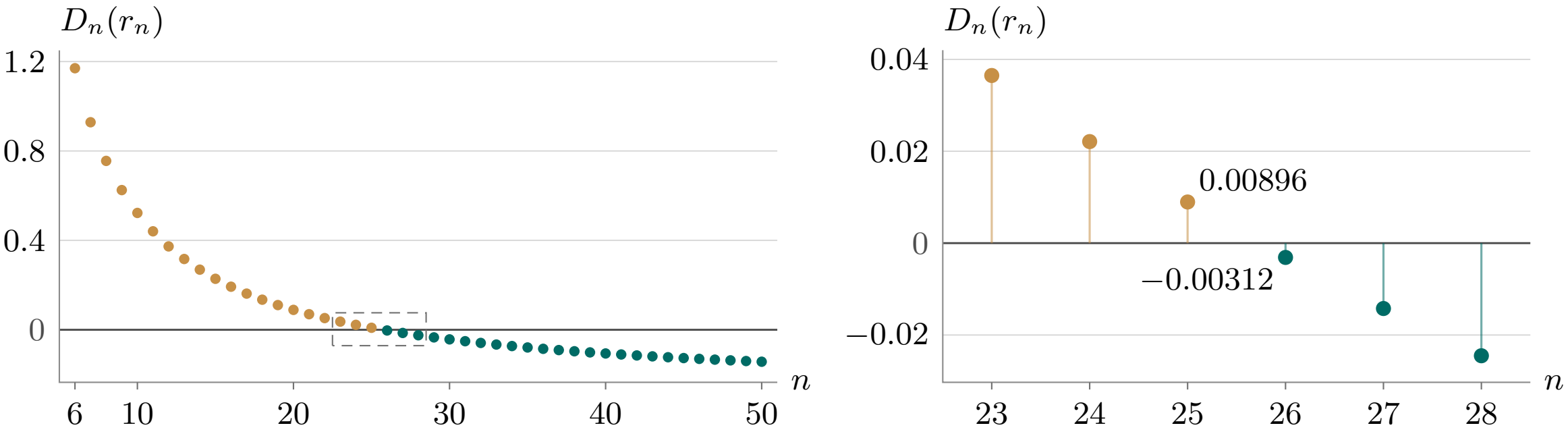
\begin{figure}[!ht]
\centering
\begin{tikzpicture}[font=\footnotesize,
  guide/.style={black!16,line width=.35pt},
  baselineaxis/.style={black!70,line width=.55pt},
  positive/.style={phasetwo!67!brown!88!black},
  negative/.style={phaseone!90!black}]
\begin{scope}[xshift=-.765cm,x=.153cm,y=2.19cm]
  \foreach \v in {0.4,0.8,1.2}{
    \draw[guide] (5,\v)--(51,\v);
    \node[left] at (5,\v) {$\v$};}
  \draw[baselineaxis] (5,0) node[left] {$0$}--(51,0);
  \draw[black!45] (5,1.25)--(5,-.235)--(51,-.235);
  \foreach \k in {6,10,20,30,40,50}
    \draw[black!55] (\k,-.235)--++(0,-2pt) node[below,black] {$\k$};
  \node[right] at (51,-.235) {$n$};
  \node[above right,inner sep=0pt] at (5,1.30) {$D_n(r_n)$};
  \draw[black!55,densely dashed,thin] (22.5,-.071) rectangle (28.5,.076);
  \foreach \k/\v in {
    6/1.170197482, 7/0.928531149, 8/0.755556627, 9/0.624977658,
    10/0.522743886, 11/0.440529927, 12/0.373029719, 13/0.316675288,
    14/0.268967481, 15/0.228098915, 16/0.192728446, 17/0.161839620,
    18/0.134648244, 19/0.110540025, 20/0.089027342, 21/0.069718553,
    22/0.052295794, 23/0.036498615, 24/0.022111762, 25/0.008955908}
    \fill[positive] (\k,\v) circle[radius=1.45pt];
  \foreach \k/\v in {
    26/-0.003119436, 27/-0.014241429, 28/-0.024518196, 29/-0.034042223,
    30/-0.042893062, 31/-0.051139491, 32/-0.058841272, 33/-0.066050564,
    34/-0.072813092, 35/-0.079169107, 36/-0.085154171, 37/-0.090799825,
    38/-0.096134136, 39/-0.101182161, 40/-0.105966343, 41/-0.110506839,
    42/-0.114821804, 43/-0.118927635, 44/-0.122839177, 45/-0.126569903,
    46/-0.130132068, 47/-0.133536844, 48/-0.136794438, 49/-0.139914192,
    50/-0.142904674}
    \fill[negative] (\k,\v) circle[radius=1.45pt];
\end{scope}
\begin{scope}[xshift=-12.94cm,yshift=.849cm,x=.96cm,y=45cm]
  \foreach \v in {-0.02,0.02,0.04}{
    \draw[guide] (22.5,\v)--(28.5,\v);
    \node[left] at (22.5,\v) {$\v$};}
  \draw[baselineaxis] (22.5,0) node[left] {$0$}--(28.5,0);
  \draw[black!45] (22.5,.042)--(22.5,-.0303)--(28.5,-.0303);
  \foreach \k in {23,...,28}
    \draw[black!55] (\k,-.0303)--++(0,-2pt) node[below,black] {$\k$};
  \node[right] at (28.5,-.0303) {$n$};
  \node[above right,inner sep=0pt] at (22.5,.0444) {$D_n(r_n)$};
  \foreach \k/\v in {
    23/0.036498615, 24/0.022111762, 25/0.008955908}{
    \draw[positive,opacity=.55,semithick] (\k,0)--(\k,\v);
    \fill[positive] (\k,\v) circle[radius=2.1pt];}
  \foreach \k/\v in {
    26/-0.003119436, 27/-0.014241429, 28/-0.024518196}{
    \draw[negative,opacity=.55,semithick] (\k,0)--(\k,\v);
    \fill[negative] (\k,\v) circle[radius=2.1pt];}
  \node[above right,inner sep=3pt] at (25,.00895591) {$0.00896$};
  \node[below left,inner sep=3pt] at (26,-.00311944) {$-0.00312$};
\end{scope}
\end{tikzpicture}
\caption{Numerical values of $D_n(r_n)$ for $6\le n\le50$, with an enlarged view near the threshold. The symmetric critical point $z_n$ is a saddle for $6\le n\le25$ and a strict local minimum for $n\ge26$.}
\label{fig:threshold}
\end{figure}

\emph{The threshold.} As $n\to\infty$, $q\to0$ and $D_n(r_n)$ tends to a negative number, while for small $n$ the last term in \eqref{eq:Dn}, which is positive, prevails. The number $D_n(r_n)$ is decreasing in $n$, so that it changes sign only once. Two sharp rational bounds for $r_{25}$ and $r_{26}$ show that $D_n(r_n)>0$ for $6\le n\le25$ and $D_n(r_n)<0$ for $n\ge26$ (Appendix~\ref{sec:sign}). Figure~\ref{fig:threshold} illustrates this change of sign.

\emph{The non-symmetric critical points.} If we write $F$ in terms of $\eta_1=h(s)^{\frac12}d_1$ and $\eta_2=h(t)^{\frac12}d_2$, its quadratic part depends on the positions only through the pseudo-hyperbolic distance $\frac{t-s}{1-st}$, which is invariant under the Möbius transformations of the diameter. The first consequence is \eqref{eq:balancecrit}. Moreover, if we fix this distance, or equivalently the number $r\in(0,1)$ such that the points $-r$ and $r$ have the same distance, all the equations for the critical points but one determine $d_1$, $d_2$, $s$ and $t$, up to the reflection $R$. Non-symmetric configurations are obtained only for $r\in(r_n,1)$, and the last equation becomes a scalar equation $J_n(r)=0$.

In Appendix~\ref{sec:mobred} we show that $J_n$ has the sign of $-D_n(r_n)$ near $r_n$ and that $J_n'>0$ at every zero. Thus $J_n$ has at most one zero. If $n\ge26$, it starts positive and cannot vanish, so $z_n$ is the only critical point and the global minimizer. If $6\le n\le25$, the existence of a global minimizer and the fact that $z_n$ is a saddle force $J_n$ to have a zero. This unique zero gives two critical points, exchanged by $R$. Both are global minimizers, and both are nondegenerate because $J_n'$ is positive at the zero.

\section{Optimal partitions of the ball}\label{sec:partpn}
Theorem~\ref{thm:classification} solves the problem for the points. Now we go back to the domains, by Proposition~\ref{prop:S}, and we find the optimal partitions of the ball. The symmetric critical point $z_n$ corresponds to the two half-balls, and the non-symmetric minimum points correspond to two domains with different harmonic radii.

\subsection{The harmonic radius of the half-balls}
Let $B^\pm=\{x\in B:\ \pm x\cdot e_1>0\}$ be the two half-balls and $\hr_*=\hr_{B^+}=\hr_{B^-}$.

By Proposition~\ref{prop:S} and Lemma~\ref{lem:diameter}, $F(d_1,d_2,\xi_1,\xi_2)\ge F(d_1,d_2,-|\xi_1|,|\xi_2|)$ in $\widetilde\D$, with equality only if the two points lie on opposite rays. Hence
\begin{equation}\label{eq:infD}
\inf_{\widetilde\D}F=\inf_\D F=-\mathfrak m\,\mathfrak R_B,
\end{equation}
and every minimum point of $F$ in $\widetilde\D$ is, up to a rotation, a minimum point in $\D$.

\begin{lemma}\label{lem:compactball}
Let $z_k=(d_{1,k},d_{2,k},\xi_{1,k},\xi_{2,k})$ be a sequence in $\widetilde\D$ with $F(z_k)$ bounded above. Then $d_{1,k}$ and $d_{2,k}$ are bounded. If they are also bounded away from zero, $z_k$ has a subsequence converging in $\widetilde\D$.
\end{lemma}

\begin{proof}
Since $\tau\ge1$ and $G>0$, $F\ge(d_1^2-d_1^q)+(d_2^2-d_2^q)$, and $q<2$ gives the boundedness of $d_{1,k}$ and $d_{2,k}$. The three terms of the quadratic part are nonnegative and their sum $F+d_1^q+d_2^q$ is bounded. Hence, if $d_{1,k}$ and $d_{2,k}$ are bounded away from zero, $\tau(\xi_{1,k})$, $\tau(\xi_{2,k})$ and $G(\xi_{1,k},\xi_{2,k})$ are bounded, so that the points stay away from $\partial B$ and from each other.
\end{proof}

\begin{lemma}\label{lem:half}
The supremum in \eqref{eq:hr} for $\omega=B^\pm$ is attained uniquely at $\pm r_ne_1$, and $\hr_*^{-(n-2)}=B_n(r_n)$. Moreover $F(z_n)=-2\mathfrak m\hr_*^{p_n}$.
\end{lemma}

\begin{proof}
By Proposition~\ref{prop:Fball}(a), $r_n$ is the strict global minimum point of $B_n$. Let $x\in B^+$ and let $x'$ be its reflection with respect to $\{x\cdot e_1=0\}$. The function $G(\cdot,x)-G(\cdot,x')$ vanishes on $\partial B^+$ and has in $B^+$ the same singularity as $G_{B^+}(\cdot,x)$. Hence the two functions coincide and $\tau_{B^+}(x)=\tau(x)+G(x,x')$. Let $r=|x|=|x'|$. By Lemma~\ref{lem:diameter}, $G(x,x')\ge g(-r,r)$, with equality if and only if $x'=-x$, that is, $x=re_1$. Thus $\tau_{B^+}(x)\ge B_n(r)\ge B_n(r_n)$, with equality if and only if $x=r_ne_1$. The same holds for $B^-$ by reflection. The last claim is \eqref{eq:Fzn}, by \eqref{eq:pq}.
\end{proof}

\subsection{The optimal partitions}
Now we translate Theorem~\ref{thm:classification} into the language of the domains. The next theorem contains Theorem~\ref{thm:partballintro}.

\begin{theorem}[Optimal partitions of the ball]\label{thm:partpn}
The following statements hold.
\begin{enumerate}[label=(\alph*)]
\item If $n\ge26$, the two half-balls are an optimal pair and $\mathfrak R_B=2\hr_*^{p_n}$.
\item If $6\le n\le25$, then $\mathfrak R_B>\max\{1,2\hr_*^{p_n}\}$. Let $(d_1,d_2,-a,b)$ be the non-symmetric minimizer of $F$ with $a<b$. The domains
\begin{equation}\label{eq:optimal}
\omega_1=\{d_1G(\cdot,-ae_1)>d_2G(\cdot,be_1)\},\qquad
\omega_2=\{d_1G(\cdot,-ae_1)<d_2G(\cdot,be_1)\}
\end{equation}
are an optimal pair, and
\begin{equation}\label{eq:lever}
\hr_{\omega_1}>\hr_{\omega_2},\qquad a\,\hr_{\omega_1}^{p_n}=b\,\hr_{\omega_2}^{p_n} .
\end{equation}
\item The optimal pair is unique up to rotations, interchange of the two domains and removal of sets of zero capacity.
\end{enumerate}
\end{theorem}

The second relation in \eqref{eq:lever} follows from \eqref{eq:balancecrit} and can be read as a law of the lever. The pole of the domain with the larger harmonic radius lies closer to the centre of the ball.

\begin{proof}
By \eqref{eq:infD}, $-\mathfrak m\,\mathfrak R_B=\inf_\D F$.

\emph{(a)} By Theorem~\ref{thm:classification}(a) and Lemma~\ref{lem:half}, $-\mathfrak m\,\mathfrak R_B=F(z_n)=-2\mathfrak m\hr_*^{p_n}$.

\emph{(b)} By Proposition~\ref{prop:Fball}(c) and Theorem~\ref{thm:classification}(b), $\min_\D F<-\mathfrak m$ and $\min_\D F<F(z_n)=-2\mathfrak m\hr_*^{p_n}$. Since $\mathfrak m>0$, the first claim follows. By Proposition~\ref{prop:S} the domains in \eqref{eq:optimal} are an optimal pair. The non-symmetric minimizer has $a\ne b$, because $a=b$ would give $d_1=d_2$ by Proposition~\ref{prop:Fball}(d); up to the action of $R$ we have $a<b$. By \eqref{eq:balancecrit}, $a\,d_1^q=b\,d_2^q$. By \eqref{eq:radii-d}, $\hr_{\omega_i}=\big(\frac2q\big)^{\frac1{n-2}}d_i^{\frac{2-q}{n-2}}$ and, since $p_n\,\frac{2-q}{n-2}=q$ by \eqref{eq:pq},
\begin{equation}\label{eq:radii-p}
\hr_{\omega_i}^{p_n}=\Big(\frac2q\Big)^{\frac{p_n}{n-2}}d_i^q,\qquad i=1,2 .
\end{equation}
Hence $a\,\hr_{\omega_1}^{p_n}=b\,\hr_{\omega_2}^{p_n}$. As $a<b$, we have $d_1>d_2$ and $\hr_{\omega_1}>\hr_{\omega_2}$.

\emph{(c)} Let $(\omega_1,\omega_2)$ be an optimal pair. These domains are arbitrary, and the supremum which defines $\hr_{\omega_i}$ could be not attained; for this reason we use sequences of points. Let $\xi_{i,k}\in\omega_i$ be such that $\tau_{\omega_i}(\xi_{i,k})^{-\frac1{n-2}}\to\hr_{\omega_i}$ as $k\to\infty$, let $d_{i,k}$ be the minimum point in \eqref{eq:scalar} with $\tau=\tau_{\omega_i}(\xi_{i,k})$, and let $\Gamma_k$, $\Gamma_{\omega,k}$ be the functions of Proposition~\ref{prop:identity} corresponding to $\xi_{i,k}$ and $d_{i,k}$. Subtracting $d_{1,k}^q+d_{2,k}^q$ from both sides of \eqref{eq:identity} and using \eqref{eq:scalar},
\[
F(d_{1,k},d_{2,k},\xi_{1,k},\xi_{2,k})+\frac1c\int_B|\nabla(\Gamma_k-\Gamma_{\omega,k})|^2=-\mathfrak m\sum_{i=1}^2\tau_{\omega_i}(\xi_{i,k})^{-\frac{p_n}{n-2}}\longrightarrow -\mathfrak m\,\mathfrak R_B=\inf_{\widetilde\D}F .
\]
Hence we have a minimizing sequence for $F$, and $\Gamma_k-\Gamma_{\omega,k}\to0$ in $H_0^1(B)$. Moreover $d_{i,k}\to\big(\frac q2\big)^{\frac1{2-q}}\hr_{\omega_i}^{\frac{n-2}{2-q}}>0$. By Lemma~\ref{lem:compactball} a subsequence converges to a minimum point of $F$ in $\widetilde\D$, and by Proposition~\ref{prop:rigidity} $\omega_1$ and $\omega_2$ coincide, up to sets of zero capacity, with the nodal domains corresponding to this minimum point. It is, up to a rotation, a minimum point in $\D$, and by Theorem~\ref{thm:classification} the latter is unique up to $R$. In terms of the domains, the action of $R$ is a rotation composed with the interchange of the two domains.
\end{proof}

\begin{remark}[Volumes of the optimal domains]\label{rem:volumes}
For $6\le n\le25$ the two domains of an optimal partition also have different volumes. In fact, for the pair in \eqref{eq:optimal} we have
\[
\Big\{x\in B:x_1\le\frac{b-a}{2}\Big\}\subset\omega_1,
\qquad
\omega_2\subset\Big\{x\in B:x_1>\frac{b-a}{2}\Big\}.
\]
Thus $\omega_1$ contains the centre and the whole half-ball $B^-$.

Indeed, for $x,y\in B$, $x\ne y$, we have
\[
G(x,y)=\frac{1}{|x-y|^{n-2}}
-\frac{1}{\big(|x-y|^2+(1-|x|^2)(1-|y|^2)\big)^{\frac{n-2}2}}.
\]
For fixed $x$, the right-hand side is strictly decreasing in $|x-y|$ and strictly increasing in $1-|y|^2$, with the other quantity held fixed. If $x_1\le(b-a)/2$, then
\[
|x+ae_1|^2-|x-be_1|^2=(a+b)(2x_1+a-b)\le0.
\]
Moreover $1-a^2>1-b^2$. Hence $G(x,-ae_1)>G(x,be_1)$ for every such $x\in B$ other than the pole $-ae_1$. Since $d_1>d_2$, \eqref{eq:optimal} gives the first inclusion, with the pole included as usual. The second follows by disjointness.

Since $(b-a)/2>0$, these inclusions yield
\[
|\omega_1|>\frac{|B|}{2}>|\omega_2|.
\]
By Theorem~\ref{thm:partpn}(c), the same inequalities hold for every optimal pair, up to interchange of the two domains, since sets of zero capacity have zero Lebesgue measure.
\end{remark}

\section{Local uniqueness of two-peak solutions}\label{sec:two}
In Section~\ref{sec:nodal} we started from the least energy nodal solutions, and we found that they concentrate at a minimum point of $F$. Now we study all the solutions which look like the difference of two bubbles. In this section $\Omega$ is any smooth bounded domain. We describe these solutions by means of the $2n+2$ parameters $(d_1,d_2,\xi_1,\xi_2)$, and we prove that they concentrate at the critical points of $F$, and that there is at most one of them near each nondegenerate critical point. The technical estimates are in Appendix~\ref{sec:estimates}. In Section~\ref{sec:solball} we apply these results to the ball.

\subsection{The Lyapunov--Schmidt reduction}
Let
\[
\delta=\varepsilon^{\frac1{n-4}},\qquad\text{so that}\qquad s_\varepsilon=\delta^{\frac{n-2}2}\quad\text{and}\quad \varepsilon\delta^2=s_\varepsilon^2 .
\]
For $\varpi=(d_1,d_2,\xi_1,\xi_2)\in\widetilde\D$ we put
\begin{equation}\label{eq:Vpi}
V_\varpi=PU_1-PU_2,\qquad U_i=U_{\delta_i,\xi_i},\qquad \delta_i=\kappa_n\,\delta\,d_i^{\frac2{n-2}},\quad i=1,2 .
\end{equation}
These are the rates in \eqref{eq:ratesintro}, and $\alpha_n\delta_i^{\frac{n-2}2}=c_0s_\varepsilon d_i$, where $c_0$ is the constant in \eqref{eq:constants}.

\begin{definition}\label{def:LU}
Let $z\in\widetilde\D$ and let $\varepsilon_k\to0$. A sequence $u_k$ of solutions of \eqref{eq:BN} with $\varepsilon=\varepsilon_k$ \emph{has two peaks at $z$} if there are $\varpi_k\to z$ such that
\[
\|u_k-V_{\varpi_k}\|\to0,
\]
where $V_{\varpi_k}$ is computed with $\varepsilon=\varepsilon_k$. A family $u_\varepsilon$ of solutions, defined for $\varepsilon$ small, has two peaks at $z$ if this holds for every sequence $\varepsilon_k\to0$.
\end{definition}

By Theorem~\ref{thm:nodal} and \eqref{eq:extremaprofile}, the least energy nodal solutions have, up to a subsequence, two peaks at a minimum point of $F$.

We look for the solutions with two peaks in the form $V_\varpi+\varphi$. Let $E_\varpi$ be the orthogonal complement in $H^1_0(\Omega)$ of the functions $Z_{\varpi,k}=\partial_{\varpi_k}V_\varpi$, $k=1,\dots,2n+2$, and let
\begin{equation}\label{eq:vartheta}
\vartheta_\varepsilon=\begin{cases}\delta^4|\log\delta|^{\frac23}&\text{if }n=6,\\ \delta^{\frac{n+2}2}&\text{if }n\ge7,\end{cases}\qquad\qquad
\varsigma_\varepsilon=\frac{\vartheta_\varepsilon}{s_\varepsilon\delta}=\begin{cases}\delta|\log\delta|^{\frac23}&\text{if }n=6,\\ \delta&\text{if }n\ge7.\end{cases}
\end{equation}
In particular $\vartheta_\varepsilon=o(s_\varepsilon)$. The number $\vartheta_\varepsilon$ measures how far $V_\varpi$ is from being a solution. The next proposition is the usual Lyapunov--Schmidt reduction, see \cite{MP,MuP,PiLS}, with the estimates which we need for the uniqueness.

\begin{proposition}[Reduction]\label{prop:reduction}
Let $\mathcal K\subset\widetilde\D$ be compact. There is $C_0>0$ with the following property. For every $C_1\ge C_0$ there is $\varepsilon_0>0$ such that, if $0<\varepsilon<\varepsilon_0$, for every $\varpi\in\mathcal K$ there is a unique $\varphi_\varpi\in E_\varpi$ with $\|\varphi_\varpi\|\le C_1\vartheta_\varepsilon$ such that
\begin{equation}\label{eq:LUaux}
J_\varepsilon'(V_\varpi+\varphi_\varpi)[\psi]=0\qquad\text{for all }\psi\in E_\varpi .
\end{equation}
Moreover $\|\varphi_\varpi\|\le C_0\vartheta_\varepsilon$, the map $\varpi\mapsto\varphi_\varpi$ is of class $C^1$, and
\begin{equation}\label{eq:LUdphi}
\|\partial_\varpi\varphi_\varpi\|\le C\frac{\vartheta_\varepsilon}\delta .
\end{equation}
Let $u_\varpi=V_\varpi+\varphi_\varpi$ and $\widetilde J_\varepsilon(\varpi)=J_\varepsilon(u_\varpi)$. Then, for $\varepsilon$ small:
\begin{enumerate}[label=(\roman*)]
\item if $\varpi$ is an interior point of $\mathcal K$ and a critical point of $\widetilde J_\varepsilon$, then $u_\varpi$ is a solution of \eqref{eq:BN};
\item uniformly for $\varpi\in\mathcal K$,
\begin{equation}\label{eq:Jreduced}
\widetilde J_\varepsilon(\varpi)=\frac2n\,\Sob^{\frac n2}+C_n\,s_\varepsilon^2\,\big(F(\varpi)+o(1)\big);
\end{equation}
\item if $\Omega=B$, $A$ is a rotation, and $\varpi$ and $A\varpi=(d_1,d_2,A\xi_1,A\xi_2)$ belong to $\mathcal K$, then $u_{A\varpi}=u_\varpi\circ A^{-1}$. If $\sigma$ is the reflection with respect to $\{x\cdot e_1=0\}$, and $\varpi$ and $R\varpi=(d_2,d_1,\sigma\xi_2,\sigma\xi_1)$ belong to $\mathcal K$, then $u_{R\varpi}=-u_\varpi\circ\sigma$. In particular $\widetilde J_\varepsilon(A\varpi)=\widetilde J_\varepsilon(R\varpi)=\widetilde J_\varepsilon(\varpi)$.
\end{enumerate}
\end{proposition}

The map $R$ in (iii) extends to $\widetilde\D$ the reflection of Section~\ref{sec:setup}.

\begin{proof}
The existence, the uniqueness and the estimates of $\varphi_\varpi$ are proved in Appendix~\ref{sec:proofred}. Here we prove (i)--(iii). All the estimates are uniform for $\varpi\in\mathcal K$. We recall that, by the maximum principle \cite{Rey}, $0\le PU_i\le U_i$ and
\begin{equation}\label{eq:PU}
\begin{aligned}
PU_i&=U_i-\alpha_n\delta_i^{\frac{n-2}2}H(\cdot,\xi_i)+O\big(\delta^{\frac{n+2}2}\big)&&\text{in }\Omega,\\
PU_i&=\alpha_n\delta_i^{\frac{n-2}2}G(\cdot,\xi_i)+O\big(\delta^{\frac{n+2}2}\big)&&\text{away from }\xi_i .
\end{aligned}
\end{equation}

\emph{(i)} By \eqref{eq:LUaux} there are numbers $\lambda_{\varpi,k}$ such that
\begin{equation}\label{eq:lambdak}
J_\varepsilon'(u_\varpi)=\sum_k\lambda_{\varpi,k}\langle Z_{\varpi,k},\cdot\,\rangle .
\end{equation}
Suppose that $\varpi$ is a critical point of $\widetilde J_\varepsilon$. Write $Z_k=Z_{\varpi,k}$ and $\widehat Z_k=Z_k/\|Z_k\|$. Testing \eqref{eq:lambdak} with $\partial_{\varpi_j}u_\varpi$ and dividing by $\|Z_j\|$, we obtain
\[
0=\sum_k\lambda_{\varpi,k}\|Z_k\|
\left(\langle\widehat Z_k,\widehat Z_j\rangle+
\frac{\langle\widehat Z_k,\partial_{\varpi_j}\varphi_\varpi\rangle}{\|Z_j\|}\right)
\qquad\text{for every }j.
\]
Rescaling about each peak as in Step~3 of the proof of Theorem~\ref{thm:nodal}, we find that
$\|\partial_{d_i}V_\varpi\|\asymp1$ and $\|\partial_{\xi_i^j}V_\varpi\|\asymp\delta^{-1}$. The normalized dilation and translation derivatives of a single bubble are mutually orthogonal in $\mathcal D^{1,2}(\R^n)$, and the scalar products between derivatives associated with different peaks tend to zero since the centres stay a fixed distance apart. Thus the Gram matrix of the $\widehat Z_k$ converges uniformly to the identity. By \eqref{eq:LUdphi} the second term in parentheses is $O(\vartheta_\varepsilon/\delta)=o(1)$. The matrix is therefore invertible for small $\varepsilon$, so all the $\lambda_{\varpi,k}$ vanish.

\emph{(ii)} By Lemma~\ref{lem:LUerror} in the appendix, $|J_\varepsilon'(V_\varpi)[\psi]|\le C\vartheta_\varepsilon\|\psi\|$ for $\psi\in H^1_0(\Omega)$. Hence $\widetilde J_\varepsilon(\varpi)=J_\varepsilon(V_\varpi)+O(\vartheta_\varepsilon^2)=J_\varepsilon(V_\varpi)+o(s_\varepsilon^2)$. The contribution of each peak is given by \eqref{eq:threePU}. To compute the interaction, set
\[
I=\int_\Omega\nabla PU_1\cdot\nabla PU_2
=\int_\Omega U_i^{2^*-1}PU_j,\qquad \{i,j\}=\{1,2\}.
\]
Choose $\rho>0$ independent of $\varpi\in\mathcal K$ so that the balls $B_i=B_\rho(\xi_i)$ have disjoint closures in $\Omega$. Outside $B_i$ we have $U_i=O(s_\varepsilon)$ and $\int_\Omega PU_j=O(s_\varepsilon)$, so the contribution to $I$ from $\Omega\setminus B_i$ is $O(s_\varepsilon^{2^*})$. Using \eqref{eq:PU} for $PU_j$ in $B_i$ and rescaling about $\xi_i$, we get
\[
I=c_1G(\xi_1,\xi_2)(\delta_1\delta_2)^{\frac{n-2}2}+o(s_\varepsilon^2).
\]
In $B_i$ we have $PU_j=O(s_\varepsilon)$. Taylor's formula gives
\[
|V_\varpi|^{2^*}=(PU_i)^{2^*}-2^*(PU_i)^{2^*-1}PU_j
+O\big(s_\varepsilon^2 U_i^{2^*-2}+s_\varepsilon^{2^*}\big).
\]
Since $\int_\Omega U_i^{2^*-2}=O(\delta^2)$ and $s_\varepsilon^{2^*}=o(s_\varepsilon^2)$, the integral of the remainder is $o(s_\varepsilon^2)$. The same estimate holds for the error in replacing $(PU_i)^{2^*-1}$ by $U_i^{2^*-1}$ in the mixed term, by \eqref{eq:PU}. Both projections are $O(s_\varepsilon)$ outside $B_1\cup B_2$. Adding the two contributions, we obtain
\[
\int_\Omega |V_\varpi|^{2^*}
=\int_\Omega (PU_1)^{2^*}+\int_\Omega (PU_2)^{2^*}
-2\cdot 2^* I+o(s_\varepsilon^2).
\]
Thus the Dirichlet term contributes $-I$ and the nonlinear term contributes $2I+o(s_\varepsilon^2)$ to the interaction energy. Since $\varepsilon\int_\Omega PU_1PU_2=O(\varepsilon s_\varepsilon^2)=o(s_\varepsilon^2)$, the net contribution is $I+o(s_\varepsilon^2)$. We obtain
\[
J_\varepsilon(V_\varpi)=\frac2n\,\Sob^{\frac n2}+\frac{c_1}2\Big[\tau(\xi_1)\delta_1^{n-2}+\tau(\xi_2)\delta_2^{n-2}+2G(\xi_1,\xi_2)(\delta_1\delta_2)^{\frac{n-2}2}\Big]-\frac{c_2}2\,\varepsilon\big(\delta_1^2+\delta_2^2\big)+o(s_\varepsilon^2).
\]
By the choice of $\delta_i$ we have $c_1\delta_i^{n-2}=2C_ns_\varepsilon^2d_i^2$ and $c_2\,\varepsilon\,\delta_i^2=2C_ns_\varepsilon^2d_i^q$, as in \eqref{eq:scaling}, and (ii) follows.

\emph{(iii)} The functional $J_\varepsilon$ is invariant under $u\mapsto u\circ A^{-1}$, and $V_{A\varpi}=V_\varpi\circ A^{-1}$. By uniqueness $\varphi_{A\varpi}=\varphi_\varpi\circ A^{-1}$. The second claim is proved in the same way with the transformation $u\mapsto-u\circ\sigma$, because $J_\varepsilon$ is even and $-V_\varpi\circ\sigma=PU_{\delta_2,\sigma\xi_2}-PU_{\delta_1,\sigma\xi_1}=V_{R\varpi}$.
\end{proof}

The next lemma says that the reduction gives all the solutions with two peaks. It is proved in Appendix~\ref{sec:proofreduced}.

\begin{lemma}\label{lem:LUreduced}
Let $u_k$ have two peaks at $z$, with $\varepsilon=\varepsilon_k$, and let $\mathcal K$ be a compact neighbourhood of $z$ in $\widetilde\D$. Then for $k$ large there is $\varpi_k\in\mathcal K$ such that $u_k=u_{\varpi_k}$, and $\varpi_k\to z$.
\end{lemma}

Hence, if $u_k$ has two peaks at $z$, the parameters in Definition~\ref{def:LU} can be chosen in such a way that $\|u_k-V_{\varpi_k}\|=O(\vartheta_{\varepsilon_k})=o(s_{\varepsilon_k})$.

\subsection{Local uniqueness}\label{sec:LU}
The main result of this section is the following.

\begin{theorem}[Local uniqueness]\label{thm:LU}
Let $z\in\widetilde\D$.
\begin{enumerate}[label=(\alph*)]
\item If there is a sequence $u_k$ of solutions of \eqref{eq:BN} with two peaks at $z$, then $z$ is a critical point of $F$.
\item Let $z$ be a nondegenerate critical point of $F$. If $u^{(1)}_k$ and $u^{(2)}_k$ have two peaks at $z$, with the same $\varepsilon_k$, then $u^{(1)}_k=u^{(2)}_k$ for $k$ large.
\end{enumerate}
\end{theorem}

\emph{The method.} By Lemma~\ref{lem:LUreduced} every solution with two peaks is $u_\varpi$ for some $\varpi$. The parameters $\varpi$ satisfy $2n+2$ local Pohozaev identities, one for each parameter. The leading terms are explicit multiples of the corresponding partial derivatives of $F$ (Lemma~\ref{lem:LUgreen}). After normalization, both the remainder and its Lipschitz constant tend to zero (Proposition~\ref{prop:LUexp}). Let $\xi_i^0$ be the limiting position of the $i$-th peak. The translation identities involve only $u_\varpi$ and its first derivatives on the fixed spheres $\partial B_\rho(\xi_i^0)$. Each dilation identity also contains the volume integral $\varepsilon\int_{B_\rho(\xi_i^0)}u_\varpi^2$, which accounts for the term $-d_i^q$ in $F$. This approach avoids taking second derivatives of the nonlinearity $|u|^{\frac4{n-2}}u$, which fails to be of class $C^2$ at the origin for every $n\ge6$.

For positive solutions with several peaks local uniqueness was proved in \cite{CLP} by local Pohozaev identities and a blow-up analysis of the difference of two solutions, a method introduced in \cite{DLY}; for one positive peak see \cite{Gl}. We are not aware of local uniqueness results for sign-changing solutions with several peaks. At leading order, the relative sign of the peaks enters only through the interaction term $2G(\xi_1,\xi_2)d_1d_2$, which appears in the Pohozaev identities exactly as in $F$.

For the least energy nodal solutions we obtain a finiteness result.

\begin{corollary}\label{cor:LUgeneral}
Assume that all the minimum points of $F$ in $\widetilde\D$ are nondegenerate. Then there are finitely many such points $z^1,\dots,z^N$, and for all sufficiently small $\varepsilon$ problem \eqref{eq:BN} has at most $N$ least energy nodal solutions. More precisely, there are pairwise disjoint neighbourhoods of the $z^j$ such that every least energy nodal solution is of the form $u_\varpi$ with $\varpi$ in one of these neighbourhoods, and each neighbourhood gives rise to at most one such solution.
\end{corollary}

\begin{proof}
By Lemma~\ref{lem:H} the set of minimum points of $F$ is compact in $\widetilde\D$. Since nondegenerate critical points are isolated, there are only finitely many minimum points $z^1,\dots,z^N$. Choose pairwise disjoint closed balls $\overline B_r(z^j)\subset\widetilde\D$, each containing no critical point of $F$ other than its centre. Apply Proposition~\ref{prop:reduction} with $\mathcal K$ equal to the union of these closed balls.

For all sufficiently small $\varepsilon$, every least energy nodal solution has a representation $u_\varpi$ with $\varpi$ in one of the open balls. Otherwise, along a sequence $\varepsilon_k\to0$ we could choose least energy nodal solutions admitting no such representation. By Theorem~\ref{thm:nodal} and \eqref{eq:extremaprofile}, a subsequence has two peaks at some $z^j$. Lemma~\ref{lem:LUreduced} then gives the desired representation with $\varpi_k\to z^j$, a contradiction.

If two distinct solutions were represented by parameters in the same ball $B_r(z^j)$ along a sequence $\varepsilon_k\to0$, we could pass to a subsequence on which both parameter sequences converge in $\overline B_r(z^j)$. By Proposition~\ref{prop:reduction} the corrections tend to zero, so Theorem~\ref{thm:LU}(a) implies that both limits are critical points of $F$. Hence both limits equal $z^j$, contradicting Theorem~\ref{thm:LU}(b).
\end{proof}

The map $(d_1,d_2,\xi_1,\xi_2)\mapsto(d_2,d_1,\xi_2,\xi_1)$ leaves $F$ invariant and corresponds to $u\mapsto-u$. Thus, up to change of sign, the number of least energy nodal solutions is bounded by the number of minimum points of $F$ up to this interchange.

In fact, every nondegenerate minimum point $z$ of $F$ gives rise to a solution with two peaks at $z$. Choose $r>0$ so small that $\overline B_r(z)\subset\widetilde\D$ and $z$ is the unique minimum point of $F$ on $\overline B_r(z)$. Since $F(z)<\min_{\partial B_r(z)}F$, the uniform expansion \eqref{eq:Jreduced} gives
\[
\widetilde J_\varepsilon(z)<\min_{\partial B_r(z)}\widetilde J_\varepsilon
\]
for all sufficiently small $\varepsilon$. A minimizer $\varpi_\varepsilon$ of $\widetilde J_\varepsilon$ on $\overline B_r(z)$ is therefore interior. By \eqref{eq:Jreduced} every limit point of $\varpi_\varepsilon$ minimizes $F$ on this ball, so $\varpi_\varepsilon\to z$. Proposition~\ref{prop:reduction}(i) yields a solution $u_{\varpi_\varepsilon}$, which is locally unique by Theorem~\ref{thm:LU}(b).

If $z$ is a global minimum point of $F$, then \eqref{eq:Jreduced} and \eqref{eq:menergy} give $J_\varepsilon(u_{\varpi_\varepsilon})=m_\varepsilon+o(s_\varepsilon^2)$. When $F$ has several inequivalent nondegenerate global minimum points, it remains open whether the solutions associated with all of them have least energy. In the ball all the minimum points are equivalent up to symmetries.

\subsection{Pohozaev identities}
Let $u$ be a solution of \eqref{eq:BN}, $x_0\in\R^n$ and $B_\rho(y)\subset\Omega$. Let $\nu$ be the exterior normal and
\[
\Phi_\varepsilon(u)=\frac1{2^*}|u|^{2^*}+\frac\varepsilon2u^2 .
\]
Multiplying \eqref{eq:BN} by $\partial_ju$ and by $(x-x_0)\cdot\nabla u$, and integrating on $B_\rho(y)$, we get for $j=1,\dots,n$
\begin{gather}
\int_{\partial B_\rho(y)}\Big(-\partial_\nu u\,\partial_ju+\frac12|\nabla u|^2\nu_j-\Phi_\varepsilon(u)\nu_j\Big)=0,\label{eq:LUpoho-t}\\
\int_{\partial B_\rho(y)}\Big((x-x_0)\cdot\nu\big(\Phi_\varepsilon(u)-\tfrac12|\nabla u|^2\big)+\big((x-x_0)\cdot\nabla u\big)\partial_\nu u+\frac{n-2}2\,u\,\partial_\nu u\Big)=\varepsilon\int_{B_\rho(y)}u^2.\label{eq:LUpoho-s}
\end{gather}
For \eqref{eq:LUpoho-s} we used $\int_{B_\rho}|\nabla u|^2=\int_{\partial B_\rho}u\,\partial_\nu u+\int_{B_\rho}u(|u|^{2^*-2}u+\varepsilon u)$ and the identity $n\Phi_\varepsilon(u)-\frac{n-2}2\big(|u|^{2^*}+\varepsilon u^2\big)=\varepsilon u^2$.

For functions $u$ of class $C^1$ near a sphere $\partial B_\rho(y)$ and for $x_0\in\R^n$ let
\begin{align*}
\mathcal T^j_{y,\rho}(u)&=\int_{\partial B_\rho(y)}\Big(-\partial_\nu u\,\partial_ju+\frac12|\nabla u|^2\nu_j\Big),\\
\mathcal H_{y,\rho,x_0}(u)&=\int_{\partial B_\rho(y)}\Big(-\frac12(x-x_0)\cdot\nu\,|\nabla u|^2+\big((x-x_0)\cdot\nabla u\big)\partial_\nu u+\frac{n-2}2\,u\,\partial_\nu u\Big).
\end{align*}
They are quadratic forms in $u$. If $u$ is harmonic in $B_\rho(y)\setminus\{x_1\}$ for some $x_1\in B_{\rho'}(y)$, $\rho'<\rho$, then $\mathcal T^j_{y,\rho}(u)$ and $\mathcal H_{y,\rho,x_0}(u)$ do not depend on $\rho$, because the integrands are the normal components of vector fields which are divergence free where $u$ is harmonic. The next lemma explains why the Pohozaev identities produce the function $F$.

\begin{lemma}\label{lem:LUgreen}
Let $\varpi=(d,\xi)=(d_1,d_2,\xi_1,\xi_2)\in\widetilde\D$ and let
\begin{equation}\label{eq:LUW}
\Gamma_\varpi=d_1G(\cdot,\xi_1)-d_2G(\cdot,\xi_2).
\end{equation}
If $\overline{B_\rho(y)}\subset\Omega\setminus\{\xi_2\}$ and $\xi_1\in B_\rho(y)$, then
\begin{gather}
\mathcal T^j_{y,\rho}(\Gamma_\varpi)=-\frac c2\,\partial_{\xi_1^j}F(\varpi),\label{eq:LUgp-t}\\
\mathcal H_{y,\rho,\xi_1}(\Gamma_\varpi)=\frac{(n-2)c}2\,\big(\tau(\xi_1)d_1^2+G(\xi_1,\xi_2)d_1d_2\big).\label{eq:LUgp-s}
\end{gather}
The same formulas hold near $\xi_2$, with the indices $1$ and $2$ exchanged.
\end{lemma}

\begin{proof}
Near $\xi_1$ we write $\Gamma_\varpi=S-h$, with $S(x)=d_1|x-\xi_1|^{2-n}$ and $h=d_1H(\cdot,\xi_1)+d_2G(\cdot,\xi_2)$, which is harmonic in $B_\rho(y)$. Since the integrals do not depend on the sphere, we compute them on $\partial B_r(\xi_1)$ and we let $r\to0$. On $\partial B_r(\xi_1)$ we have $\nabla S=-(n-2)d_1r^{1-n}\nu$.

In \eqref{eq:LUgp-t} the terms quadratic in $S$ vanish by symmetry, and those quadratic in $h$ tend to zero. The mixed terms are
\[
\partial_\nu S\,\partial_jh+\partial_\nu h\,\partial_jS-(\nabla S\cdot\nabla h)\nu_j=-(n-2)d_1r^{1-n}\partial_jh,
\]
whose integral tends to $-(n-2)d_1|\mathbb S^{n-1}|\,\partial_jh(\xi_1)=-c\,d_1\partial_jh(\xi_1)$. Since $H$ is symmetric, $\partial_{x_j}H(x,\xi_1)|_{x=\xi_1}=\frac12\partial_j\tau(\xi_1)$, so that
\[
d_1\partial_jh(\xi_1)=\frac12\big(d_1^2\partial_j\tau(\xi_1)+2d_1d_2\partial_{\xi_1^j}G(\xi_1,\xi_2)\big)=\frac12\,\partial_{\xi_1^j}F(\varpi).
\]
In \eqref{eq:LUgp-s} the terms quadratic in $S$ give $(n-2)^2d_1^2r^{3-2n}\big(-\frac12+1-\frac12\big)=0$, and those quadratic in $h$ tend to zero. The mixed terms are $\frac{n-2}2d_1r^{2-n}\partial_\nu h+\frac{(n-2)^2}2d_1r^{1-n}h$. The first one has integral zero, because $h$ is harmonic, and by the mean value property the integral of the second one is $\frac{(n-2)^2}2|\mathbb S^{n-1}|d_1h(\xi_1)=\frac{(n-2)c}2\big(d_1^2\tau(\xi_1)+d_1d_2G(\xi_1,\xi_2)\big)$. Near $\xi_2$ the singular part is $-d_2|x-\xi_2|^{2-n}$ and the regular part is $-d_2H(\cdot,\xi_2)-d_1G(\cdot,\xi_1)$; both change sign, and the same computation gives the same formulas with the indices exchanged.
\end{proof}

Since $d_1\partial_{d_1}F=2\tau(\xi_1)d_1^2+2G(\xi_1,\xi_2)d_1d_2-qd_1^q$, the right-hand side of \eqref{eq:LUgp-s} is $\frac{(n-2)c}4\big(d_1\partial_{d_1}F+qd_1^q\big)$. In \eqref{eq:LUpoho-s} the term $qd_1^q$ is balanced by $\varepsilon\int_{B_\rho}u^2$, and the constants match: by \eqref{eq:c1c} and $\kappa_n^{n-4}=\frac{c_2}{c_1}$,
\begin{equation}\label{eq:LUc0}
c\,c_0^2=c_1\kappa_n^{n-2}=c_2\,\kappa_n^2 .
\end{equation}

\subsection{The Pohozaev map and the proof of Theorem~\ref{thm:LU}}\label{sec:pohmap}
Let $z=(d^0_1,d^0_2,\xi^0_1,\xi^0_2)\in\widetilde\D$ be fixed. We choose $\rho>0$ such that the balls $B_{4\rho}(\xi^0_i)$ are disjoint and contained in $\Omega$, and a compact neighbourhood $\mathcal K$ of $z$ in $\widetilde\D$ such that $|\xi_i-\xi^0_i|<\frac\rho8$ for $\varpi=(d_1,d_2,\xi_1,\xi_2)\in\mathcal K$. We denote by $|\varpi-\varpi'|$ the Euclidean distance in $\R^{2n+2}$. All the constants are independent of $\varepsilon$ and of $\varpi\in\mathcal K$.

For $\varpi\in\mathcal K$ let $u_\varpi$ be the function of Proposition~\ref{prop:reduction}. We define $\mathcal P_\varepsilon(\varpi)=\big(\mathcal H_1,\mathcal H_2,\mathcal T_1,\mathcal T_2\big)(\varpi)\in\R\times\R\times\R^n\times\R^n$ by
\begin{align*}
\mathcal T^j_i(\varpi)&=\mathcal T^j_{\xi^0_i,\rho}(u_\varpi)-\int_{\partial B_\rho(\xi_i^0)}\Phi_\varepsilon(u_\varpi)\nu_j,\\
\mathcal H_i(\varpi)&=\mathcal H_{\xi^0_i,\rho,\xi_i}(u_\varpi)+\int_{\partial B_\rho(\xi_i^0)}(x-\xi_i)\cdot\nu\,\Phi_\varepsilon(u_\varpi)-\varepsilon\int_{B_\rho(\xi_i^0)}u_\varpi^2 .
\end{align*}
The sphere is fixed, while the centre of the scaling identity is the point $\xi_i$ of $\varpi$. If $u_\varpi$ is a solution of \eqref{eq:BN}, then $\mathcal P_\varepsilon(\varpi)=0$, by \eqref{eq:LUpoho-t} and \eqref{eq:LUpoho-s} with $y=\xi_i^0$ and $x_0=\xi_i$. Let
\[
\mathcal G(\varpi)=c\,c_0^2\Big(\frac{n-2}4d_1\partial_{d_1}F(\varpi),\ \frac{n-2}4d_2\partial_{d_2}F(\varpi),\ -\frac12\nabla_{\xi_1}F(\varpi),\ -\frac12\nabla_{\xi_2}F(\varpi)\Big).
\]

\begin{proposition}\label{prop:LUexp}
For $\varpi,\varpi'\in\mathcal K$
\[
\mathcal P_\varepsilon(\varpi)=s_\varepsilon^2\big(\mathcal G(\varpi)+r_\varepsilon(\varpi)\big),\qquad |r_\varepsilon(\varpi)|\le C\varsigma_\varepsilon,\qquad |r_\varepsilon(\varpi)-r_\varepsilon(\varpi')|\le C\varsigma_\varepsilon|\varpi-\varpi'| .
\]
\end{proposition}

The proof is in Appendix~\ref{sec:far}. The main term comes from Lemma~\ref{lem:LUgreen}, because far from the peaks $u_\varpi$ is close to $c_0s_\varepsilon\Gamma_\varpi$.

\begin{proof}[Proof of Theorem~\ref{thm:LU}]
\emph{(a)} By Lemma~\ref{lem:LUreduced}, $u_k=u_{\varpi_k}$ with $\varpi_k\to z$, and $\mathcal P_{\varepsilon_k}(\varpi_k)=0$ because $u_k$ is a solution. By Proposition~\ref{prop:LUexp}, $\mathcal G(\varpi_k)=O(\varsigma_{\varepsilon_k})$. Since the factors $d_i$ in $\mathcal G$ are positive, $\nabla F(\varpi_k)\to0$ and $\nabla F(z)=0$.

\emph{(b)} By Lemma~\ref{lem:LUreduced} there are $\varpi^{(1)}_k,\varpi^{(2)}_k\to z$ with $u^{(l)}_k=u_{\varpi^{(l)}_k}$, and $\mathcal P_{\varepsilon_k}(\varpi^{(1)}_k)=\mathcal P_{\varepsilon_k}(\varpi^{(2)}_k)=0$. The map $\mathcal G$ is of class $C^1$ and, since $\nabla F(z)=0$, $D\mathcal G(z)=\Theta_z\,D^2F(z)$, where $\Theta_z$ is the diagonal matrix with entries $cc_0^2\frac{n-2}4d^0_1$, $cc_0^2\frac{n-2}4d^0_2$ and $-\frac12cc_0^2$ ($2n$ times). Since $z$ is nondegenerate, $D\mathcal G(z)$ is invertible: let $\lambda_0>0$ be such that $|D\mathcal G(z)v|\ge2\lambda_0|v|$. There is $r>0$ such that $\|D\mathcal G(\varpi)-D\mathcal G(z)\|\le\lambda_0$ for $|\varpi-z|\le r$, and then $|\mathcal G(\varpi)-\mathcal G(\varpi')|\ge\lambda_0|\varpi-\varpi'|$ for $|\varpi-z|,|\varpi'-z|\le r$. For $k$ large, $\varpi^{(1)}_k$ and $\varpi^{(2)}_k$ are in this ball, and by Proposition~\ref{prop:LUexp}
\[
0=\frac{\big|\mathcal P_{\varepsilon_k}(\varpi^{(1)}_k)-\mathcal P_{\varepsilon_k}(\varpi^{(2)}_k)\big|}{s_{\varepsilon_k}^2}\ge\big(\lambda_0-C\varsigma_{\varepsilon_k}\big)\big|\varpi^{(1)}_k-\varpi^{(2)}_k\big| .
\]
Since $\varsigma_{\varepsilon_k}\to0$, we get $\varpi^{(1)}_k=\varpi^{(2)}_k$ for $k$ large, hence $u^{(1)}_k=u^{(2)}_k$.
\end{proof}

\section{Uniqueness and symmetry breaking in the ball}\label{sec:solball}
In this section $\Omega=B$, and we prove Theorem~\ref{cor:ballintro}. By Theorems~\ref{thm:nodal} and \ref{thm:partpn} we know the limits of the nodal domains of the least energy nodal solutions. To obtain the uniqueness and the exact symmetry, first we construct symmetric solutions with two peaks at the critical points of $F$. Then we prove that the solutions with two peaks at a given critical point are unique up to rotations. Hence the least energy nodal solutions coincide with those that we have constructed.

\subsection{Construction of axially symmetric solutions}\label{sec:PDE}
We start from a critical point of $F$, and we construct a solution which concentrates there. In this way we obtain solutions also from $z_n$, when it is not a minimum point: also for $6\le n\le25$ there are solutions whose nodal domains are the two half-balls, but they do not have the least energy.

\begin{theorem}[Solutions and optimal partitions]\label{thm:PDE}
There is $\varepsilon_0>0$ such that for $0<\varepsilon<\varepsilon_0$ the following statements hold.
\begin{enumerate}[label=(\alph*)]
\item Problem \eqref{eq:BN} has a solution $u_\varepsilon$ with two peaks at $z_n$. It is invariant under the rotations which fix the $e_1$-axis, it is odd in $x\cdot e_1$, and its nodal domains are the two half-balls.
\item If $6\le n\le25$, problem \eqref{eq:BN} has also a solution $v_\varepsilon$ with two peaks at the non-symmetric minimizer $(d_1,d_2,-a,b)$ of $F$ with $a<b$. It is invariant under the rotations which fix the $e_1$-axis, it has exactly two nodal domains, and $J_\varepsilon(v_\varepsilon)<J_\varepsilon(u_\varepsilon)$.
\item Let $w_\varepsilon=u_\varepsilon$ if $n\ge26$, $w_\varepsilon=v_\varepsilon$ if $6\le n\le25$, and let $(d_1,d_2,\xi_1,\xi_2)$ be the corresponding critical point of $F$. Then, as $\varepsilon\to0$,
\begin{equation}\label{eq:profile}
s_\varepsilon^{-1}w_\varepsilon\longrightarrow c_0\big[d_1G(\cdot,\xi_1)-d_2G(\cdot,\xi_2)\big]\qquad\text{in }C^1_{\rm loc}\big(\overline B\setminus\{\xi_1,\xi_2\}\big).
\end{equation}
\item The nodal domains $\omega_\varepsilon^\pm=\{\pm w_\varepsilon>0\}$ of $w_\varepsilon$ are an asymptotically optimal partition of the ball. Precisely, let $(\omega_1,\omega_2)$ be the optimal pair of Theorem~\ref{thm:partpn}, with $\xi_i\in\omega_i$. For all compact sets $K_1\subset\omega_1$ and $K_2\subset\omega_2$ one has $K_1\subset\omega_\varepsilon^+$ and $K_2\subset\omega_\varepsilon^-$ if $\varepsilon$ is small, and
\[
\hr_{\omega_\varepsilon^+}\to\hr_{\omega_1},\qquad \hr_{\omega_\varepsilon^-}\to\hr_{\omega_2},\qquad \hr_{\omega_\varepsilon^+}^{p_n}+\hr_{\omega_\varepsilon^-}^{p_n}\to \mathfrak R_B\qquad\text{as }\varepsilon\to0 .
\]
\end{enumerate}
\end{theorem}

Thus for $6\le n\le25$ the two nodal domains of $v_\varepsilon$ have different sizes: the limits of their harmonic radii are different, by \eqref{eq:lever}. In particular, for $\varepsilon$ small, $v_\varepsilon$ is not odd with respect to any hyperplane, because otherwise its two nodal domains would be congruent. By the invariance of \eqref{eq:BN} under $u\mapsto-u$ and under the rotations, $u_\varepsilon$ and $v_\varepsilon$ generate other solutions with the same properties.

The existence of solutions with one positive and one negative peak, under suitable assumptions on the critical points of the reduced energy, is known in general domains \cite{MP}. What is new here is the precise form of the solutions, which follows from the knowledge of all the critical points, and their relation with the optimal partitions. The proof of (a) and (b) requires only a $C^0$ expansion of the reduced energy, because the critical points that we use are strict minima in suitable classes of symmetric functions.

\begin{proof}
\step{1} \emph{Existence of $u_\varepsilon$.} We apply Proposition~\ref{prop:reduction} in a compact neighbourhood $\mathcal K$ of $z_n$ in $\widetilde\D$, which is invariant under the group generated by the rotations which fix the $e_1$-axis and by the map $R$. Such a neighbourhood exists, because $z_n$ is fixed by this group, which acts by isometries. By Proposition~\ref{prop:reduction}(iii), $\widetilde J_\varepsilon$ is invariant under this group. The points of $\widetilde\D$ fixed by this group, with $\xi_1\cdot e_1<\xi_2\cdot e_1$, are the symmetric points $(d,d,-re_1,re_1)$. By the principle of symmetric criticality, a critical point of the restriction of $\widetilde J_\varepsilon$ to these points is a critical point of $\widetilde J_\varepsilon$. By Proposition~\ref{prop:Fball}(b), $z_n$ is a nondegenerate, hence strict, local minimum of the restriction of $F$ to the symmetric set. Let $\mathcal N$ be a small closed ball in the symmetric set with centre $z_n$, such that $F>F(z_n)$ on $\mathcal N\setminus\{z_n\}$. By \eqref{eq:Jreduced}, if $\varepsilon$ is small, the minimum of $\widetilde J_\varepsilon$ on $\mathcal N$ is attained at an interior point. By Proposition~\ref{prop:reduction}(i) this point gives a solution $u_\varepsilon$ of \eqref{eq:BN}. By the uniform expansion \eqref{eq:Jreduced}, every limit point of these minimizers as $\varepsilon\to0$ minimizes $F$ on $\mathcal N$. Since $z_n$ is the unique minimum point of $F$ on $\mathcal N$, the minimizers converge to $z_n$. By Proposition~\ref{prop:reduction}(iii), $u_\varepsilon$ is invariant under the rotations which fix the $e_1$-axis and $u_\varepsilon=-u_\varepsilon\circ\sigma$.

\step{2} \emph{Existence of $v_\varepsilon$.} Let $6\le n\le25$ and let $z$ be the minimizer in (b). By Theorem~\ref{thm:classification} it is a nondegenerate, hence strict, local minimum of $F$ in $\D$, and $z\ne z_n$. The points of $\widetilde\D$ fixed by the rotations around the $e_1$-axis are those with $\xi_1$ and $\xi_2$ on this axis, and near $z$ they are the points of $\D$. Arguing as in Step 1, with $\D$ in place of the symmetric set, we get a solution $v_\varepsilon$ with two peaks at $z$. Moreover
\[
J_\varepsilon(v_\varepsilon)-J_\varepsilon(u_\varepsilon)=C_n\,s_\varepsilon^2\big(F(z)-F(z_n)+o(1)\big)<0
\]
for $\varepsilon$ small, because $z_n$ is not a minimizer of $F$.

\step{3} \emph{The nodal domains.} Let $w_\varepsilon$ be one of these solutions, let $(d_1,d_2,\xi_1,\xi_2)$ be the corresponding critical point of $F$, and let $A$ be a neighbourhood of $\{\xi_1,\xi_2\}$. By construction $w_\varepsilon=V_{\varpi_\varepsilon}+\varphi_{\varpi_\varepsilon}$, with $\varpi_\varepsilon\to(d_1,d_2,\xi_1,\xi_2)$ and $\|\varphi_{\varpi_\varepsilon}\|=O(\vartheta_\varepsilon)=o(s_\varepsilon)$. By \eqref{eq:PU}, $s_\varepsilon^{-1}V_{\varpi_\varepsilon}\to w_0$ uniformly in $\overline B\setminus A$, where $w_0$ is as in Lemma~\ref{lem:profile}. By the Sobolev inequality,
\[
\big|s_\varepsilon^{-1}\varphi_{\varpi_\varepsilon}\big|_{2^*}
\le C\,\frac{\vartheta_\varepsilon}{s_\varepsilon}=o(1).
\]
Thus $s_\varepsilon^{-1}w_\varepsilon\to w_0$ in $L^{2^*}(B\setminus A)$. Since $w_0$ tends to $+\infty$ at $\xi_1$ and to $-\infty$ at $\xi_2$, we can choose two closed balls in $B$ away from the poles on which $w_0$ is strictly positive and strictly negative, respectively. Taking $A$ disjoint from both balls, the convergence implies that $w_\varepsilon$ changes sign for small $\varepsilon$. Moreover $J_\varepsilon(w_\varepsilon)\to\frac2n\Sob^{\frac n2}$ by \eqref{eq:Jreduced}. We can therefore apply Lemma~\ref{lem:profile}. By (i), $w_\varepsilon$ has exactly two nodal domains $\omega_\varepsilon^+$ and $\omega_\varepsilon^-$. The function $u_\varepsilon$ is odd in $x\cdot e_1$, so it vanishes on the hyperplane $\{x\cdot e_1=0\}$, and each half-ball contains at least one nodal domain. Hence it contains exactly one, $u_\varepsilon$ has constant sign in each half-ball, and by the strong maximum principle the nodal domains are $B^-$ and $B^+$. This concludes the proof of (a) and (b).

\step{4} \emph{Conclusion.} The statement (c) is Lemma~\ref{lem:profile}(ii). Moreover $(d_1,d_2,\xi_1,\xi_2)$ is a global minimizer of $F$, and (d) is Lemma~\ref{lem:profile}(iii), with Theorem~\ref{thm:partpn}.
\end{proof}

\subsection{Local uniqueness in the ball}
In the ball $F$ is invariant under the rotations, and its critical points in $\widetilde\D$ are not isolated. The next theorem says that the solutions are unique up to rotations.

\begin{theorem}[Local uniqueness in the ball]\label{thm:LUball}
Let $\Omega=B$ and let $z=(d_1,d_2,se_1,te_1)\in\widetilde\D$ be a critical point of $F$ such that $(d_1,d_2,s,t)$ is a nondegenerate critical point of the restriction of $F$ to $\D$. If $u^{(1)}_k$ and $u^{(2)}_k$ have two peaks at $z$, with the same $\varepsilon_k$, then for $k$ large there is a rotation $A_k$, with $A_k\to I$, such that $u^{(2)}_k=u^{(1)}_k\circ A_k$.
\end{theorem}

By Theorem~\ref{thm:classification} the assumption of Theorem~\ref{thm:LUball} holds at every critical point of $F$ in the ball, up to a rotation.

For the proof we show that the rotations are the only degeneracy. As in the proof of Lemma~\ref{lem:diameter}, we write
\[
G(\xi_1,\xi_2)=\widehat g\big(|\xi_1|^2,|\xi_2|^2,\xi_1\cdot\xi_2\big),\qquad \widehat g(A,B,u)=(A+B-2u)^{-\frac{n-2}2}-(1+AB-2u)^{-\frac{n-2}2},
\]
and we recall that $\partial_u\widehat g>0$ at all the points which correspond to $\xi_1,\xi_2\in B$ with $\xi_1\ne\xi_2$.

\begin{lemma}\label{lem:LUrot}
Let $z=(d_1,d_2,se_1,te_1)\in\widetilde\D$ be a critical point of $F$ such that $(d_1,d_2,s,t)$ is a nondegenerate critical point of the restriction of $F$ to $\D$. Then $s<0<t$, $D^2F(z)$ is positive semidefinite on the directions orthogonal to $\D$, and the kernel of $D^2F(z)$ in $\R^2\times\R^n\times\R^n$ is the tangent space $T_z$ to the orbit of $z$ under the rotations, which has dimension $n-1$ and is spanned by the vectors
\begin{equation}\label{eq:LUorbit}
\big(0,0,se_k,te_k\big),\qquad k=2,\dots,n .
\end{equation}
\end{lemma}

\begin{proof}
By Proposition~\ref{prop:Fball}(d), $s<0<t$. We write the variations as $(\dot d_1,\dot d_2,\alpha_1e_1+w_1,\alpha_2e_1+w_2)$, with $w_1,w_2\perp e_1$. The function $F$ depends on $w_1,w_2$ only through $|w_1|^2$, $|w_2|^2$ and $w_1\cdot w_2$, so it is even in $(w_1,w_2)$. Hence the mixed second derivatives with respect to $(\dot d,\alpha)$ and $w$ vanish at $z$, and $D^2F(z)$ is the sum of the Hessian of the restriction of $F$ to $\D$, which is nondegenerate, and of a quadratic form in $(w_1,w_2)$. Let $T(r)=(1-r)^{2-n}$, so that $\tau(\xi)=T(|\xi|^2)$. Since $|\xi_1|^2=s^2+|w_1|^2$, $|\xi_2|^2=t^2+|w_2|^2$ and $\xi_1\cdot\xi_2=st+w_1\cdot w_2$ when $\alpha=0$, the quadratic part in $w$ is
\[
Q(w)=\big(d_1^2T'(s^2)+2d_1d_2\partial_A\widehat g\big)|w_1|^2+2d_1d_2\partial_u\widehat g\,w_1\cdot w_2+\big(d_2^2T'(t^2)+2d_1d_2\partial_B\widehat g\big)|w_2|^2,
\]
where the derivatives of $\widehat g$ are computed at $(s^2,t^2,st)$. Writing $w_i=\sum_{k\ge2}x_i^ke_k$, we get $Q(w)=\sum_{k\ge2}M(x_1^k,x_2^k)\cdot(x_1^k,x_2^k)$ for a symmetric $2\times2$ matrix $M$ with $M_{12}=d_1d_2\partial_u\widehat g>0$.

The rotation by an angle $\beta$ in the plane of $e_1$ and $e_k$ moves $z$ along a curve with $w_1=s\beta e_k+O(\beta^2)$, $w_2=t\beta e_k+O(\beta^2)$ and $\alpha_i=O(\beta^2)$. Since $F$ is invariant under the rotations and $z$ is a critical point, the tangent vector of this curve is in the kernel of $D^2F(z)$, that is, $M(s,t)=0$. Hence $M_{11}=-\frac tsM_{12}$ and $M_{22}=-\frac stM_{12}$. Completing the square gives
\[
Q(w)=-\frac{d_1d_2\,\partial_u\widehat g}{st}\,|tw_1-sw_2|^2.
\]
Since $st<0$ and $\partial_u\widehat g>0$, this form is nonnegative and vanishes precisely when $w_1=sv$ and $w_2=tv$ for some $v\perp e_1$. Thus its kernel is spanned by the vectors in \eqref{eq:LUorbit}.
\end{proof}

In the proof of Theorem~\ref{thm:LUball} we use the slice
\[
\Sigma=\big\{(d_1,d_2,\xi_1,\xi_2)\in\widetilde\D:\ \xi_1=se_1\ \text{for some }s\ne0\big\}.
\]
Its tangent space at $z$ is the set of the variations with $w_1=0$. Since $s\ne0$, the vectors \eqref{eq:LUorbit} have $w_1\ne0$, so that $T_z$ meets the tangent space to $\Sigma$ only at $0$. By Lemma~\ref{lem:LUrot}:

\begin{corollary}\label{cor:LUslice}
Under the assumptions of Lemma~\ref{lem:LUrot}, $D^2F(z)$ is injective on the tangent space to $\Sigma$ at $z$.
\end{corollary}

\begin{proof}[Proof of Theorem~\ref{thm:LUball}]
By Lemma~\ref{lem:LUrot}, $s\ne0$. Let $\mathcal K$ and $\mathcal P_\varepsilon$ be as in Section~\ref{sec:pohmap}, and let $\varpi^{(l)}_k\to z$ be given by Lemma~\ref{lem:LUreduced}. Since $\xi^{(l)}_{1,k}\to se_1\ne0$, there are rotations $A^{(l)}_k\to I$ such that $A^{(l)}_k\xi^{(l)}_{1,k}$ lies on the $e_1$-axis. By Proposition~\ref{prop:reduction}(iii), $u^{(l)}_k\circ(A^{(l)}_k)^{-1}=u_{A^{(l)}_k\varpi^{(l)}_k}$, and the points $\eta^{(l)}_k=A^{(l)}_k\varpi^{(l)}_k$ belong to $\Sigma$ and converge to $z$. These functions are solutions, so that $\mathcal P_{\varepsilon_k}(\eta^{(1)}_k)=\mathcal P_{\varepsilon_k}(\eta^{(2)}_k)=0$. By Corollary~\ref{cor:LUslice}, $D\mathcal G(z)=\Theta_zD^2F(z)$ is injective on the tangent space to $\Sigma$ at $z$. Since $\Sigma$ is relatively open in the linear subspace defined by $\xi_1\in\R e_1$, the difference of any two of its points belongs to $T_z\Sigma$. Arguing as in the proof of Theorem~\ref{thm:LU}(b), we find $\lambda_0,r>0$ such that $|\mathcal G(\eta)-\mathcal G(\eta')|\ge\lambda_0|\eta-\eta'|$ for $\eta,\eta'\in\Sigma$ with $|\eta-z|,|\eta'-z|\le r$. As in the proof of Theorem~\ref{thm:LU}, $\eta^{(1)}_k=\eta^{(2)}_k$ for $k$ large. Hence $u^{(1)}_k\circ(A^{(1)}_k)^{-1}=u^{(2)}_k\circ(A^{(2)}_k)^{-1}$, which is the claim with $A_k=(A^{(1)}_k)^{-1}A^{(2)}_k$.
\end{proof}

\subsection{Characterization of least energy nodal solutions}\label{sec:LUcons}
Now we combine Theorem~\ref{thm:LUball} with the classification of the critical points of $F$ and with the solutions of Theorem~\ref{thm:PDE}. The next theorem contains Theorem~\ref{cor:ballintro}.

\begin{theorem}[Least energy nodal solutions in the ball]\label{thm:LUleast}
Let $\Omega=B$ and let $\varepsilon$ be small.
\begin{enumerate}[label=(\alph*)]
\item If $n\ge26$, the least energy nodal solution of \eqref{eq:BN} is unique up to rotations and change of sign, and it is the solution $u_\varepsilon$ of Theorem~\ref{thm:PDE}. It is invariant under the rotations which fix an axis, it is odd with respect to the hyperplane orthogonal to this axis, and its nodal domains are exactly the two half-balls.
\item If $6\le n\le25$, the least energy nodal solution of \eqref{eq:BN} is unique up to rotations and change of sign, and it is the solution $v_\varepsilon$ of Theorem~\ref{thm:PDE}. It is invariant under the rotations which fix an axis, and it is not odd with respect to any hyperplane. As $\varepsilon\to0$, up to rotations and change of sign, its nodal domains converge to the non-symmetric optimal pair of Theorem~\ref{thm:partpn}(b), and the limits of their harmonic radii are different.
\end{enumerate}
\end{theorem}

\begin{proof}
Least energy nodal solutions exist \cite{CSS86}. Let $\varepsilon_k\to0$ and let $w_k$ be least energy nodal solutions. By Theorem~\ref{thm:nodal}(a) and \eqref{eq:extremaprofile}, up to a subsequence $w_k$ has two peaks at a minimum point $z$ of $F$. By \eqref{eq:infD}, after applying a fixed rotation to the sequence we may assume that $z$ is a minimum point of $F$ in $\D$.

If $n\ge26$, Theorem~\ref{thm:classification}(a) gives $z=z_n$. Both $w_k$ and $u_{\varepsilon_k}$ have two peaks at $z_n$, and by Theorem~\ref{thm:LUball} we have $w_k=u_{\varepsilon_k}\circ A_k$ for $k$ large, with rotations $A_k$.

Let $6\le n\le25$ and let $z'$ be the non-symmetric minimizer of Theorem~\ref{thm:PDE}(b). By Theorem~\ref{thm:classification}(b), either $z=z'$ or $z=Rz'$. If $z=z'$, in the same way $w_k=v_{\varepsilon_k}\circ A_k$. If $z=Rz'$, let $A$ be the rotation by $\pi$ in the plane of $e_1$ and $e_2$. The map $u\mapsto-u$ exchanges the positive and the negative peak, and $A$ changes the sign of the points of the $e_1$-axis. Hence $-w_k\circ A$ has two peaks at $z'$, and $-w_k\circ A=v_{\varepsilon_k}\circ A_k$ for $k$ large, with rotations $A_k$.

Since every sequence $\varepsilon_k\to0$ has such a subsequence, the claim holds for all small $\varepsilon$. The other properties are those in Theorem~\ref{thm:PDE}; as we have seen after that theorem, $v_\varepsilon$ is not odd with respect to any hyperplane.
\end{proof}

\begin{proof}[Proof of Theorem~\ref{cor:ballintro}]
It is Theorem~\ref{thm:LUleast}. For $6\le n\le25$, by Theorem~\ref{thm:partpn}(b) and Remark~\ref{rem:volumes}, the domain with the larger harmonic radius contains the centre of the ball, and its peak is closer to the centre.
\end{proof}

\begin{remark}[Volumes of the nodal domains]\label{rem:nodalvolumes}
Let $6\le n\le25$ and let $v_\varepsilon$ be the solution of Theorem~\ref{thm:PDE}(b), with limiting peaks at $-ae_1$ and $be_1$, where $a<b$. The inclusions of Remark~\ref{rem:volumes} also hold for the nodal domains of $v_\varepsilon$ for all sufficiently small $\varepsilon$. More precisely,
\[
\Big\{x\in B:x_1\le\frac{b-a}{2}\Big\}\subset\{v_\varepsilon>0\},
\qquad
\{v_\varepsilon<0\}\subset\Big\{x\in B:x_1>\frac{b-a}{2}\Big\}.
\]
In particular, $|\{v_\varepsilon>0\}|>|B|/2>|\{v_\varepsilon<0\}|$.

It suffices to prove the first inclusion. Suppose that $\varepsilon_k\to0$ and that $x_k\in B$ satisfy $x_k\cdot e_1\le(b-a)/2$ and $v_{\varepsilon_k}(x_k)\le0$. Passing to a subsequence, let $x_k\to x\in\overline B$. If $x\in B$, then $x\in\omega_1$ by Remark~\ref{rem:volumes}. By Theorem~\ref{thm:PDE}(d), a closed ball about $x$ contained in $\omega_1$ lies in $\{v_{\varepsilon_k}>0\}$ for $k$ large, a contradiction.

It remains to consider $x\in\partial B$. For $\Gamma=d_1G(\cdot,-ae_1)-d_2G(\cdot,be_1)$, the explicit formula for $G$ gives
\[
-\partial_\nu\Gamma(x)=(n-2)\left(
d_1\frac{1-a^2}{|x+ae_1|^n}-d_2\frac{1-b^2}{|x-be_1|^n}
\right)>0,
\]
because $|x+ae_1|\le|x-be_1|$, $a<b$ and $d_1>d_2$. By the $C^1$ convergence in \eqref{eq:profile} up to the boundary, the radial derivative of $v_{\varepsilon_k}$ is strictly negative on the segment from $x_k$ to $x_k/|x_k|$ for $k$ large, since the whole segment converges to $x$. As $v_{\varepsilon_k}$ vanishes on $\partial B$, we obtain $v_{\varepsilon_k}(x_k)>0$, again a contradiction.
\end{remark}

\begin{remark}[The odd solution]\label{rem:odd}
For $6\le n\le25$ the odd solution $u_\varepsilon$ of Theorem~\ref{thm:PDE}(a) is a nodal solution with two peaks, and its nodal domains are the two half-balls. It does not have least energy, since $J_\varepsilon(v_\varepsilon)<J_\varepsilon(u_\varepsilon)$, and the two half-balls are not an optimal partition.
\end{remark}

\begin{remark}[The condition $n\ge6$]\label{rem:CSS}
Cerami, Solimini and Struwe \cite{CSS86} proved the existence of sign-changing solutions of \eqref{eq:BN} for $n\ge6$ and $0<\varepsilon<\lambda_1(\Omega)$, by showing that the natural minimax level is smaller than the sum of $\frac1n\Sob^{\frac n2}$ and of the least energy of the positive solutions. For $\varepsilon$ small, by \eqref{eq:energyone} and \eqref{eq:menergy} this inequality has a geometric meaning: at the main order it is the inequality $\mathfrak R_\Omega>\hr_\Omega^{p_n}$ of Lemma~\ref{lem:H}, where the condition $n\ge6$ is used. In the ball it says that $\mathfrak R_B>1$: two domains are better than the whole ball.
\end{remark}

\appendix
\section{Classification of the critical points of $F$}\label{sec:proofclass}
In this appendix we prove Theorem~\ref{thm:classification} and Proposition~\ref{prop:Fball}, following the steps of Section~\ref{sec:idea}. We use the notation of Section~\ref{sec:setup}, with $\Omega=B$ and $q=4/(n-2)$.

\subsection{Symmetry and existence of a global minimizer}\label{sec:prelim}
Before we look for the critical points of $F$, we need two general facts. The first one is the invariance of $F$ under the reflection $R$: at a symmetric point, we can study separately the variations which preserve the symmetry and those which break it. The second one is the existence of a minimum point. After this, we know what to look for, and the question is only whether the minimum point is symmetric.

\subsubsection{The reflection symmetry}
For $-1<s<t<1$ we have
\begin{equation}\label{eq:diffsq}
(1-st)^2-(t-s)^2=(1-s^2)(1-t^2)>0 ,
\end{equation}
so that $t-s<1-st$ and $g(s,t)>0$. Moreover $h$ is even and $g(-t,-s)=g(s,t)$, hence $R(\D)=\D$ and
\begin{equation}\label{eq:FR}
F\circ R=F .
\end{equation}
Near a symmetric point we write the points of $\D$ as
\[
(d_1,d_2,s,t)=(d+\mu,\ d-\mu,\ -r+\nu,\ r+\nu).
\]
This is a linear invertible change of variables, and the symmetric points are those with $\mu=\nu=0$. We call \emph{symmetric} the variations of $(d,r)$ with $\mu=\nu=0$, and \emph{antisymmetric} the variations of $(\mu,\nu)$, in which the two points move in the same direction and $d_1$ and $d_2$ change in opposite ways.

\begin{lemma}\label{lem:split}
Let $\widetilde F(d,r,\mu,\nu)=F(d+\mu,\,d-\mu,\,-r+\nu,\,r+\nu)$. At every symmetric point:
\begin{enumerate}[label=(\roman*)]
\item $\partial_\mu\widetilde F=\partial_\nu\widetilde F=0$;
\item the Hessian of $\widetilde F$ is block diagonal, with one block for the variables $(d,r)$ and one for the variables $(\mu,\nu)$.
\end{enumerate}
\end{lemma}

\begin{proof}
In the variables $(d,r,\mu,\nu)$ the map $R$ is $(d,r,\mu,\nu)\mapsto(d,r,-\mu,-\nu)$. By \eqref{eq:FR}, $\widetilde F$ is even in $(\mu,\nu)$. Hence its first derivatives with respect to $\mu$ and $\nu$ are odd in $(\mu,\nu)$, and they vanish at $\mu=\nu=0$ for all $(d,r)$. This gives (i) and, differentiating with respect to $d$ and $r$, also (ii).
\end{proof}

Since the change of variables is linear and invertible, the Morse index and the nondegeneracy of a critical point can be computed in the variables $(d,r,\mu,\nu)$.

\subsubsection{Existence of a minimum point}
The existence of a minimum point is a particular case of the results of Section~\ref{sec:nodal}.

\begin{proposition}\label{prop:min}
The function $F$ attains its minimum in $\D$, and $\min_\D F<-\mathfrak m$.
\end{proposition}

\begin{proof}
In the ball $\hr_B=1$. By Lemma~\ref{lem:H} and Proposition~\ref{prop:S}, $F$ attains its minimum in $\widetilde\D$, and the minimum is $-\mathfrak m\,\mathfrak R_B<-\mathfrak m$. If $(d_1,d_2,\xi_1,\xi_2)$ is a minimum point, then by Lemma~\ref{lem:diameter} also $(d_1,d_2,-|\xi_1|,|\xi_2|)$ is a minimum point, and it belongs to $\D$.
\end{proof}

\subsection{The symmetric critical point}\label{sec:symhess}
The natural candidate for the minimum is a symmetric point. Here we show that there is only one symmetric critical point, $z_n$, and we compute the Hessian of $F$ at $z_n$. With respect to the symmetric variations $z_n$ is always a minimum. With respect to the antisymmetric variations it can be a minimum or not, and this depends on the sign of one number, $D_n(r_n)$.

\subsubsection{Symmetric variations: $z_n$ is a minimum}\label{sec:sym}
At the symmetric points, by \eqref{eq:F},
\begin{equation}\label{eq:Fsym}
F(d,d,-r,r)=2B_n(r)\,d^2-2d^q,
\end{equation}
where $B_n>0$ is the function in \eqref{eq:Bn}. Its derivative is given by the function $P_n$ in \eqref{eq:Pn}:
\begin{equation}\label{eq:Bnprime}
\begin{aligned}
B_n'(r)&=2(n-2)r\big[(1-r^2)^{-(n-1)}+(1+r^2)^{-(n-1)}\big]-2(n-2)(2r)^{-(n-1)}\\
&=2(n-2)(2r)^{-(n-1)}\big(P_n(r)-1\big).
\end{aligned}
\end{equation}

\begin{lemma}\label{lem:Pn}
The function $P_n$ is strictly increasing in $(0,1)$, with $P_n'>0$, $P_n(r)\to0$ as $r\to0$ and $P_n(r)\to+\infty$ as $r\to1$. Hence the equation $P_n(r)=1$ has exactly one solution in $(0,1)$, which we denote by $r_n$.
\end{lemma}

\begin{proof}
The functions $r$, $\frac{2r}{1-r^2}$ and $\frac{2r}{1+r^2}$ are positive and have positive derivative in $(0,1)$. Hence the same is true for $P_n$. The limits are immediate.
\end{proof}

\begin{proposition}\label{prop:sym}
Let
\begin{equation}\label{eq:dn}
d_n=\Big(\frac q{2B_n(r_n)}\Big)^{\frac1{2-q}} .
\end{equation}
Then $z_n=(d_n,d_n,-r_n,r_n)$ is the only symmetric critical point of $F$ in $\D$, and the Hessian of $F$ at $z_n$ is positive definite on the symmetric variations.
\end{proposition}

\begin{proof}
By Lemma~\ref{lem:split}(i), a symmetric point is critical for $F$ if and only if $(d,r)$ is a critical point of the function \eqref{eq:Fsym}, that is,
\begin{equation}\label{eqcritiche}
q\,d^{q-2}=2B_n(r)\qquad\text{and}\qquad B_n'(r)=0 .
\end{equation}
By \eqref{eq:Bnprime} and Lemma~\ref{lem:Pn} the second equation gives $r=r_n$, and then the first one gives $d=d_n$.

The symmetric block of the Hessian is the Hessian of \eqref{eq:Fsym} at $(d_n,r_n)$. Since $B_n'(r_n)=0$, the mixed derivative $4d_nB_n'(r_n)$ is zero. By \eqref{eqcritiche}, the second derivative with respect to $d$ is
\[
4B_n(r_n)-2q(q-1)d_n^{q-2}=4(2-q)B_n(r_n)>0 .
\]
The second derivative with respect to $r$ is $2d_n^2B_n''(r_n)$ and, differentiating \eqref{eq:Bnprime} at $r_n$, where $P_n(r_n)=1$, we get $B_n''(r_n)=2(n-2)(2r_n)^{-(n-1)}P_n'(r_n)>0$.
\end{proof}

\subsubsection{Antisymmetric variations: the number $D_n(r_n)$}\label{sec:anti}
By Lemma~\ref{lem:split}(ii) and Proposition~\ref{prop:sym}, the nature of the critical point $z_n$ is determined by the antisymmetric block of the Hessian. We show that the sign of its determinant is opposite to the sign of $D_n(r_n)$, where $D_n$ is the function in \eqref{eq:Dn}. First we rewrite the equation $P_n(r_n)=1$.

\begin{lemma}\label{lem:id}
Let $r=r_n$, $h=h(r)$ and $g=g(-r,r)$. Then
\begin{align}
(1-r^2)^2(1+r^2)^{-(n-1)}&=2r^2h-(1-r^2)g, \label{gr}\\
\frac gh&=\frac{2r^2}{1-r^2}-\Big(\frac{1-r^2}{1+r^2}\Big)^{n-1}, \label{eq:gh}\\
D_n(r)&=10r^2-2+q\,(1-r^2)\,\frac{h+g}h . \label{eq:Dnrn}
\end{align}
\end{lemma}

\begin{proof}
Multiplying the equation $P_n(r)=1$ by $(2r)^{-(n-2)}$ we get
\[
(2r)^{-(n-2)}=2r^2\big[(1-r^2)^{-(n-1)}+(1+r^2)^{-(n-1)}\big].
\]
Since $g=(2r)^{-(n-2)}-(1+r^2)(1+r^2)^{-(n-1)}$, it follows that
\[
g=2r^2(1-r^2)^{-(n-1)}-(1-r^2)(1+r^2)^{-(n-1)} .
\]
Multiplying by $1-r^2$ we obtain \eqref{gr}, and dividing by $h=(1-r^2)^{-(n-2)}$ we obtain \eqref{eq:gh}. By \eqref{eq:gh},
\[
(1-r^2)\,\frac{h+g}h=1+r^2-(1-r^2)\Big(\frac{1-r^2}{1+r^2}\Big)^{n-1},
\]
and \eqref{eq:Dnrn} is the definition \eqref{eq:Dn}.
\end{proof}

\begin{proposition}\label{prop:anti}
Let $r=r_n$, $d=d_n$, $h=h(r)$ and $g=g(-r,r)$. The antisymmetric block of the Hessian of $F$ at $z_n$, in the variables $(\mu,\nu)$, is the matrix $\mathcal A$ with entries
\begin{equation}\label{eq:secvar}
\begin{gathered}
\mathcal A_{11}=4\big[2h-q(h+g)\big],\qquad \mathcal A_{12}=-\frac{8(n-2)\,r\,d\,h}{1-r^2},\\
\mathcal A_{22}=\frac{4(n-2)\,d^2}{(1-r^2)^2}\big[2(n-2)r^2h+(1-r^2)(h+g)\big]>0,
\end{gathered}
\end{equation}
and
\begin{equation}\label{eq:det}
\det\mathcal A=-\frac{16(n-2)\,d^2\,h\,(h+g)}{(1-r^2)^2}\,D_n(r_n).
\end{equation}
Consequently, if $D_n(r_n)>0$, then $z_n$ is a nondegenerate critical point of Morse index one; if $D_n(r_n)<0$, it is a nondegenerate strict local minimum.
\end{proposition}

\begin{proof}
We compute the second order terms in $(\mu,\nu)$ of
\begin{align*}
F(d+\mu,d-\mu,-r+\nu,r+\nu)={}&h(-r+\nu)(d+\mu)^2+h(r+\nu)(d-\mu)^2\\
&+2g(-r+\nu,r+\nu)(d^2-\mu^2)-(d+\mu)^q-(d-\mu)^q .
\end{align*}
By the definition of $h$,
\[
h'(r)=\frac{2(n-2)r}{1-r^2}\,h,\qquad h''(r)=\frac{2(n-2)\big(1+(2n-3)r^2\big)}{(1-r^2)^2}\,h .
\]
Since $h'(-r)=-h'(r)$, the quadratic form associated with the Hessian of the first two terms is
\[
4h\,\mu^2-8d\,h'(r)\,\mu\nu+2d^2h''(r)\,\nu^2 .
\]
For the third term, $g(-r+\nu,r+\nu)=(2r)^{-(n-2)}-(1+r^2-\nu^2)^{-(n-2)}$, because in this case $t-s=2r$ and $1-st=1+r^2-\nu^2$. We get
\[
-4g\,\mu^2-4(n-2)\,d^2(1+r^2)^{-(n-1)}\nu^2 .
\]
By the first equation in \eqref{eqcritiche}, $q\,d^{q-2}=2(h+g)$, and the last two terms give
\[
-2q(q-1)d^{q-2}\mu^2=-4(q-1)(h+g)\,\mu^2 .
\]
The coefficient of $\mu^2$ is $4h-4g-4(q-1)(h+g)=\mathcal A_{11}$, and half the coefficient of $\mu\nu$ is $-4d\,h'(r)=\mathcal A_{12}$. By \eqref{gr}, the coefficient of $\nu^2$ is
\[
\frac{4(n-2)\,d^2}{(1-r^2)^2}\Big[\big(1+(2n-3)r^2\big)h-2r^2h+(1-r^2)g\Big]=\mathcal A_{22} .
\]
This proves \eqref{eq:secvar}. Moreover $\mathcal A_{12}^2=\frac{16(n-2)d^2}{(1-r^2)^2}\,4(n-2)r^2h^2$, so that
\[
\frac{(1-r^2)^2}{16(n-2)\,d^2}\det\mathcal A=\big[2h-q(h+g)\big]\big[2(n-2)r^2h+(1-r^2)(h+g)\big]-4(n-2)r^2h^2 .
\]
Since $(n-2)q=4$, the right-hand side is
\[
2(1-r^2)h(h+g)-8r^2h(h+g)-q(1-r^2)(h+g)^2=-h(h+g)\Big[10r^2-2+q(1-r^2)\frac{h+g}h\Big],
\]
and \eqref{eq:det} follows from \eqref{eq:Dnrn}.

By Lemma~\ref{lem:split}(ii) and Proposition~\ref{prop:sym}, the number of negative eigenvalues of the Hessian at $z_n$ is that of $\mathcal A$. If $D_n(r_n)>0$, then $\det\mathcal A<0$ and $\mathcal A$ has one positive and one negative eigenvalue. If $D_n(r_n)<0$, then $\det\mathcal A>0$ and, since $\mathcal A_{22}>0$, $\mathcal A$ is positive definite.
\end{proof}

\subsection{The dimensional threshold}\label{sec:sign}
By Proposition~\ref{prop:anti}, $z_n$ is a local minimum if $D_n(r_n)<0$, and it is a saddle if $D_n(r_n)>0$. Here we show that the sign changes between $n=25$ and $n=26$. For $6\le n\le25$ this is already sufficient to say that the minimum point of $F$, which exists by Proposition~\ref{prop:min}, is not symmetric: the half-balls are not optimal.

The proof has two steps. First, $D_n(r_n)$ is a decreasing function of $n$ (Lemma~\ref{lem:mono}). Hence it is enough to know its sign for $n=25$ and $n=26$, and for this we need a lower bound for $r_{25}$ and an upper bound for $r_{26}$. Since $D_n(r_n)$ changes sign between $n=25$ and $n=26$, its absolute value is small for these two values, and the two bounds must be sharp; they are given by explicit rational numbers.

\subsubsection{Some properties of $r_n$}
For $r\in(0,1)$ let
\begin{equation}\label{eq:ABX}
A(r)=\frac{2r}{1-r^2},\qquad B(r)=\frac{2r}{1+r^2},\qquad X(r)=\frac1{A(r)}=\frac{1-r^2}{2r},
\end{equation}
so that $P_n=r(A^{n-1}+B^{n-1})$. The functions $A$ and $B$ are increasing, and $X$ and $\frac BA=\frac{1-r^2}{1+r^2}$ are decreasing. We compare $r_n$ with the number
\[
\theta=\sqrt2-1,
\]
which is the limit of $r_n$ (Remark~\ref{rem:asym}). Since $1-\theta^2=2\theta$ and $1+\theta^2=2\sqrt2\,\theta$,
\begin{equation}\label{eq:theta}
A(\theta)=X(\theta)=1,\qquad B(\theta)=\frac{1-\theta^2}{1+\theta^2}=\frac1{\sqrt2}.
\end{equation}

\begin{lemma}\label{lem:facts}
\begin{enumerate}[label=(\roman*)]
\item $r_n>\theta$.
\item If $P_n(r)=1$, then $D_n(r)=G_n(r)$, where
\begin{equation}\label{eq:Dcon}
G_n(r)=10r^2-2+\frac8{n-2}\big[1-X(r)^n\big].
\end{equation}
Moreover $G_n$ is strictly increasing in $(0,1)$.
\end{enumerate}
\end{lemma}

\begin{proof}
(i) By \eqref{eq:theta}, $P_n(\theta)=\theta\big(1+2^{-\frac{n-1}2}\big)<1$, because $2^{-\frac{n-1}2}<\sqrt2=\frac1\theta-1$. Since $P_n$ is increasing and $P_n(r_n)=1$, we get $r_n>\theta$.

(ii) We multiply the equation $P_n(r)=1$ by $\frac{1-r^2}rX^{n-1}=2X^n$. Since $AX=1$ and $BX=\frac{1-r^2}{1+r^2}$, we obtain
\[
(1-r^2)\Big[1+\Big(\frac{1-r^2}{1+r^2}\Big)^{n-1}\Big]=2X(r)^n .
\]
Hence the bracket in \eqref{eq:Dn} is $2-2X(r)^n$, and \eqref{eq:Dcon} follows because $2q=\frac8{n-2}$. The function $G_n$ is increasing because $X$ is decreasing.
\end{proof}

\subsubsection{Monotonicity in the dimension}
By Lemma~\ref{lem:facts}(ii), $D_n(r_n)=G_n(r_n)$.

\begin{lemma}\label{lem:mono}
For every integer $n\ge6$:
\begin{enumerate}[label=(\roman*)]
\item $\theta<r_{n+1}<r_n<\frac12$;
\item $G_{n+1}(r)\le G_n(r)$ for every $r\in[\theta,1)$;
\item $D_{n+1}(r_{n+1})<D_n(r_n)$.
\end{enumerate}
\end{lemma}

\begin{proof}
(i) By Lemma~\ref{lem:facts}(i) and $P_n(\frac12)>\frac12(\frac43)^5>1$, we have $\theta<r_n<\frac12$ for all $n\ge6$. Fix $r_n$. The function
\[
u\longmapsto Q_u(r_n)=r_n\big(A(r_n)^u+B(r_n)^u\big)
\]
is convex, with $Q_0(r_n)=2r_n<1$ and $Q_{n-1}(r_n)=P_n(r_n)=1$. Comparing the slopes of the secants on $[0,n-1]$ and $[n-1,n]$ gives
\[
P_{n+1}(r_n)-1=Q_n(r_n)-Q_{n-1}(r_n)
\ge\frac{Q_{n-1}(r_n)-Q_0(r_n)}{n-1}
=\frac{1-2r_n}{n-1}>0.
\]
Since $P_{n+1}$ is strictly increasing and $P_{n+1}(r_{n+1})=1$, we obtain $r_{n+1}<r_n$.

(ii) Let $x=X(r)\in(0,1]$ and $a_N=\frac{1-x^N}{N-2}$. We show that $a_{N+1}\le a_N$ for $N\ge6$. If $x=1$ both vanish. Otherwise, with $S_N=1+x+\dots+x^{N-1}$, the inequality reads $(N-2)S_{N+1}\le(N-1)S_N$, that is, $(N-2)x^N\le S_N$, and this holds because $S_N\ge Nx^{N-1}\ge Nx^N$. Since $G_n(r)=10r^2-2+8a_n$, this is (ii).

(iii) By (i), (ii) and the monotonicity of $G_{n+1}$,
\[
D_{n+1}(r_{n+1})=G_{n+1}(r_{n+1})<G_{n+1}(r_n)\le G_n(r_n)=D_n(r_n).\qedhere
\]
\end{proof}

\subsubsection{The threshold}
We compare $r_n$ with a rational number $\mathfrak r$. Since $P_n$ and $G_n$ are increasing, if $P_n(\mathfrak r)<1$, then $r_n>\mathfrak r$ and $D_n(r_n)>G_n(\mathfrak r)$; if $P_n(\mathfrak r)>1$, then $r_n<\mathfrak r$ and $D_n(r_n)<G_n(\mathfrak r)$.

\begin{proposition}\label{prop:sign}
If $6\le n\le25$, then $D_n(r_n)>0$. If $n\ge26$, then $D_n(r_n)<0$.
\end{proposition}

\begin{proof}
By Lemma~\ref{lem:mono}(iii) it is enough to prove that $D_{25}(r_{25})>0$ and $D_{26}(r_{26})<0$.

For $n=25$ take $\mathfrak r=\frac{31}{73}$. Substituting in \eqref{eq:Pn} and \eqref{eq:Dcon} and clearing denominators gives
\[
\begin{aligned}
P_{25}(\mathfrak r)&=\frac{31}{73}\left[\left(\frac{2263}{2184}\right)^{24}
+\left(\frac{2263}{3145}\right)^{24}\right]<1,\\
G_{25}(\mathfrak r)&=10\,\frac{961}{5329}-2+\frac8{23}\left[1-\left(\frac{2184}{2263}\right)^{25}\right]>0.
\end{aligned}
\]
Thus $r_{25}>\mathfrak r$ and $D_{25}(r_{25})=G_{25}(r_{25})>G_{25}(\mathfrak r)>0$.

For $n=26$ take $\mathfrak r=\frac{73}{172}$. Keeping only the first term of $P_{26}$ and comparing rational numbers as above, we find
\[
\begin{aligned}
P_{26}(\mathfrak r)&>\frac{73}{172}\left(\frac{25112}{24255}\right)^{25}>1,\\
G_{26}(\mathfrak r)&=10\,\frac{5329}{29584}-2+\frac13\left[1-\left(\frac{24255}{25112}\right)^{26}\right]<0.
\end{aligned}
\]
Thus $r_{26}<\mathfrak r$ and $D_{26}(r_{26})=G_{26}(r_{26})<G_{26}(\mathfrak r)<0$.
\end{proof}

\begin{remark}[Large dimensions]\label{rem:asym}
As $n\to\infty$,
\[
r_n\to\theta=\sqrt2-1,\qquad \frac{g(-r_n,r_n)}{h(r_n)}\to\theta,\qquad D_n(r_n)\to28-20\sqrt2<0 .
\]
Indeed, let $b\in(\theta,1)$. Then $A(b)>1$, so that $P_n(b)\ge b\,A(b)^{n-1}\to+\infty$ and $r_n<b$ for $n$ large. Since $r_n>\theta$, we get the first limit. The other two follow from \eqref{eq:gh} and \eqref{eq:Dnrn}, because $q\to0$ and $\frac{1-r_n^2}{1+r_n^2}\le\frac1{\sqrt2}$. Thus for large $n$ the sign of $D_n(r_n)$ is the sign of its limit, while for small $n$ the last term in \eqref{eq:Dnrn}, which is positive and of order $\frac1n$, prevails. The threshold between $25$ and $26$ comes from this competition.
\end{remark}

\subsection{The non-symmetric critical points}\label{sec:mobred}
The analysis near $z_n$ leaves two questions open. If $n\ge26$, $z_n$ is a local minimum, but there could be another critical point with smaller energy. If $6\le n\le25$, the minimum point is not symmetric, but we do not know how many non-symmetric critical points there are. To answer both questions we have to find all of them.

The equations for the critical points are four, in four unknowns. The main idea is that the quadratic part of $F$ is invariant, in suitable variables, under the Möbius transformations which preserve the diameter (Section~\ref{sec:moebius}). By means of this invariance we reduce the four equations to one equation $J_n(r)=0$, with $r\in(r_n,1)$ (Section~\ref{sec:reduction}). At the end $r=r_n$ of the interval we find again the symmetric point, and the sign of $J_n$ near $r_n$ is given by the number $D_n(r_n)$. Then we count the zeros of $J_n$ (Section~\ref{subsec:analytic-crossings}), and we prove Theorem~\ref{thm:classification}.

\subsubsection{The Möbius invariance}\label{sec:moebius}
For $-1<s<t<1$ let
\begin{equation}\label{lambda}
\lambda=\lambda(s,t)=\frac{t-s}{1-st}\in(0,1)
\end{equation}
be the pseudo-hyperbolic distance of $s$ and $t$. By \eqref{eq:diffsq},
\begin{equation}\label{eq:one-minus-lambda}
1-\lambda^2=\frac{(1-s^2)(1-t^2)}{(1-st)^2}\qquad\text{and}\qquad \frac{1-\lambda^2}{\lambda^2}=\frac{(1-s^2)(1-t^2)}{(t-s)^2}.
\end{equation}
For $\lambda\in(0,1)$ let
\begin{equation}\label{eq:gamma-alpha}
\gamma(\lambda)=(1-\lambda^2)^{\frac{n-2}2}\big(\lambda^{-(n-2)}-1\big),\qquad
\alpha(\lambda)=(1-\lambda^2)^{\frac{n-2}2}\big(\lambda^{-(n-1)}-\lambda\big).
\end{equation}

\begin{lemma}\label{lem:moebius}
\begin{enumerate}[label=(\alph*)]
\item $g(s,t)=\sqrt{h(s)h(t)}\,\gamma(\lambda(s,t))$;
\item $(1-\lambda^2)\gamma'(\lambda)=-(n-2)\,\alpha(\lambda)$;
\item $(1-s^2)\partial_s\lambda=-(1-\lambda^2)$ and $(1-t^2)\partial_t\lambda=1-\lambda^2$.
\end{enumerate}
\end{lemma}

\begin{proof}
(a) Since $\sqrt{h(s)h(t)}=[(1-s^2)(1-t^2)]^{-\frac{n-2}2}$, by \eqref{eq:one-minus-lambda}
\[
\frac{g(s,t)}{\sqrt{h(s)h(t)}}=\Big(\frac{1-\lambda^2}{\lambda^2}\Big)^{\frac{n-2}2}-(1-\lambda^2)^{\frac{n-2}2}=\gamma(\lambda).
\]
(b) Differentiating \eqref{eq:gamma-alpha},
\[
(1-\lambda^2)\gamma'(\lambda)=-(n-2)(1-\lambda^2)^{\frac{n-2}2}\big[\lambda(\lambda^{-(n-2)}-1)+(1-\lambda^2)\lambda^{-(n-1)}\big]=-(n-2)\,\alpha(\lambda).
\]
(c) By \eqref{lambda}, $\partial_s\lambda=-\frac{1-t^2}{(1-st)^2}$ and $\partial_t\lambda=\frac{1-s^2}{(1-st)^2}$, and the claim follows from \eqref{eq:one-minus-lambda}.
\end{proof}

\noindent\emph{Normal form.} Let
\begin{equation}\label{eq:etai}
\eta_1=h(s)^{\frac12}d_1,\qquad \eta_2=h(t)^{\frac12}d_2 .
\end{equation}
By \eqref{eq:qball}, $d_1^q=(1-s^2)^{\frac{(n-2)q}2}\eta_1^q=(1-s^2)^2\eta_1^q$, and in the same way $d_2^q=(1-t^2)^2\eta_2^q$. By Lemma~\ref{lem:moebius}(a),
\begin{equation}\label{eq:normal-form}
F=\eta_1^2+\eta_2^2+2\gamma(\lambda)\,\eta_1\eta_2-(1-s^2)^2\eta_1^q-(1-t^2)^2\eta_2^q .
\end{equation}
The change of variables $(d_1,d_2,s,t)\mapsto(\eta_1,\eta_2,s,t)$ is a smooth diffeomorphism of $\D$ onto itself, so that we can find the critical points of $F$, and check if they are nondegenerate, in the variables $(\eta_1,\eta_2,s,t)$. The main point is that the quadratic part in \eqref{eq:normal-form} depends on the positions only through $\lambda$.

\noindent\emph{The Möbius vector field.} In the variables $(\eta_1,\eta_2,s,t)$ let
\[
X_0=(1-s^2)\partial_s+(1-t^2)\partial_t .
\]
By Lemma~\ref{lem:moebius}(c), $X_0\lambda=0$.

\begin{lemma}\label{lem:balance}
At every point of $\D$
\begin{equation}\label{eq:balance}
X_0F=4\big(s\,d_1^q+t\,d_2^q\big).
\end{equation}
Consequently, every critical point of $F$ satisfies $s\,d_1^q+t\,d_2^q=0$ and $s<0<t$; if moreover $s=-t$, then $d_1=d_2$.
\end{lemma}

\begin{proof}
Since $X_0\lambda=0$, $X_0$ annihilates the quadratic part of \eqref{eq:normal-form}. Moreover $X_0(1-s^2)^2=-4s(1-s^2)^2$ and $X_0(1-t^2)^2=-4t(1-t^2)^2$, hence
\[
X_0F=4s(1-s^2)^2\eta_1^q+4t(1-t^2)^2\eta_2^q=4(s\,d_1^q+t\,d_2^q).
\]
At a critical point $X_0F=0$. Since $d_1,d_2>0$ and $s<t$, this gives $s<0<t$ and, if $s=-t$, $d_1=d_2$.
\end{proof}

\subsubsection{Reduction to one equation}\label{sec:reduction}
At a critical point the two peaks are on opposite sides of the centre. Hence we write $s=-a$ and $t=b$, with $a,b\in(0,1)$. For each pair $(-a,b)$ there is a unique $r\in(0,1)$ such that the symmetric pair $(-r,r)$ has the same pseudo-hyperbolic distance, that is,
\begin{equation}\label{eq:lambdar}
\lambda_r:=\frac{2r}{1+r^2}=\lambda(-a,b)=\frac{a+b}{1+ab},
\end{equation}
because $r\mapsto\frac{2r}{1+r^2}$ is an increasing bijection of $(0,1)$. We use $r$ as a parameter: at fixed $r$, the coefficient $\gamma(\lambda)$ in \eqref{eq:normal-form} is constant. The equations for the critical points first determine the pair $(a,b)$ as a function of $r$, up to interchange, and then they give one scalar equation in $r$.

We write $\gamma_r=\gamma(\lambda_r)$ and $\alpha_r=\alpha(\lambda_r)$, and for $x\in(0,1)$ we put
\begin{equation}\label{eq:f-Psi}
f_r(x)=\frac{\alpha_r}{x}-\gamma_r,\qquad
\Psi_r(x)=\log x+2\log(1-x^2)+\frac q2\log f_r(x)\quad\text{if }f_r(x)>0.
\end{equation}
By Lemma~\ref{lem:moebius}(a) with $(s,t)=(-r,r)$,
\begin{equation}\label{eq:gammar}
\gamma_r=\frac{g(-r,r)}{h(r)} .
\end{equation}

\begin{theorem}[One-variable reduction]\label{thm:reduction}
For every $r\in(r_n,1)$ the system
\begin{equation}\label{eq:system}
f_r(a)f_r(b)=1,\qquad \frac{a+b}{1+ab}=\lambda_r,\qquad 0<a<b<1,
\end{equation}
has exactly one solution $(a(r),b(r))$, which depends analytically on $r$. Let
\begin{equation}\label{eq:Hn}
J_n(r)=\Psi_r(b(r))-\Psi_r(a(r))=\log\frac ba+2\log\frac{1-b^2}{1-a^2}-q\log f_r(a),\qquad a=a(r),\ b=b(r).
\end{equation}
Then the critical points of $F$ in $\D$ are $z_n$ and, for each zero $r$ of $J_n$ in $(r_n,1)$, two points exchanged by $R$, with $(s,t)=(-a(r),b(r))$ and $(s,t)=(-b(r),a(r))$. Moreover
\begin{equation}\label{eq:bif-limit}
\lim_{r\downarrow r_n}\frac{J_n(r)}{b(r)-a(r)}=-\frac{D_n(r_n)}{2r_n(1-r_n^2)} .
\end{equation}
\end{theorem}

By \eqref{eq:bif-limit} and Proposition~\ref{prop:sign}, near $r_n$ the function $J_n$ is negative if $6\le n\le25$ and positive if $n\ge26$. By \eqref{eq:det}, the limit has the sign of the determinant of the antisymmetric block of the Hessian at $z_n$. The proof of the theorem follows from the next three lemmas.

\begin{lemma}[The equations for the critical points]\label{lem:crit-eq}
Let $a,b\in(0,1)$ and let $r$ be given by \eqref{eq:lambdar}. There is a critical point of $F$ with $(s,t)=(-a,b)$ if and only if $f_r(a)>0$, $f_r(b)>0$ and
\begin{equation}\label{eq:crit-ab}
\text{(i)}\ \ f_r(a)f_r(b)=1,\qquad\text{(ii)}\ \ \Psi_r(a)=\Psi_r(b).
\end{equation}
In this case the critical point is unique, and $\frac{\eta_1}{\eta_2}=f_r(a)$.
\end{lemma}

\begin{proof}
We use the variables $(\eta_1,\eta_2,s,t)$ and \eqref{eq:normal-form}, and we write $\alpha=\alpha_r$, $\gamma=\gamma_r$.

\step{1} \emph{The equations.} By Lemma~\ref{lem:moebius}(b),(c),
\begin{align*}
(1-s^2)\partial_sF&=4s(1-s^2)^2\eta_1^q+2(n-2)\alpha\,\eta_1\eta_2,&
\eta_1\partial_{\eta_1}F&=2\eta_1^2+2\gamma\eta_1\eta_2-q(1-s^2)^2\eta_1^q,\\
(1-t^2)\partial_tF&=4t(1-t^2)^2\eta_2^q-2(n-2)\alpha\,\eta_1\eta_2,&
\eta_2\partial_{\eta_2}F&=2\eta_2^2+2\gamma\eta_1\eta_2-q(1-t^2)^2\eta_2^q .
\end{align*}
With $s=-a$ and $t=b$, the equations $\partial_sF=\partial_tF=0$ are
\begin{equation}\label{eq:pos-eq}
a(1-a^2)^2\eta_1^q=b(1-b^2)^2\eta_2^q=\frac{n-2}2\,\alpha\,\eta_1\eta_2 ,
\end{equation}
and the equations $\partial_{\eta_1}F=\partial_{\eta_2}F=0$ are
\begin{equation}\label{eq:eta-eq}
q(1-a^2)^2\eta_1^q=2\eta_1\eta_2\Big(\frac{\eta_1}{\eta_2}+\gamma\Big),\qquad
q(1-b^2)^2\eta_2^q=2\eta_1\eta_2\Big(\frac{\eta_2}{\eta_1}+\gamma\Big).
\end{equation}

\step{2} \emph{Necessary conditions.} Inserting \eqref{eq:pos-eq} in \eqref{eq:eta-eq}, and using $(n-2)q=4$, we get
\begin{equation}\label{eq:ratio-f}
\frac{\eta_1}{\eta_2}=\frac\alpha a-\gamma=f_r(a),\qquad \frac{\eta_2}{\eta_1}=\frac\alpha b-\gamma=f_r(b).
\end{equation}
Hence $f_r(a)>0$, $f_r(b)>0$ and (i) holds. The first equality in \eqref{eq:pos-eq} is
\begin{equation}\label{eq:ratio}
\log\frac ba+2\log\frac{1-b^2}{1-a^2}-q\log\frac{\eta_1}{\eta_2}=0 .
\end{equation}
Since $2\log\frac{\eta_1}{\eta_2}=\log f_r(a)-\log f_r(b)$, this is (ii).

\step{3} \emph{Existence and uniqueness.} Let $a,b$ satisfy \eqref{eq:crit-ab}, with $f_r(a),f_r(b)>0$, and let $k=f_r(a)$. By Step 2, at a critical point $\eta_1=k\eta_2$, and then the second equation in \eqref{eq:eta-eq} gives
\[
\eta_2^{2-q}=\frac{q(1-b^2)^2}{2(1+\gamma k)},\qquad \eta_1=k\eta_2 .
\]
So there is at most one critical point. Conversely, let $\eta_1,\eta_2$ be defined by these formulas. Then the second equation in \eqref{eq:eta-eq} holds. Since $\frac1k=f_r(b)=\frac\alpha b-\gamma$, its right-hand side is $2\eta_1\eta_2\frac\alpha b$, and this gives the equation for $b$ in \eqref{eq:pos-eq}. By (i), (ii) is equivalent to \eqref{eq:ratio} with $\frac{\eta_1}{\eta_2}=k$, that is, to the first equality in \eqref{eq:pos-eq}. Hence \eqref{eq:pos-eq} holds and, since $k=\frac\alpha a-\gamma$, also the first equation in \eqref{eq:eta-eq} holds.
\end{proof}

\begin{lemma}[The solutions of the first equation]\label{lem:solve-i}
Let $r\in(0,1)$. Among the pairs $0<a\le b<1$ with $\frac{a+b}{1+ab}=\lambda_r$, the equation $f_r(a)f_r(b)=1$ has
\begin{enumerate}[label=(\roman*)]
\item no solution if $r<r_n$;
\item only the solution $a=b=r_n$ if $r=r_n$;
\item exactly one solution $(a(r),b(r))$ if $r>r_n$, and $a(r)<r<b(r)$. It depends analytically on $r$, and $a(r),b(r)\to r_n$ as $r\downarrow r_n$.
\end{enumerate}
\end{lemma}

\begin{proof}
We write $\lambda=\lambda_r$. The condition $\frac{a+b}{1+ab}=\lambda$ is
\[
b=M_r(a):=\frac{\lambda-a}{1-\lambda a},\qquad 0<a<\lambda .
\]
The function $M_r$ is a strictly decreasing map of $(0,\lambda)$ onto itself, and $M_r(r)=r$. Thus the pairs with $a\le b$ correspond to $0<a\le r$, and $a<r<b$ if $a\neq b$.

The function $f_r$ is strictly decreasing, because $\alpha_r>0$, and by \eqref{eq:gamma-alpha}
\begin{equation}\label{eq:solve-i-positivity}
f_r(\lambda)=\Big(\frac{\sqrt{1-\lambda^2}}{\lambda}\Big)^{n}>0.
\end{equation}
Since $a,b<\lambda$, $f_r(a)$ and $f_r(b)$ are positive. The condition on $a,b$ can be written as
\begin{equation}\label{eq:sumprod}
\frac1{ab}=\frac1\lambda\Big(\frac1a+\frac1b\Big)-1,
\end{equation}
and by this identity
\begin{equation}\label{eq:solve-i-product}
f_r(a)f_r(b)-1=\alpha_rf_r(\lambda)\Big(\frac1a+\frac1b\Big)-(1+\alpha_r^2-\gamma_r^2).
\end{equation}
The coefficient of $\frac1a+\frac1b$ is positive, and
\begin{equation}\label{eq:solve-i-monotonicity}
\frac{d}{da}\Big(\frac1a+\frac1{M_r(a)}\Big)=-\frac1{a^2}+\frac{1-\lambda^2}{(\lambda-a)^2}<0\qquad\text{for }0<a<r,
\end{equation}
because this inequality is $a\sqrt{1-\lambda^2}<\lambda-a$, that is, $a<\frac\lambda{1+\sqrt{1-\lambda^2}}=r$. Hence $f_r(a)f_r(M_r(a))-1$ is strictly decreasing in $(0,r]$. It tends to $+\infty$ as $a\to0$, and its value at $a=r$ is $f_r(r)^2-1$. By \eqref{eq:gamma-alpha} and \eqref{eq:Pn},
\begin{equation}\label{eq:solve-i-endpoint}
f_r(r)-1=\frac{(1-r^2)^{n-1}}{2^{n-1}r^n}\big(1-P_n(r)\big).
\end{equation}
Since $f_r(r)>0$ and $P_n$ is increasing, the value at $a=r$ is positive for $r<r_n$, zero for $r=r_n$ and negative for $r>r_n$. This proves the number of solutions in the three cases.

Let $r>r_n$. By \eqref{eq:solve-i-product} and \eqref{eq:sumprod}, $\frac1a$ and $\frac1b$ are the roots of
\begin{equation}\label{eq:quadratic}
Z^2-S_rZ+\frac{S_r}{\lambda_r}-1=0,\qquad S_r=\frac{1+\alpha_r^2-\gamma_r^2}{\alpha_rf_r(\lambda_r)} .
\end{equation}
They are distinct, hence they depend analytically on $r$. At $r=r_n$ the two roots are both equal to $\frac1{r_n}$, and the last claim follows by continuity.
\end{proof}

\begin{lemma}\label{lem:bifurcation}
The limit \eqref{eq:bif-limit} holds.
\end{lemma}

\begin{proof}
Let $r>r_n$. By the mean value theorem,
\[
\frac{J_n(r)}{b(r)-a(r)}=\Psi_r'(x_r)\qquad\text{for some }x_r\in(a(r),b(r)),\qquad\text{with}\quad
\Psi_r'(x)=\frac1x-\frac{4x}{1-x^2}-\frac q2\,\frac{\alpha_r}{x^2f_r(x)} .
\]
By Lemma~\ref{lem:solve-i}(iii), $x_r\to r_n$ as $r\downarrow r_n$. By \eqref{eq:solve-i-endpoint}, $f_{r_n}(r_n)=1$. Hence $\Psi_r'(x)$ is continuous in $(r,x)$ near $(r_n,r_n)$, and the limit is $\Psi_{r_n}'(r_n)$. Moreover $f_{r_n}(r_n)=1$ gives $\alpha_{r_n}=r_n(1+\gamma_{r_n})$. By \eqref{eq:gammar} and \eqref{eq:Dnrn},
\[
2r_n(1-r_n^2)\Psi_{r_n}'(r_n)=2(1-r_n^2)-8r_n^2-q(1-r_n^2)\,\frac{h(r_n)+g(-r_n,r_n)}{h(r_n)}=-D_n(r_n).\qedhere
\]
\end{proof}

\begin{proof}[Proof of Theorem~\ref{thm:reduction}]
The first claim is Lemma~\ref{lem:solve-i}(iii), and the second expression in \eqref{eq:Hn} follows from $f_r(b)=f_r(a)^{-1}$. By Lemma~\ref{lem:balance} every critical point has $(s,t)=(-a,b)$ with $a,b\in(0,1)$. The conditions in Lemma~\ref{lem:crit-eq} are symmetric in $a$ and $b$, so that the critical points with $a>b$ are obtained from those with $a<b$ by means of $R$. If $a=b$, then $r=a$ and, by Lemma~\ref{lem:solve-i}, $r=r_n$: this is $z_n$. If $a<b$, by Lemma~\ref{lem:solve-i} $r>r_n$ and $(a,b)=(a(r),b(r))$, and (ii) is $J_n(r)=0$. The last claim is Lemma~\ref{lem:bifurcation}.
\end{proof}

Now we show that the critical points which correspond to the zeros of $J_n$ with $J_n'\ne0$ are nondegenerate.

\begin{lemma}[Nondegeneracy]\label{lem:transversal}
Let $r^*\in(r_n,1)$ satisfy $J_n(r^*)=0$, and let $z^*$ be either of the two corresponding critical points of $F$. If $J_n'(r^*)\ne0$, then $z^*$ is nondegenerate.
\end{lemma}

\begin{proof}
Since $F\circ R=F$, we may assume that $(s,t)=(-a(r^*),b(r^*))$ at $z^*$. We use the variables $(\eta_1,\eta_2,s,t)$. Let $v$ be in the kernel of $D^2F(z^*)$, and let $z(\sigma)=z^*+\sigma v$. Then
\[
\nabla F(z(\sigma))=O(\sigma^2)\qquad\text{as }\sigma\to0 .
\]
We prove that $v=0$. Along $z(\sigma)$ we write $a=-s$, $b=t$, $k=\frac{\eta_1}{\eta_2}$, and we define $r$ by \eqref{eq:lambdar}. All these quantities are smooth functions of $\sigma$.

\step{1} \emph{The equations up to $O(\sigma^2)$.} The equations \eqref{eq:pos-eq} and \eqref{eq:eta-eq} hold up to terms $O(\sigma^2)$. As in Step 2 of the proof of Lemma~\ref{lem:crit-eq} we obtain
\begin{gather}
b(1-b^2)^2\eta_2^q=\frac{n-2}2\,\alpha_r\,\eta_1\eta_2+O(\sigma^2),\qquad k=f_r(a)+O(\sigma^2),\label{eq:pos-sigma}\\
f_r(a)f_r(b)=1+O(\sigma^2),\qquad \Psi_r(b)-\Psi_r(a)=O(\sigma^2).\label{eq:two-sigma}
\end{gather}

\step{2} \emph{The points do not change at first order.} If $r$ is fixed and $b=M_r(a)$, by \eqref{eq:solve-i-product} and \eqref{eq:solve-i-monotonicity} the derivative of $f_r(a)f_r(b)$ with respect to $a$ is negative for $0<a<r$. Since $f_r(a(r))f_r(b(r))=1$, the first equation in \eqref{eq:two-sigma} gives
\[
a=a(r)+O(\sigma^2),\qquad b=b(r)+O(\sigma^2).
\]
By the second equation in \eqref{eq:two-sigma}, $J_n(r)=\Psi_r(b(r))-\Psi_r(a(r))=O(\sigma^2)$. Since $J_n(r^*)=0$ and $J_n'(r^*)\ne0$, we get $r=r^*+O(\sigma^2)$, and then $a=a(r^*)+O(\sigma^2)$ and $b=b(r^*)+O(\sigma^2)$.

\step{3} \emph{Also $\eta_1$ and $\eta_2$ do not change at first order.} By \eqref{eq:pos-sigma}, $k$ is constant up to $O(\sigma^2)$. Dividing the first equation in \eqref{eq:pos-sigma} by $\eta_1\eta_2=k\eta_2^2$ we get
\[
\eta_2^{q-2}\,\frac{b(1-b^2)^2}k=\frac{n-2}2\,\alpha_r+O(\sigma^2).
\]
Since $q\ne2$, also $\eta_2$ is constant up to $O(\sigma^2)$, and so is $\eta_1=k\eta_2$. Hence $z(\sigma)=z^*+O(\sigma^2)$, that is, $v=0$.
\end{proof}

\subsubsection{The zeros of $J_n$}\label{subsec:analytic-crossings}
By Theorem~\ref{thm:reduction} it remains to count the zeros of $J_n$ in $(r_n,1)$. We show that $J_n$ can cross zero only from negative to positive values and that every zero is simple. This gives uniqueness whenever a zero exists, as well as the nondegeneracy of the corresponding critical points by Lemma~\ref{lem:transversal}.

Let
\begin{equation}\label{eq:chi}
\chi=\chi(r)=\frac{1-r^2}{1+r^2}=\sqrt{1-\lambda_r^2}\in(0,1).
\end{equation}
The function $r\mapsto\chi(r)$ is decreasing, with $\chi'<0$, and $r\to1$ corresponds to $\chi\to0$.

\begin{proposition}\label{prop:analytic-crossings}
If $r\in(r_n,1)$ and $J_n(r)=0$, then $J_n'(r)>0$.
\end{proposition}

\begin{proof}
We write $\lambda=\lambda_r$, $a=a(r)$ and $b=b(r)$. By Lemma~\ref{lem:facts}(i) and \eqref{eq:theta}, $\lambda=B(r)>B(\theta)=\frac1{\sqrt2}$.

\step{1} \emph{A formula for $J_n$.} By \eqref{eq:gamma-alpha},
\begin{equation}\label{eq:agchi}
\begin{gathered}
\alpha_r=\chi^{n-2}\lambda^{-(n-1)}(1-\lambda^{n}),\qquad \gamma_r=\chi^{n-2}(\lambda^{-(n-2)}-1),\\
\alpha_r-\lambda\gamma_r=\chi^{n}\lambda^{-(n-1)},\qquad \lambda\alpha_r-\gamma_r=\chi^{n}.
\end{gathered}
\end{equation}
Multiplying $f_r(a)f_r(b)=1$ by $ab$ and using $a+b=\lambda(1+ab)$, we get
\[
\alpha_r^2-\lambda\alpha_r\gamma_r(1+ab)+\gamma_r^2ab=ab,
\qquad\text{that is,}\qquad
ab=\frac{\alpha_r(\alpha_r-\lambda\gamma_r)}{1+\gamma_r(\lambda\alpha_r-\gamma_r)} ,
\]
and by \eqref{eq:agchi}
\begin{equation}\label{eq:crossing-v}
ab=\frac{(1-\lambda^{n})\big(\frac\chi\lambda\big)^{2(n-1)}}{1+(\lambda^{-(n-2)}-1)\chi^{2(n-1)}} .
\end{equation}
Since $1-\lambda r=\chi$ and $0<a<r<b$, we can define
\begin{equation}\label{zetabeta}
\zeta=\log\frac{1-\lambda a}{\chi}\in\Big(0,\log\frac1\chi\Big),\qquad \beta=\frac1{2\zeta}\log\frac ba>0 .
\end{equation}
Since $a+b=\lambda(1+ab)$, we have $(1-\lambda a)(1-\lambda b)=1-\lambda^2=\chi^2$. Hence
\begin{equation}\label{uffa}
1-\lambda a=\chi e^\zeta,\qquad 1-\lambda b=\chi e^{-\zeta},
\end{equation}
and, since $\lambda^2=1-\chi^2$,
\[
\frac{1-b^2}{1-a^2}=\frac{\lambda^2-(1-\chi e^{-\zeta})^2}{\lambda^2-(1-\chi e^{\zeta})^2}=\frac{2\chi e^{-\zeta}(1-\chi\cosh\zeta)}{2\chi e^{\zeta}(1-\chi\cosh\zeta)}=e^{-2\zeta},
\]
where $1-\chi\cosh\zeta>1-\chi e^\zeta=\lambda a>0$. Solving $e^{2\beta\zeta}=\frac ba=\frac{1-\chi e^{-\zeta}}{1-\chi e^\zeta}$ for $\chi$, we find
\begin{equation}\label{eq:crossing-coordinates}
\chi=\frac{\sinh(\beta\zeta)}{\sinh((\beta+1)\zeta)}.
\end{equation}
Moreover, by \eqref{uffa},
\begin{equation}\label{eq:crossing-coordinates1}
ab=\frac{(1-\chi e^\zeta)(1-\chi e^{-\zeta})}{\lambda^2}=\frac{1+\chi^2-2\chi\cosh\zeta}{1-\chi^2}=\frac{\sinh\zeta}{\sinh((2\beta+1)\zeta)},
\end{equation}
where in the last equality we inserted \eqref{eq:crossing-coordinates} and we used the identities
\begin{gather*}
\sinh^2((\beta+1)\zeta)-\sinh^2(\beta\zeta)=\sinh\zeta\,\sinh((2\beta+1)\zeta),\\
\sinh^2((\beta+1)\zeta)+\sinh^2(\beta\zeta)-2\sinh(\beta\zeta)\sinh((\beta+1)\zeta)\cosh\zeta=\sinh^2\zeta .
\end{gather*}
Finally, let
\[
W=\log\frac{\alpha_r-\gamma_ra}{\alpha_r-\gamma_rb}.
\]
Since $f_r(b)=f_r(a)^{-1}$, we have $f_r(a)^2=\frac{f_r(a)}{f_r(b)}=\frac ba\,e^W$, that is, $\log f_r(a)=\beta\zeta+\frac12W$. Inserting these formulas in \eqref{eq:Hn} we get
\begin{equation}\label{eq:crossing-K}
J_n=(2-q)\beta\zeta-4\zeta-\frac q2W .
\end{equation}
By \eqref{eq:agchi}, $0<\frac{\gamma_r}{\alpha_r}<\lambda$. The function $c\mapsto\frac{1-ca}{1-cb}$ is increasing on $[0,\lambda]$, with value $1$ at $c=0$ and $\frac{1-\lambda a}{1-\lambda b}=e^{2\zeta}$ at $c=\lambda$. Hence $0<W<2\zeta$. At a zero of $J_n$ we have $(2-q)\beta=4+\frac q2\frac W\zeta\in(4,4+q)$ and, since $n\ge6$,
\begin{equation}\label{eq:crossing-p-range}
2<\beta<\frac{4+q}{2-q}=\frac{2(n-1)}{n-4}\le n-1.
\end{equation}

\step{2} \emph{Along the branch $r\mapsto(a(r),b(r))$, $\beta$ is a decreasing function of $\chi$ when $1\le\beta\le n-1$.} By \eqref{eq:crossing-v}, since $\chi^2=1-\lambda^2$, we have $\frac{ab}{\chi^{2n}}=R_n(\lambda)$, where
\[
R_n(\lambda)=\frac{1-\lambda^{n}}{1-\lambda^2}\,\lambda^{-2(n-1)}\Big[1+(\lambda^{-(n-2)}-1)(1-\lambda^2)^{n-1}\Big]^{-1}.
\]

\emph{The function $R_n$ is strictly decreasing on $[\frac1{\sqrt2},1)$.} We have
\[
\lambda\frac{d}{d\lambda}\log R_n
=\lambda\frac{d}{d\lambda}\log\frac{1-\lambda^{n}}{1-\lambda^2}-2(n-1)
-\frac{\lambda\frac{d}{d\lambda}\big[(\lambda^{-(n-2)}-1)(1-\lambda^2)^{n-1}\big]}{1+(\lambda^{-(n-2)}-1)(1-\lambda^2)^{n-1}} .
\]
For the first term, with $y=-\log\lambda>0$ we have
$\frac{1-\lambda^{n}}{1-\lambda^2}=e^{-\frac{n-2}2y}\,\frac{\sinh(\frac{n}2y)}{\sinh y}$ and $\lambda\frac{d}{d\lambda}=-\frac{d}{dy}$; hence
\[
\lambda\frac{d}{d\lambda}\log\frac{1-\lambda^{n}}{1-\lambda^2}
=\frac{n-2}2-\frac{n}{2}\coth\Big(\frac{n}{2}y\Big)+\coth y\le\frac{n-2}2,
\]
because $x\mapsto x\coth x$ is increasing for $x>0$. For the last term,
\[
\lambda\frac{d}{d\lambda}\big[(\lambda^{-(n-2)}-1)(1-\lambda^2)^{n-1}\big]
=-(1-\lambda^2)^{n-2}\Big[(n-2)\lambda^{-(n-2)}(1-\lambda^2)+2(n-1)(\lambda^{-(n-2)}-1)\lambda^2\Big],
\]
whose absolute value is at most
$(1-\lambda^2)^{n-2}\lambda^{-(n-2)}\big[(n-2)(1-\lambda^2)+2(n-1)\lambda^2\big]\le2(n-1)\big(\frac{1-\lambda^2}{\lambda}\big)^{n-2}$.
The function $\lambda\mapsto\frac{1-\lambda^2}\lambda$ is decreasing and equals $\frac1{\sqrt2}$ at $\lambda=\frac1{\sqrt2}$, and the denominator of the last term is at least $1$. Therefore, on $[\frac1{\sqrt2},1)$,
\[
\lambda\frac{d}{d\lambda}\log R_n\le\frac{n-2}2-2(n-1)+2(n-1)\,2^{-\frac{n-2}2}<0
\]
for $n\ge6$, since $2(n-1)2^{-\frac{n-2}2}\le\frac52$.

\emph{The function $\frac{ab}{\chi^{2n}}$ in the variables $(\beta,\zeta)$.} For a fixed $\zeta>0$ let $\kappa(x)=x\coth(x\zeta)$ for $x>0$. Its derivative $\kappa'$ is strictly increasing and concave, with $\kappa'(0^+)=0$. Indeed, with $y=x\zeta$,
\[
\kappa''(x)=2\zeta\,\frac{y\coth y-1}{\sinh^2y}>0,
\]
and the sign of $\kappa'''(x)$ is that of $3\sinh(2y)-2y(\cosh(2y)+2)$, which is negative by the Taylor series. In particular $\kappa$ is increasing. By \eqref{eq:crossing-coordinates},
\begin{equation}\label{eq:dchi}
\partial_\zeta\log\chi=\kappa(\beta)-\kappa(\beta+1)<0,\qquad \partial_\beta\log\chi=\zeta\big[\coth(\beta\zeta)-\coth((\beta+1)\zeta)\big]>0 .
\end{equation}
By \eqref{eq:crossing-coordinates1}, at fixed $\beta$,
\[
\partial_\zeta\log\frac{ab}{\chi^{2n}}=\kappa(1)-\kappa(2\beta+1)+2n[\kappa(\beta+1)-\kappa(\beta)] .
\]
By Jensen's inequality for the concave function $\kappa'$, by $\kappa'(0^+)=0$ and since $\kappa'$ is increasing,
\[
\kappa(2\beta+1)-\kappa(1)\le2\beta\,\kappa'(\beta+1)\le2(\beta+1)\kappa'(\beta)<2(\beta+1)[\kappa(\beta+1)-\kappa(\beta)].
\]
Thus $\partial_\zeta\log\frac{ab}{\chi^{2n}}>0$ if $1\le\beta\le n-1$.

\emph{Conclusion of Step 2.} By \eqref{eq:dchi} we can use $(\beta,\chi)$ as local coordinates in place of $(\beta,\zeta)$: at fixed $\beta$, $\zeta$ decreases with $\chi$, and at fixed $\chi$, $\zeta$ increases with $\beta$. Let
\[
\mathcal B(\beta,\chi)=\log\frac{ab}{\chi^{2n}}-\log R_n\big(\sqrt{1-\chi^2}\big),
\]
with $ab$ given by \eqref{eq:crossing-coordinates1}. If $1\le\beta\le n-1$, both terms are decreasing functions of $\chi$ at fixed $\beta$, hence $\partial_\chi\mathcal B<0$. At fixed $\chi$, $ab$ decreases with $\zeta$ by the second expression in \eqref{eq:crossing-coordinates1}, hence $\partial_\beta\mathcal B<0$. Along the branch $\mathcal B=0$, so that
\begin{equation}\label{eq:crossing-pder}
\frac{d\beta}{d\chi}=-\frac{\partial_\chi\mathcal B}{\partial_\beta\mathcal B}<0
\qquad\text{when }1\le\beta\le n-1 .
\end{equation}

\step{3} \emph{The partial derivatives of $J_n/\zeta$.} We regard the right-hand side of \eqref{eq:crossing-K} divided by $\zeta$ as a function of the two independent variables $(\beta,\chi)$, with $\zeta$ determined by \eqref{eq:crossing-coordinates}. This function agrees with $J_n/\zeta$ along the branch. We show that for $\beta\ge1$ it decreases with $\chi$ and increases with $\beta$.
Let $s_0=\log\frac{\lambda^{-(n-2)}-1}\chi$ and $\varphi(x)=\frac{e^x}{1+e^x}$. By \eqref{uffa} and \eqref{eq:agchi}, $\alpha_r-\gamma_ra=\frac1\lambda\big(\chi^{n}+\gamma_r\chi e^\zeta\big)$ and $\frac{\gamma_r}{\chi^{n-1}}=e^{s_0}$, and similarly for $b$. Hence
\begin{equation}\label{eq:crossing-logistic}
W=\log\frac{1+e^{s_0+\zeta}}{1+e^{s_0-\zeta}},\qquad
\frac W\zeta=\int_{-1}^1\varphi(s_0+u\zeta)\,du .
\end{equation}

For both estimates we use the following comparison of weighted means,
\[
\frac{\int_{-1}^1 u\,\varphi'(s_0+u\zeta)\,du}
     {\int_{-1}^1 \varphi'(s_0+u\zeta)\,du}
\le\frac{\int_{-1}^1 u\,e^{u\zeta}\,du}{\int_{-1}^1 e^{u\zeta}\,du}
=\coth\zeta-\frac1\zeta .
\]
Indeed, let $c$ be the mean on the right. Since $\varphi'(s_0+u\zeta)e^{-u\zeta}=e^{s_0}(1+e^{s_0+u\zeta})^{-2}$ decreases with $u$, we have
\[
\int_{-1}^1(u-c)\varphi'(s_0+u\zeta)\,du
\le\varphi'(s_0+c\zeta)e^{-c\zeta}\int_{-1}^1(u-c)e^{u\zeta}\,du=0 .
\]

\emph{Variation of $\chi$ at fixed $\beta\ge1$.} The function
\[
\frac{e^{s_0}}\chi=\frac{(1-\chi^2)^{-\frac{n-2}2}-1}{\chi^2}
\]
is increasing in $\chi$, since it is the slope of a secant of the convex function $x\mapsto(1-x)^{-(n-2)/2}$ between $0$ and $\chi^2$. Hence $ds_0/d\log\chi\ge1$. Extending $\kappa$ continuously by $\kappa(0)=1/\zeta$, we obtain from \eqref{eq:dchi} and the strict convexity of $\kappa$ that
\[
\frac{ds_0}{d\zeta}\le\kappa(\beta)-\kappa(\beta+1)
<\kappa(0)-\kappa(1)=\frac1\zeta-\coth\zeta .
\]
Differentiating \eqref{eq:crossing-logistic} and using the comparison of the two means gives
\[
\left.\frac{\partial}{\partial\zeta}\frac W\zeta\right|_\beta
=\int_{-1}^1\varphi'(s_0+u\zeta)\left(\frac{ds_0}{d\zeta}+u\right)\,du<0 .
\]
By \eqref{eq:crossing-K}, $J_n/\zeta$ increases with $\zeta$ at fixed $\beta$. Since $\partial_\zeta\chi<0$ by \eqref{eq:dchi}, we obtain $\partial_\chi(J_n/\zeta)<0$.

\emph{Variation of $\beta$ at fixed $\chi$.} Now $s_0$ is fixed. The same comparison of means and $0<\varphi'\le1/4$ give
\[
\left.\frac{\partial}{\partial\zeta}\frac W\zeta\right|_\chi
=\int_{-1}^1 u\,\varphi'(s_0+u\zeta)\,du
\le\frac12\left(\coth\zeta-\frac1\zeta\right).
\]
On the other hand, by \eqref{uffa},
\[
\beta=\frac1{2\zeta}\log\frac{1-\chi e^{-\zeta}}{1-\chi e^\zeta}
=\sum_{j\ge1}\chi^j\,\frac{\sinh(j\zeta)}{j\zeta}.
\]
The series can be differentiated term by term for $0<\zeta<\log(1/\chi)$. Since $x\mapsto x\coth x$ is increasing on $(0,\infty)$, for every $j\ge1$ we have
\[
\frac{d}{d\zeta}\log\frac{\sinh(j\zeta)}{j\zeta}
=j\coth(j\zeta)-\frac1\zeta
\ge\coth\zeta-\frac1\zeta>0 .
\]
Multiplying by the corresponding term of the series and summing yields
\[
\left.\frac{\partial\beta}{\partial\zeta}\right|_\chi
\ge\beta\left(\coth\zeta-\frac1\zeta\right).
\]
Combining the two estimates in \eqref{eq:crossing-K}, we find
\[
\left.\frac{\partial}{\partial\zeta}\frac{J_n}{\zeta}\right|_\chi
\ge\left((2-q)\beta-\frac q4\right)\left(\coth\zeta-\frac1\zeta\right)>0
\]
because $\beta\ge1$ and $0<q\le1$. As $\beta$ increases with $\zeta$ at fixed $\chi$, this proves $\partial_\beta(J_n/\zeta)>0$.

\step{4} \emph{Conclusion.} At any zero of $J_n$ we have $2<\beta<n-1$ by \eqref{eq:crossing-p-range}. Thus \eqref{eq:crossing-pder} and Step~3 give, along the branch,
\[
\frac{d}{d\chi}\left(\frac{J_n}{\zeta}\right)
=\partial_\chi\left(\frac{J_n}{\zeta}\right)
+\partial_\beta\left(\frac{J_n}{\zeta}\right)\frac{d\beta}{d\chi}<0 .
\]
At the zero, $J_n'(r)=\zeta\,\chi'(r)\,\frac{d}{d\chi}(J_n/\zeta)>0$ since $\zeta>0$ and $\chi'(r)<0$.
\end{proof}

\subsubsection{Proof of Theorem~\ref{thm:classification}}
Now we put together the results of this appendix.

\step{1} \emph{The symmetric critical point.} By Proposition~\ref{prop:sym}, $z_n$ is the unique symmetric critical point. By Propositions~\ref{prop:anti} and \ref{prop:sign} it is nondegenerate, with Morse index one if $6\le n\le25$, and it is a strict local minimum if $n\ge26$. The limit of $r_n$ is in Remark~\ref{rem:asym}.

\step{2} \emph{The zeros of $J_n$.} By Proposition~\ref{prop:analytic-crossings}, every zero of $J_n$ is isolated, with $J_n$ negative immediately to its left and positive immediately to its right. Thus there is at most one zero in $(r_n,1)$. Indeed, if there were two, the compact interval between them would contain only finitely many zeros, and the signs between any two consecutive zeros would be incompatible.

\step{3} \emph{Proof of (a) and (b).} By Proposition~\ref{prop:min}, $F$ has a global minimizer in $\D$. If $n\ge26$, then $J_n$ is positive near $r_n$ by \eqref{eq:bif-limit} and Proposition~\ref{prop:sign}. It cannot have a zero, since it would have to be negative immediately to the left of its only zero. By Theorem~\ref{thm:reduction}, $z_n$ is therefore the only critical point of $F$ and hence its unique global minimizer.

If $6\le n\le25$, the symmetric critical point $z_n$ is a saddle. A global minimizer must therefore be non-symmetric, so Theorem~\ref{thm:reduction} gives at least one zero of $J_n$. By Step~2 there is exactly one. It gives two critical points $z$ and $Rz$, both nondegenerate by Proposition~\ref{prop:analytic-crossings} and Lemma~\ref{lem:transversal}. Since one is a global minimizer and $F(z)=F(Rz)$, both are global minimizers. \qed

\smallskip
\noindent\emph{Proof of Proposition~\ref{prop:Fball}.} (a) By Lemma~\ref{lem:Pn} and \eqref{eq:Bnprime}, $B_n'<0$ in $(0,r_n)$ and $B_n'>0$ in $(r_n,1)$, so that $r_n$ is the strict global minimum point of $B_n$. The formula for $d_n$ is \eqref{eq:dn}. By \eqref{eq:Fsym}, $d_n$ is the minimum point of $d\mapsto F(d,d,-r_n,r_n)=2\big(B_n(r_n)d^2-d^q\big)$. The change of variable $d=B^{-\frac1{2-q}}e$ gives $\min_{d>0}(Bd^2-d^q)=-\mathfrak m\,B^{-\frac q{2-q}}$ for $B>0$, and the formula for $F(z_n)$ follows. (b) is contained in Proposition~\ref{prop:sym}, (c) is Proposition~\ref{prop:min}, and (d) is Lemma~\ref{lem:balance}. \qed

\section{Estimates for two-peak solutions}\label{sec:estimates}
In this appendix we prove the estimates in Proposition~\ref{prop:reduction}, Lemma~\ref{lem:LUreduced} and Proposition~\ref{prop:LUexp}. We use the notation of Section~\ref{sec:two}, and we fix $z=(d^0_1,d^0_2,\xi^0_1,\xi^0_2)\in\widetilde\D$, $\rho$ and $\mathcal K$ as in Section~\ref{sec:pohmap}. This is not restrictive, because every compact subset of $\widetilde\D$ is covered by finitely many of these neighbourhoods $\mathcal K$, and the uniqueness in Proposition~\ref{prop:reduction} concerns each $\varpi$ separately. For estimates involving two parameters we may work on the closed convex hull of $\mathcal K$, since the restrictions on the centres and the positive lower bounds on the $d_i$ are preserved. The constants are independent of $\varepsilon$ and of $\varpi\in\mathcal K$.

\subsection{Error estimates}
Since $\alpha_n\delta_i^{\frac{n-2}2}=c_0s_\varepsilon d_i$, \eqref{eq:PU} gives
\begin{equation}\label{eq:LUfarV}
V_\varpi=c_0s_\varepsilon\Gamma_\varpi+O\big(\delta^{\frac{n+2}2}\big)\qquad\text{in }C^1\big(\overline\Omega\setminus(B_{\rho/4}(\xi_1^0)\cup B_{\rho/4}(\xi_2^0))\big),
\end{equation}
where $\Gamma_\varpi$ is the function in \eqref{eq:LUW}, and the remainder has the same bound for its derivatives with respect to $\varpi$. We also use the elementary bounds
\begin{equation}\label{eq:LUdU}
|\partial_{d_i}U_i|\le CU_i,\qquad |\partial_{\xi_i}U_i|\le\frac{CU_i}{\delta+|x-\xi_i|}.
\end{equation}
Let $f(u)=|u|^{2^*-2}u$. Note that $\varepsilon=\delta^{n-4}$, $\vartheta_\varepsilon\ge Cs_\varepsilon\delta^2$ and $\varepsilon+\delta^2\le C\varsigma_\varepsilon$. Since $n\ge6$, we have $2^*\le3$. We write $t'=\frac{2n}{n+2}$ for the exponent dual to $2^*$, and $r_i=|x-\xi_i|$. All the norms below are computed with the following elementary rule: if $\beta,\gamma\in\R$ and $\beta>0$, then
\begin{equation}\label{eq:LUrule}
\Big|\delta^\gamma\Big(\frac\delta{\delta+r_i}\Big)^\beta\Big|_{L^{a}(\Omega)}\le C\begin{cases}\delta^{\gamma+\frac na}&\text{if }\beta a>n,\\ \delta^{\gamma+\frac na}|\log\delta|^{\frac1a}&\text{if }\beta a=n,\\ \delta^{\gamma+\beta}&\text{if }\beta a<n.\end{cases}
\end{equation}
Since $U_i\le C\delta^{-\frac{n-2}2}\big(\frac\delta{\delta+r_i}\big)^{n-2}$, we have $U_i^{2^*-2}\le C\delta^{-2}\big(\frac\delta{\delta+r_i}\big)^4$ and, by \eqref{eq:LUdU}, $|\partial_\varpi U_i|\le C\delta^{-\frac{n-2}2-1}\big(\frac\delta{\delta+r_i}\big)^{n-1}$. With $a=t'$ and $\frac n{t'}=\frac{n+2}2$, \eqref{eq:LUrule} gives
\begin{equation}\label{eq:LUnorms}
|U_i|_{t'}+|U_i^{2^*-2}|_{t'}\le C\delta^2,\qquad |\partial_\varpi U_i|_{t'}\le C\delta\qquad(n\ge7),
\end{equation}
and the same with an extra factor $|\log\delta|^{\frac23}$ in the first estimate if $n=6$.

Let $R_\varpi=f(V_\varpi)+\varepsilon V_\varpi+\Delta V_\varpi=f(V_\varpi)-U_1^{2^*-1}+U_2^{2^*-1}+\varepsilon V_\varpi$, so that $J_\varepsilon'(V_\varpi)[\psi]=-\int R_\varpi\psi$.

\begin{lemma}\label{lem:LUerror}
For $\varpi\in\mathcal K$
\[
|R_\varpi|_{\frac{2n}{n+2}}\le C\vartheta_\varepsilon,\qquad |\partial_\varpi R_\varpi|_{\frac{2n}{n+2}}\le C\frac{\vartheta_\varepsilon}\delta .
\]
Moreover $|R_\varpi|+|\partial_\varpi R_\varpi|\le C(s_\varepsilon^{2^*-1}+\varepsilon s_\varepsilon)$ outside $B_{\rho/4}(\xi_1^0)\cup B_{\rho/4}(\xi_2^0)$.
\end{lemma}

\begin{proof}
We split $\Omega$ into $B^1=B_\rho(\xi^0_1)$, $B^2=B_\rho(\xi^0_2)$ and the rest $\Omega_*$. We recall \cite{Rey} that $0\le PU_i\le U_i$, that $U_i-PU_i=\alpha_n\delta_i^{\frac{n-2}2}H(\cdot,\xi_i)+O(\delta^{\frac{n+2}2})$, and that $\partial_\varpi(U_i-PU_i)=O(\delta^{\frac{n-2}2})$ in $\Omega$. Hence in $B^1$
\begin{equation}\label{eq:LUphi1}
V_\varpi=U_1-\phi_1,\qquad \phi_1=(U_1-PU_1)+PU_2,\qquad 0\le\phi_1\le C_*\delta^{\frac{n-2}2},
\end{equation}
while $|V_\varpi|+|U_1|+|U_2|\le C\delta^{\frac{n-2}2}=Cs_\varepsilon$ in $\Omega_*$.

\emph{The norm of $R_\varpi$.} By \eqref{eq:LUnorms}, $\varepsilon|V_\varpi|_{t'}\le C\varepsilon\delta^2=C\delta^{n-2}\le C\vartheta_\varepsilon$ for $n\ge7$, and $\le C\delta^4|\log\delta|^{\frac23}$ for $n=6$. In $B^1$ we use $|f(a-b)-a^{2^*-1}|\le C(a^{2^*-2}b+b^{2^*-1})$ for $a,b\ge0$, so that by \eqref{eq:LUphi1}
\[
\big|f(V_\varpi)-U_1^{2^*-1}+U_2^{2^*-1}\big|\le C\delta^{\frac{n-2}2}U_1^{2^*-2}+C\delta^{\frac{n+2}2}\qquad\text{in }B^1,
\]
and the $L^{t'}(B^1)$ norm is at most $C\delta^{\frac{n-2}2}|U_1^{2^*-2}|_{t'}+C\delta^{\frac{n+2}2}\le C\vartheta_\varepsilon$. The same holds in $B^2$, and in $\Omega_*$ the three functions are $O(s_\varepsilon^{2^*-1})=O(\delta^{\frac{n+2}2})$.

\emph{The derivatives.} Let $\varpi_k$ be a parameter of the first peak, so that $\partial_kV_\varpi=P\partial_kU_1$ and
\[
\partial_kR_\varpi=\big[f'(V_\varpi)-(2^*-1)U_1^{2^*-2}\big]P\partial_kU_1+(2^*-1)U_1^{2^*-2}\big(P\partial_kU_1-\partial_kU_1\big)+\varepsilon P\partial_kU_1 .
\]
The last term has norm at most $C\varepsilon\big(|\partial_kU_1|_{t'}+\delta^{\frac{n-2}2}\big)\le C\varepsilon\delta=C\delta^{n-3}\le C\vartheta_\varepsilon/\delta$, because $n-3\ge\frac n2$ for $n\ge6$. The second term is bounded by $C\delta^{\frac{n-2}2}U_1^{2^*-2}$, with norm $O(\vartheta_\varepsilon)$. For the first term we consider four regions.

(i) In $A^1=\{x\in B^1:\ U_1\ge2C_*\delta^{\frac{n-2}2}\}$ we have $V_\varpi\ge\frac12U_1>0$ by \eqref{eq:LUphi1}, hence, by the mean value theorem and since $2^*\le3$, $|f'(V_\varpi)-(2^*-1)U_1^{2^*-2}|\le CU_1^{2^*-3}\phi_1\le C\delta^{\frac{n-2}2}U_1^{2^*-3}$. Moreover $|P\partial_kU_1|\le|\partial_kU_1|+C\delta^{\frac{n-2}2}\le CU_1/(\delta+r_1)$ in $A^1$. The first term is bounded by $C\delta^{\frac{n-2}2}U_1^{2^*-2}(\delta+r_1)^{-1}\le C\delta^{\frac{n-2}2-3}\big(\frac\delta{\delta+r_1}\big)^5$, whose norm is, by \eqref{eq:LUrule}, $O(\delta^{n-3})$ if $n<8$, $O(\delta^5|\log\delta|^{\frac58})$ if $n=8$ and $O(\delta^{\frac{n+2}2})$ if $n>8$. In all cases it is $O(\vartheta_\varepsilon/\delta)$.

(ii) In $B^1\setminus A^1$ we have $U_1\le2C_*\delta^{\frac{n-2}2}$, that is, $r_1\ge c>0$. There $|V_\varpi|+U_1\le C\delta^{\frac{n-2}2}$ and $|P\partial_kU_1|\le C\delta^{\frac{n-2}2}$, so that the first term is $O(\delta^{\frac{n+2}2})$.

(iii) In $B^2$ we have $|P\partial_kU_1|\le C\delta^{\frac{n-2}2}$, $U_1^{2^*-2}\le C\delta^2$ and $|f'(V_\varpi)|\le C(U_2^{2^*-2}+\delta^2)$. The first term is bounded by $C\delta^{\frac{n-2}2}(U_2^{2^*-2}+\delta^2)$, with norm $O(\vartheta_\varepsilon)$.

(iv) In $\Omega_*$ all the factors are $O(\delta^2)$ or $O(\delta^{\frac{n-2}2})$, and the first term is $O(\delta^{\frac{n+2}2})$.

This proves the estimate of $\partial_\varpi R_\varpi$. The pointwise estimates outside $B_{\rho/4}(\xi^0_1)\cup B_{\rho/4}(\xi^0_2)$ follow in the same way, since there $|V_\varpi|+|\partial_\varpi V_\varpi|\le Cs_\varepsilon$ and $U_i^{2^*-1}+|\partial_\varpi U_i^{2^*-1}|\le Cs_\varepsilon^{2^*-1}$. In region (i) the segment joining $V_\varpi$ to $U_1$ lies in $[U_1/2,U_1]$. This is the only region where we differentiate $f'$, and the estimate retains the factor $U_1^{2^*-3}$.
\end{proof}

\subsection{Estimates for the Lyapunov--Schmidt reduction}\label{sec:proofred}
Let $i^*=(-\Delta)^{-1}:L^{t'}(\Omega)\to H^1_0(\Omega)$ and let $\Pi_\varpi$ be the orthogonal projection onto $E_\varpi$. We put
\[
\mathcal L_\varpi\varphi=\varphi-i^*\big((f'(V_\varpi)+\varepsilon)\varphi\big),
\qquad \widehat Z_{\varpi,j}=\frac{Z_{\varpi,j}}{\|Z_{\varpi,j}\|}.
\]
Recall that the orthogonality conditions defining $E_\varpi$ remove the dilation and translation directions only. The quadratic form of $\mathcal L_\varpi$ still has negative directions associated with the amplitudes of the two bubbles. What we need is the uniform invertibility of the projected operator, as in \cite{MuP}.

\smallskip
\noindent\emph{The linear estimate.} We claim that there is $\kappa_1>0$ such that, for all sufficiently small $\varepsilon$,
\begin{equation}\label{eq:LUinverse}
\|\Pi_\varpi\mathcal L_\varpi\varphi\|\ge\kappa_1\|\varphi\|
\qquad\text{for all }\varphi\in E_\varpi,\quad \varpi\in\mathcal K .
\end{equation}
As in Step~3 of the proof of Theorem~\ref{thm:nodal}, rescaling at the two centres gives $\|Z_{\varpi,j}\|\asymp1$ for the $d_i$ and $\|Z_{\varpi,j}\|\asymp\delta^{-1}$ for the coordinates of $\xi_i$. The Gram matrix of the $\widehat Z_{\varpi,j}$ tends uniformly to the identity, since the two centres stay apart. Differentiating $V_\varpi-i^*(f(V_\varpi)+\varepsilon V_\varpi)=-i^*R_\varpi$ and using Lemma~\ref{lem:LUerror}, we obtain
\[
\mathcal L_\varpi Z_{\varpi,j}=-i^*(\partial_{\varpi_j}R_\varpi),
\qquad \|\mathcal L_\varpi\widehat Z_{\varpi,j}\|\le C\vartheta_\varepsilon/\delta=o(1).
\]

Suppose that \eqref{eq:LUinverse} fails. Along a sequence $\varepsilon\to0$ we can find $\varpi\in\mathcal K$ and $\varphi\in E_\varpi$ with $\|\varphi\|=1$ and $\Pi_\varpi\mathcal L_\varpi\varphi\to0$. By self-adjointness,
\[
\langle\mathcal L_\varpi\varphi,\widehat Z_{\varpi,j}\rangle
=\langle\varphi,\mathcal L_\varpi\widehat Z_{\varpi,j}\rangle=o(1).
\]
The bound on the inverse Gram matrix now gives $\mathcal L_\varpi\varphi\to0$ in $H^1_0(\Omega)$.

For $i=1,2$ extend $\varphi$ by zero and put
\[
w_i(y)=\delta_i^{\frac{n-2}2}\varphi(\xi_i+\delta_i y).
\]
Up to a subsequence, $w_i\rightharpoonup w_i^0$ in $\mathcal D^{1,2}(\R^n)$ and $w_i\to w_i^0$ in $L^2_{\rm loc}(\R^n)$. By \eqref{eq:PU}, $\delta_i^{\frac{n-2}2}V_\varpi(\xi_i+\delta_i y)\to(-1)^{i+1}U(y)$ locally uniformly. Testing $\mathcal L_\varpi\varphi=o(1)$ against $\delta_i^{-\frac{n-2}2}\eta((\cdot-\xi_i)/\delta_i)$, $\eta\in C_c^\infty(\R^n)$, and using $\varepsilon\delta_i^2\to0$, we get
\[
-\Delta w_i^0=(2^*-1)U^{2^*-2}w_i^0\qquad\text{in }\R^n .
\]
The orthogonality conditions pass to the limit by the strong convergence of the rescaled derivatives proved in Step~3 of the proof of Theorem~\ref{thm:nodal}. Thus $w_i^0$ is orthogonal to the dilation and translation derivatives of $U$. The nondegeneracy of $U$ gives $w_i^0=0$. Indeed, testing the limiting equation with $U$ shows that $w_i^0$ is also orthogonal to $U$. We can therefore apply the one-bubble coercivity estimate of Proposition~\ref{prop:onepeak} in the limit to obtain
\[
0=\|\nabla w_i^0\|_{L^2(\R^n)}^2-(2^*-1)\int_{\R^n} U^{2^*-2}(w_i^0)^2
\ge\kappa_0\|\nabla w_i^0\|_{L^2(\R^n)}^2 .
\]
To see this, project $w_i^0$ onto $H^1_0((\Omega-\xi_i)/\delta_i)$ and then onto the rescaling of $E_{\delta_i,\xi_i}$ of Section~\ref{sec:nodal}. The first projection converges strongly to $w_i^0$ by density, and the second changes it by $o(1)$ by the convergence of the rescaled bubble and its derivatives and the Gram matrix argument above. The rescaled $PU_i$ converges strongly to $U$ in $L^{2^*}$, so the potential term converges as well.

Finally, $U^{2^*-2}\in L^{n/2}(\R^n)$. By local $L^2$ convergence on balls and H\"older's inequality on their complements,
\[
\int_\Omega U_i^{2^*-2}\varphi^2
=\int_{\R^n}U^{2^*-2}w_i^2\longrightarrow0 .
\]
Since $|V_\varpi|\le U_1+U_2$, we conclude that
$\langle\mathcal L_\varpi\varphi,\varphi\rangle=1-o(1)$, a contradiction. This proves \eqref{eq:LUinverse}. The operator $\Pi_\varpi\mathcal L_\varpi:E_\varpi\to E_\varpi$ is self-adjoint and has closed range by \eqref{eq:LUinverse}. Its range is dense because its kernel is trivial, hence it is onto.

\begin{proof}[Proof of the estimates in Proposition~\ref{prop:reduction}]
Let
\[
N_\varpi(\varphi)=f(V_\varpi+\varphi)-f(V_\varpi)-f'(V_\varpi)\varphi,
\qquad
T(\varpi,\varphi)=\mathcal L_\varpi\varphi-i^*(N_\varpi(\varphi)+R_\varpi).
\]
Then $J_\varepsilon'(V_\varpi+\varphi)[\psi]=\langle T(\varpi,\varphi),\psi\rangle$, and \eqref{eq:LUaux} is equivalent, for $\varphi\in E_\varpi$, to
\[
\Pi_\varpi\mathcal L_\varpi\varphi=\Pi_\varpi i^*(N_\varpi(\varphi)+R_\varpi).
\]
The H\"older continuity of $f'$ and the Sobolev inequality give
\[
|N_\varpi(\varphi)-N_\varpi(\psi)|_{t'}
\le C(\|\varphi\|+\|\psi\|)^{2^*-2}\|\varphi-\psi\|.
\]
Applying the inverse on $E_\varpi$ and using Lemma~\ref{lem:LUerror}, we obtain a contraction on the ball of radius $C_1\vartheta_\varepsilon$ which maps it into the ball of radius $C_0\vartheta_\varepsilon$, provided $C_0$ is large enough, $C_1\ge C_0$ is fixed and $\varepsilon$ is sufficiently small.

For the $C^1$ dependence we use the equation
\[
\Pi_\varpi T(\varpi,\Pi_\varpi v)+(I-\Pi_\varpi)v=0
\qquad\text{in }H^1_0(\Omega).
\]
Its left-hand side is $C^1$ since $T$ is the gradient of $J_\varepsilon$ at $V_\varpi+\varphi$ and the projections depend smoothly on $\varpi$. At $v=\varphi_\varpi$ its derivative in $v$ is the identity on $E_\varpi^\perp$ and differs from $\Pi_\varpi\mathcal L_\varpi$ on $E_\varpi$ by an operator of norm $O(\|\varphi_\varpi\|^{2^*-2})$. The implicit function theorem applies by \eqref{eq:LUinverse}.

\emph{Proof of \eqref{eq:LUdphi}.} By scaling the second derivatives of the bubbles and using that $P$ is an orthogonal projection, we have $\|\partial_k Z_{\varpi,j}\|\le C\delta^{-1}\|Z_{\varpi,j}\|$, hence $\|\partial_k\widehat Z_{\varpi,j}\|\le C\delta^{-1}$. Write $\varphi=\varphi_\varpi$, $\psi=\partial_k\varphi_\varpi$ and $\psi=\Pi_\varpi\psi+\psi^\perp$. Differentiating $\langle\varphi,\widehat Z_{\varpi,j}\rangle=0$ gives $\langle\psi,\widehat Z_{\varpi,j}\rangle=-\langle\varphi,\partial_k\widehat Z_{\varpi,j}\rangle$, so that $\|\psi^\perp\|\le C\vartheta_\varepsilon/\delta$. Write $T(\varpi,\varphi)=\sum_j\mu_j\widehat Z_{\varpi,j}$. Inverting the Gram matrix gives
\[
|\mu_j|\le C\sum_l|\langle T(\varpi,\varphi),\widehat Z_{\varpi,l}\rangle|
\le C(\|\varphi\|+|R_\varpi|_{t'})\le C\vartheta_\varepsilon .
\]
Differentiating the identity for $T$ with respect to $\varpi_k$ and projecting onto $E_\varpi$, we get
\[
\Pi_\varpi\mathcal L_\varpi(\Pi_\varpi\psi)=\Pi_\varpi i^*\big([f'(V_\varpi+\varphi)-f'(V_\varpi)](\partial_kV_\varpi+\psi)+\partial_kR_\varpi\big)-\Pi_\varpi\mathcal L_\varpi\psi^\perp+\sum_j\mu_j\Pi_\varpi\partial_k\widehat Z_{\varpi,j},
\]
where we used $\partial_k\big[f(V_\varpi+\varphi)-f(V_\varpi)\big]=[f'(V_\varpi+\varphi)-f'(V_\varpi)]\partial_kV_\varpi$ at fixed $\varphi$. Only the first derivative of $f$ appears. The last two terms have norm $O(\vartheta_\varepsilon/\delta)$, and $|\partial_kR_\varpi|_{t'}\le C\vartheta_\varepsilon/\delta$ by Lemma~\ref{lem:LUerror}. Since $f'$ is H\"older continuous with exponent $2^*-2\le1$, $\big|[f'(V_\varpi+\varphi)-f'(V_\varpi)]\psi\big|_{t'}\le C|\varphi|_{2^*}^{2^*-2}\|\psi\|=o(1)\|\psi\|$. It remains to show that
\begin{equation}\label{eq:LUfprime}
\big|[f'(V_\varpi+\varphi)-f'(V_\varpi)]\partial_kV_\varpi\big|_{t'}\le C\frac{\vartheta_\varepsilon}\delta .
\end{equation}
Let $\varpi_k$ be a parameter of the first peak and let $A^1$ be as in the proof of Lemma~\ref{lem:LUerror}. Since $2<2^*\le3$, for all $a,b$
\[
|f'(a+b)-f'(a)|\le C|b|^{2^*-2},\qquad |f'(a+b)-f'(a)|\le C|a|^{2^*-3}|b|\ \text{ if }a\ne0,\ |b|\le\tfrac12|a| .
\]
In the set $A^1\cap\{|\varphi|\le\frac12V_\varpi\}$ the integrand is bounded by $CU_1^{2^*-3}|\varphi|\,U_1(\delta+r_1)^{-1}=CU_1^{2^*-2}(\delta+r_1)^{-1}|\varphi|$, and by the H\"older inequality and \eqref{eq:LUrule} with $a=\frac n2$ its norm is at most $C|\varphi|_{2^*}\big|U_1^{2^*-2}(\delta+r_1)^{-1}\big|_{\frac n2}\le C\vartheta_\varepsilon\delta^{-1}$. In the set $A^1\cap\{|\varphi|>\frac12V_\varpi\}$ we have $U_1\le2V_\varpi<4|\varphi|$, hence $|\partial_kV_\varpi|\le CU_1(\delta+r_1)^{-1}\le C\delta^{-1}|\varphi|$ and the integrand is bounded by $C\delta^{-1}|\varphi|^{2^*-1}$, with norm $O(\delta^{-1}\vartheta_\varepsilon^{2^*-1})$. In $\Omega\setminus A^1$ we have $|\partial_kV_\varpi|\le C\delta^{\frac{n-2}2}$, and the integrand is bounded by $C\delta^{\frac{n-2}2}|\varphi|^{2^*-2}$, with norm at most $C\delta^{\frac{n-2}2}|\varphi|_{2^*}^{2^*-2}\le C\delta^{\frac{n-2}2}\vartheta_\varepsilon^{2^*-2}$, because $(2^*-2)t'<2^*$. Since $\vartheta_\varepsilon\ge\delta^{(n+2)/2}$ and $2^*\le3$, the ratio of this last bound to $\vartheta_\varepsilon/\delta$ is at most $C\delta^{n/2}\vartheta_\varepsilon^{2^*-3}\le C\delta^{(n+6)/(n-2)}$. This proves \eqref{eq:LUfprime}. Near the nodal set of $V_\varpi$ we have used only the H\"older continuity of $f'$.

By \eqref{eq:LUinverse}, $\|\Pi_\varpi\psi\|\le C\vartheta_\varepsilon/\delta+o(1)\|\psi\|$, and with the bound on $\psi^\perp$ we obtain \eqref{eq:LUdphi}.
\end{proof}

\subsection{Characterization of two-peak solutions}\label{sec:proofreduced}
\begin{proof}[Proof of Lemma~\ref{lem:LUreduced}]
Let $\varpi'_k=(d'_k,\xi'_k)\to z$ be as in Definition~\ref{def:LU}, so that $\|u_k-V_{\varpi'_k}\|\to0$, and put $\delta_k=\varepsilon_k^{1/(n-4)}$. We minimize
\[
\|u_k-V_\varpi\|,\qquad
|d-d'_k|\le\eta,\qquad |\xi_i-\xi'_{i,k}|\le\eta\delta_k,\quad i=1,2 .
\]
For $\eta>0$ small and $k$ large this compact set lies in $\mathcal K$. At any minimizer $\varpi_k=(d_k,\xi_k)$ we have $\|V_{\varpi_k}-V_{\varpi'_k}\|\le2\|u_k-V_{\varpi'_k}\|\to0$. We claim that
\[
|d_k-d'_k|+\delta_k^{-1}|\xi_k-\xi'_k|\to0 .
\]
Indeed, along any subsequence on which $d_{i,k}\to a_i$ and $(\xi_{i,k}-\xi'_{i,k})/\delta_k\to b_i$, rescaling about $\xi'_{i,k}$ by $\delta_k$ gives
\[
U_{\kappa_n a_i^{2/(n-2)},b_i}
=U_{\kappa_n(d_i^0)^{2/(n-2)},0}.
\]
Here the other peak disappears locally and the projection errors tend to zero by \eqref{eq:PU}. The centre and the maximum of the bubble determine $b_i=0$ and $a_i=d_i^0$. This proves the claim. Thus $\varpi_k\to z$ and the minimum is interior. Differentiating the squared norm gives $\varphi_k=u_k-V_{\varpi_k}\in E_{\varpi_k}$, with $\|\varphi_k\|\to0$.

Since $u_k$ is a solution, $\varphi_k$ satisfies \eqref{eq:LUaux}. By \eqref{eq:LUinverse}, Lemma~\ref{lem:LUerror} and the estimate on $N_\varpi$ in Appendix~\ref{sec:proofred},
\[
\kappa_1\|\varphi_k\|\le\|\Pi_{\varpi_k}\mathcal L_{\varpi_k}\varphi_k\|
\le C\big(\vartheta_{\varepsilon_k}+\|\varphi_k\|^{2^*-1}\big).
\]
Since $2^*-1>1$, we can absorb the last term and obtain $\|\varphi_k\|\le C\vartheta_{\varepsilon_k}$. The uniqueness in Proposition~\ref{prop:reduction}, with $C_1$ sufficiently large, gives $\varphi_k=\varphi_{\varpi_k}$.
\end{proof}

\subsection{Asymptotic profile away from the peaks and expansion of the Pohozaev map}\label{sec:far}
Let $\lambda_{\varpi,k}$ be the numbers in \eqref{eq:lambdak}, so that
\begin{equation}\label{eq:LUlagrange}
-\Delta u_\varpi-f(u_\varpi)-\varepsilon u_\varpi=-\sum_k\lambda_{\varpi,k}\Delta Z_{\varpi,k}\qquad\text{in }\Omega .
\end{equation}
We first estimate the derivatives of the multipliers. With the notation of Appendix~\ref{sec:proofred}, $\lambda_{\varpi,j}=\mu_j/\|Z_{\varpi,j}\|$. Differentiating $T(\varpi,\varphi_\varpi)$ before projecting, we find
\[
\partial_k T(\varpi,\varphi_\varpi)
=\partial_k\varphi_\varpi-i^*\Big(
(f'(u_\varpi)+\varepsilon)\partial_k\varphi_\varpi+
[f'(u_\varpi)-f'(V_\varpi)]\partial_k V_\varpi+\partial_kR_\varpi\Big).
\]
Its norm is at most $C\vartheta_\varepsilon/\delta$ by \eqref{eq:LUdphi}, \eqref{eq:LUfprime} and Lemma~\ref{lem:LUerror}, since $|f'(u_\varpi)|_{n/2}\le C$. Thus
\[
\Big\|\sum_j(\partial_k\mu_j)\widehat Z_{\varpi,j}\Big\|
\le\|\partial_k T(\varpi,\varphi_\varpi)\|+
\sum_j|\mu_j|\,\|\partial_k\widehat Z_{\varpi,j}\|
\le C\vartheta_\varepsilon/\delta .
\]
The bound on the inverse Gram matrix gives $|\partial_k\mu_j|\le C\vartheta_\varepsilon/\delta$. Since $\|Z_{\varpi,j}\|\ge c'>0$ and $\|\partial_k Z_{\varpi,j}\|\le C\delta^{-1}\|Z_{\varpi,j}\|$, it follows that
\[
|\lambda_{\varpi,j}|+\delta|\partial_k\lambda_{\varpi,j}|\le C\vartheta_\varepsilon .
\]
Away from the peaks, $-\Delta Z_{\varpi,j}=\pm\partial_j(U_i^{2^*-1})$ and its first parameter derivatives are $O(\delta^{(n+2)/2})$ by the explicit formula for $U_i$.

Let $\Omega_\rho=\{x\in\overline\Omega:\ |x-\xi^0_i|\ge\frac\rho2,\ i=1,2\}$.

\begin{lemma}\label{lem:LUfar}
Let $\omega_\varpi=u_\varpi-c_0s_\varepsilon \Gamma_\varpi$ in $\Omega_\rho$. Then for $\varpi,\varpi'\in\mathcal K$
\[
\|\omega_\varpi\|_{C^1(\Omega_\rho)}\le C(\vartheta_\varepsilon+\varepsilon s_\varepsilon),\qquad \|\omega_\varpi-\omega_{\varpi'}\|_{C^1(\Omega_\rho)}\le C\Big(\frac{\vartheta_\varepsilon}\delta+\varepsilon s_\varepsilon\Big)|\varpi-\varpi'| .
\]
\end{lemma}

\begin{proof}
By \eqref{eq:LUfarV}, it is enough to prove the estimates for $\varphi_\varpi$. Let $\Omega'_\rho=\{x\in\overline\Omega:\ |x-\xi^0_i|\ge\frac\rho4,\ i=1,2\}$. By \eqref{eq:LUlagrange} and $-\Delta V_\varpi=f(V_\varpi)+\varepsilon V_\varpi-R_\varpi$,
\[
-\Delta\varphi_\varpi=b_\varpi\varphi_\varpi+h_\varpi,\qquad b_\varpi=\frac{f(V_\varpi+\varphi_\varpi)-f(V_\varpi)}{\varphi_\varpi}+\varepsilon,\qquad h_\varpi=R_\varpi-\sum_k\lambda_{\varpi,k}\Delta Z_{\varpi,k} .
\]
At zeros of $\varphi_\varpi$ the quotient is understood as $f'(V_\varpi)$. Write $s=s_\varepsilon$ and $M=\vartheta_\varepsilon+\varepsilon s$. On $\Omega'_\rho$ we have $|V_\varpi|\le Cs$ and
\[
|b_\varpi|\le C(\delta^2+|\varphi_\varpi|^{2^*-2}+\varepsilon),
\qquad |h_\varpi|+|\partial_\varpi h_\varpi|\le CM
\]
by Lemma~\ref{lem:LUerror} and the multiplier estimates, since $s^{2^*-1}=\delta^{(n+2)/2}$ and $\delta^{(n+2)/2}/\delta\le1$. In particular $|b_\varpi|_{L^{n/2}(\Omega'_\rho)}=o(1)$ uniformly in $\varpi$.

To keep track of the size of the remainder, put $w=\varphi_\varpi/M$. Then $|w|_{2^*}\le C$ and $-\Delta w=b_\varpi w+h_\varpi/M$, with $|h_\varpi/M|\le C$ on $\Omega'_\rho$. For any fixed $p\ge2$, testing with $\chi^2|w|^{p-2}w$ (using truncations) and applying the Sobolev inequality gives
\[
\big\|\chi |w|^{p/2}\big\|_{L^{2^*}}^2
\le C_p |b_\varpi|_{L^{n/2}(\Omega'_\rho)}\big\|\chi |w|^{p/2}\big\|_{L^{2^*}}^2
+C_{p,\chi}\int_{\operatorname{supp}\chi\cap\Omega}(1+|w|^p).
\]
Here $\chi$ is a smooth cut-off supported away from the two excluded balls and may meet $\partial\Omega$ since $w$ has zero trace. The first term is absorbed for small $\varepsilon$. Iterating on nested neighbourhoods of $\Omega_\rho$ as in the Brezis--Kato argument \cite{BK}, we obtain a uniform $L^p$ bound for $w$ for any fixed finite $p$. Fix $t>n$ and take $p=t(2^*-1)$. Since $|b_\varpi w|\le C(|w|+M^{2^*-2}|w|^{2^*-1})$, the right-hand side of the equation for $w$ is bounded in $L^t$. Local $W^{2,t}$ estimates, also up to $\partial\Omega$ \cite[Theorems~9.11 and 9.13]{GT}, and Sobolev embedding give
\[
\|\varphi_\varpi\|_{C^1}\le CM
\]
on a fixed neighbourhood of $\Omega_\rho$.

On this neighbourhood put $v=\varphi_\varpi-\varphi_{\varpi'}$. Subtracting the equations gives $-\Delta v=a v+g$, where
\[
\begin{aligned}
a&=\varepsilon+\int_0^1 f'(V_\varpi+\varphi_{\varpi'}+\theta v)\,d\theta,\\
g&=f(V_\varpi+\varphi_{\varpi'})-f(V_{\varpi'}+\varphi_{\varpi'})
-f(V_\varpi)+f(V_{\varpi'})+h_\varpi-h_{\varpi'} .
\end{aligned}
\]
Since $M=o(s)$, all the arguments of $f$ are $O(s)$ there. Thus $|a|\le C(\delta^2+\varepsilon)$ and, by the mean value theorem,
\[
|g|\le C\delta^2|V_\varpi-V_{\varpi'}|+CM|\varpi-\varpi'|
\le CM|\varpi-\varpi'|,
\]
where we used \eqref{eq:LUfarV} and $\delta^2s\le\vartheta_\varepsilon$. By \eqref{eq:LUdphi}, $|v|_{2^*}\le C(\vartheta_\varepsilon/\delta)|\varpi-\varpi'|$. Since $a$ is uniformly bounded, local elliptic estimates on successively smaller neighbourhoods, starting from $L^{2^*}$ and iterating the $W^{2,t}$ estimates and Sobolev embeddings until $t>n$, give
\[
\|v\|_{C^1(\Omega_\rho)}
\le C\big(|v|_{2^*}+M|\varpi-\varpi'|\big).
\]
This proves the second estimate.
\end{proof}

\begin{proof}[Proof of Proposition~\ref{prop:LUexp}]
We write $s=s_\varepsilon$. The integrals on the spheres $\partial B_\rho(\xi_i^0)$ only involve $u_\varpi$ in $\Omega_\rho$, where $u_\varpi=c_0s\Gamma_\varpi+\omega_\varpi$ by Lemma~\ref{lem:LUfar}.

\step{1} \emph{The quadratic terms.} Since $\mathcal T^j_{\xi^0_i,\rho}$ is a quadratic form,
\[
\mathcal T^j_{\xi^0_i,\rho}(u_\varpi)=c_0^2s^2\,\mathcal T^j_{\xi^0_i,\rho}(\Gamma_\varpi)+2c_0s\,\mathcal T^j_{\xi^0_i,\rho}(\Gamma_\varpi,\omega_\varpi)+\mathcal T^j_{\xi^0_i,\rho}(\omega_\varpi),
\]
where $\mathcal T(\cdot,\cdot)$ is the associated bilinear form. By Lemma~\ref{lem:LUgreen}, the first term is $-\frac c2c_0^2s^2\partial_{\xi_i^j}F(\varpi)$. Since $\Gamma_\varpi$ and its derivatives with respect to $\varpi$ are bounded in $C^1(\Omega_\rho)$, Lemma~\ref{lem:LUfar} shows that the other two terms are bounded by $Cs(\vartheta_\varepsilon+\varepsilon s)$, and that they are Lipschitz in $\varpi$ with constant $Cs(\vartheta_\varepsilon\delta^{-1}+\varepsilon s)$. Both are bounded by $Cs^2\varsigma_\varepsilon$. In the same way, by \eqref{eq:LUgp-s},
\[
\mathcal H_{\xi^0_i,\rho,\xi_i}(u_\varpi)=\frac{(n-2)c}2c_0^2s^2\big(\tau(\xi_i)d_i^2+G(\xi_1,\xi_2)d_1d_2\big)+O(s^2\varsigma_\varepsilon),
\]
with a remainder which is Lipschitz with constant $Cs^2\varsigma_\varepsilon$; the centre $\xi_i$ depends smoothly on $\varpi$.

\step{2} \emph{The terms with $\Phi_\varepsilon$.} By Lemma~\ref{lem:LUfar}, $|u_\varpi|\le Cs$ and $|u_\varpi-u_{\varpi'}|\le Cs|\varpi-\varpi'|$ on $\Omega_\rho$. Since $|\Phi_\varepsilon'(u)|\le C(s^{2^*-1}+\varepsilon s)$ for $|u|\le Cs$, the integrals involving $\Phi_\varepsilon$ on the fixed spheres are $O(s^{2^*}+\varepsilon s^2)=O(s^2(\delta^2+\varepsilon))$, with the same Lipschitz bound.

\step{3} \emph{The interior term.} Put $B_i=B_\rho(\xi_i^0)$. In $B_i$, \eqref{eq:PU} gives $V_\varpi=(-1)^{i+1}U_i+O(s)$ with the same bound on the parameter derivatives of the error. By \eqref{eq:LUdU},
\[
\int_{B_i}(U_i+|\partial_\varpi U_i|)\le Cs,\qquad
\int_{\R^n\setminus B_i}\big(U_i^2+|\partial_\varpi(U_i^2)|\big)\le Cs^2 .
\]
Indeed, in the first integral the translation derivatives are bounded by $Cs(\delta+r_i)^{1-n}$, and in the second one $r_i\ge\rho/2$. Expanding the square and using $\int_{\R^n}U_i^2=c_2\delta_i^2$ we obtain
\[
\varepsilon\int_{B_i} V_\varpi^2
=c_2\varepsilon\delta_i^2+O(\varepsilon s^2)
=c_2\kappa_n^2s^2d_i^q+O(\varepsilon s^2),
\]
with the same bound on the derivatives of the remainder.

For the terms involving $\varphi_\varpi$ it suffices to use $L^2$ estimates. By scaling and \eqref{eq:PU}, $|V_\varpi|_2\le C\delta$ and $|\partial_\varpi V_\varpi|_2\le C$. By \eqref{eq:LUdphi} and the Poincar\'e inequality, $|\varphi_\varpi|_2+\delta|\partial_\varpi\varphi_\varpi|_2\le C\vartheta_\varepsilon$. Hence
\[
\begin{aligned}
\varepsilon\Big|\int_{B_i}(2V_\varpi\varphi_\varpi+\varphi_\varpi^2)\Big|
&\le C\varepsilon(\delta\vartheta_\varepsilon+\vartheta_\varepsilon^2),\\
\varepsilon\Big|\partial_\varpi\int_{B_i}(2V_\varpi\varphi_\varpi+\varphi_\varpi^2)\Big|
&\le C\varepsilon(\vartheta_\varepsilon+\vartheta_\varepsilon^2/\delta).
\end{aligned}
\]
Since $\vartheta_\varepsilon=o(\delta)$ and
$\varepsilon\vartheta_\varepsilon=s^2\varsigma_\varepsilon\,s/\delta\le s^2\varsigma_\varepsilon$, these terms and their Lipschitz constants are $O(s^2\varsigma_\varepsilon)$ in every dimension $n\ge6$.

\step{4} \emph{Conclusion.} By Steps 1--3, $\mathcal T_i(\varpi)=-\frac c2c_0^2s^2\nabla_{\xi_i}F(\varpi)+O(s^2\varsigma_\varepsilon)$ and
\[
\mathcal H_i(\varpi)=s^2\Big[\frac{(n-2)c}2c_0^2\big(\tau(\xi_i)d_i^2+G(\xi_1,\xi_2)d_1d_2\big)-c_2\kappa_n^2d_i^q\Big]+O(s^2\varsigma_\varepsilon).
\]
By \eqref{eq:LUc0} and $q=\frac4{n-2}$ the bracket is $cc_0^2\big[\frac{n-2}2(\tau(\xi_i)d_i^2+Gd_1d_2)-d_i^q\big]=\frac{n-2}4cc_0^2\,d_i\partial_{d_i}F(\varpi)$. The remainders in both expansions have Lipschitz constant at most $Cs^2\varsigma_\varepsilon$ by Steps~1--3, which proves the proposition.
\end{proof}

\section*{Data availability statement}
All data generated or analysed during this study are included in this article.

\section*{Declarations}
\noindent\emph{Conflicts of interest.} The authors declare that they have no financial interests.

\smallskip
\noindent\emph{Use of AI tools.} The authors used ChatGPT (OpenAI) and Claude (Anthropic) to help develop proofs, perform calculations  and draft and revise the manuscript.
They have independently verified all mathematical arguments and calculations and take full responsibility for the content of the paper.

\end{document}